\documentclass[11pt,twoside]{article}%
\usepackage[hmargin=1.25in,vmargin=1.12in]{geometry}%
\usepackage{microtype}

\usepackage{afterpage}
\usepackage{mathtools}
\usepackage{stackrel}
\usepackage{natbib}

\usepackage{mathrsfs}  

\newcommand{\dcb}{\begin{array}{lll}}
\newcommand{\dce}{\end{array}}
\newcommand{\ebe}{\begin{enumerate}\setlength{\baselineskip}{13pt}\setlength{\parskip}{5pt}}
\newcommand{\dbe}{\end{enumerate}}

\newcommand{\ibegin}{\begin{itemize}\setlength{\baselineskip}{19pt}\setlength{\parskip}{7pt}}
\newcommand{\iend}{\end{itemize}}

\newcommand{\desb}{\begin{description}}
\newcommand{\dese}{\end{description}}

\usepackage[normalem]{ulem}
\usepackage{caption,float,booktabs,placeins}
\usepackage{xspace,cancel}
\usepackage{bold-extra}
\usepackage{bm, enumerate}
\usepackage{dsfont}
\def\href#1#2{#2}

\usepackage{graphicx} 
\usepackage{xcolor}
\colorlet{revisioncolor}{blue!65!magenta}
\definecolor{latestcolor}{RGB}{0,92,175}
\definecolor{numericalrevision}{RGB}{125,55,180}
\usepackage{latexsym, amsfonts, amssymb, amsmath, amsthm}
\allowdisplaybreaks[1]
\usepackage{alltt,latexsym, varioref,keyval, nameref, verbatim}

\newtheorem{exo}{Exercice}
\def\bexo{\begin{exo}\rm}
\def\eexo{\end{exo}}
\def\sp{,\,}
\def\tfrac{\frac}

\def\cA{{\cal {A}}}
\def\cB{{\cal {B}}}
\def\cE{{\cal {E}}}

\newcommand{\beqa}{\begin{eqnarray}}
\newcommand{\eeqa}{\end{eqnarray}}
\newcommand{\beqe}{\beqa\begin{aligned}}
\newcommand{\eeqe}{\end{aligned}\eeqa}
\def\bea{\begin{eqnarray*}}
\def\eea{\end{eqnarray*}}

\def\tilde{\widetilde}
\def\F{{\mathbb F}}\def\F{{\mathfrak F}}
\def\P{{\mathbb P}}

\def\E{{\mathbb E}}
\def\cC{{\cal C}}
\def\cL{{\cal L}}
\def\cH{{\cal H}}

\def\cF{{\mathcal F}}\def\cF{{\mathfrak F}}

\def\esp#1{\mathbb E \left[ #1 \right]}
\newcommand{\espc}[2]{{\mathbb E}_{#1}\left[ #2 \right]}

\newcommand{\timestep}{\mathrm{h}}

\def\bal{\begin{aligned}}
\def\eal{\end{aligned}}

\newcommand{\COMM}[1]{}
\renewcommand{\COMM}[1]{\begin{quote}\begin{red} \small \sf #1\end{red}\end{quote}}

\def\bal{\begin{aligned}}
\def\eal{\end{aligned}}
\newcommand{\beql}[1]{\beqa\label{#1}\bal}
\newcommand{\eeql}{\eal\eeqa}

\def\cN{\Phi}\def\cN{\mathcal{N}}

\def\A{\mathfrak{A}}\def\A{A}

\def\x{{\rm x}}

\def\bal{\begin{aligned}}
\def\eal{\end{aligned}}

\def\beq{\begin{eqnarray}}
\def\eeq{\end{eqnarray}}

\def\E{{\mathbb E}}

\def\cF{{\cal F}}\def\cF{{\mathfrak F}}

\def\cP{{\cal P}}%
\def\cH{{\cal H}}
\def\cS{{\cal S}}

\def\cL{{\cal L}}\def\cL{\mathcal{L}}

\def\cN{{\cal N}}
\def\cM{{\cal M}}

\def\R{\mathbb{R}}

\def\ind{\mathds{1}}

\def\bP{\mathbb P}

\def\bal{\begin{aligned}}
\def\eal{\end{aligned}}

\def\tilde{\widetilde}
\def\hat{\widehat}

\def\ind {1  1}\def\ind{\mathds{1}}\def\ind{\mathbf{1}}

\def\qqq{\quad\quad\quad}

\def\index#1{}

\def\finproof{\ensuremath{\square}}

\def\cM{\mathcal{M}}

\def\m{{\rm Mart}}\def\m{m}

\def\thisM  t{\tilde{\thisM  }}

\def\FVA{{\rm FVA}\xspace}

\def\KVA{{\rm KVA}\xspace}

\def\VaR{\mathbb{V}\mathrm{a}\mathbb{R}}

\def\FVA{{\rm FVA}\xspace}

\def\cH{{\cal L}}\def\cH{{\cal H}}

\def\KVA{{\hat Y}}\def\KVA{{\rm KVA}\xspace}

\usepackage{booktabs}

\def\FVAs{\FVAs }\def\FVAs{\FVA}

\def\ES{\mathbb{ES}}

\def\thisM{M}\def\thisM{\mu}

\def\bH{\mathbb H}\def\bH{\mathcal H}
\def\F{\mathbb F}\def\F{\mathfrak F}
\def\cW{\mathcal W}

\def\2l{^l}  \def\2l{_2^l}
   
   \usepackage{amsmath} 
   
   \usepackage[ruled,vlined]{algorithm2e}

\def\bR{\R}

\def\Batches{\Batches}\def\Batches{B}

\usepackage{amsthm}
\newtheorem{theorem}{Theorem}[section]
\newtheorem{pro}[theorem]{Proposition}

\newtheorem{cor}[theorem]{Corollary}
\newtheorem{lem}[theorem]{Lemma}

\theoremstyle{definition}
\newtheorem{defi}{Definition}[section]
\newtheorem{hyp}[defi]{Assumption}

\theoremstyle{remark}
\newtheorem{rem}{Remark}[section] 
\newtheorem{ex}[rem]{Example}

\newcommand{\bt}{\begin{theorem}}\newcommand{\et}{\end{theorem}}
\newcommand{\bl}{\begin{lem}}\newcommand{\el}{\end{lem}}
\newcommand{\bp}{\begin{pro}}\newcommand{\ep}{\end{pro}}
\newcommand{\bcor}{\begin{cor}}\newcommand{\ecor}{\end{cor}}
\newcommand{\bconj}{\begin{conj}}\newcommand{\econj}{\end{conj}}

\newcommand{\bd}{\begin{defi} %
 }\newcommand{\ed}{\end{defi} }
\newcommand{\brem }{\begin{rem}%
}
\newcommand{\erem }{\end{rem}}
\newcommand{\bcom}{\begin{com}%
 }\newcommand{\ecom }{\end{com}}
\newcommand{\brems }{\begin{rem}%
}\newcommand{\erems }{\end{rem}}
\newcommand{\bex}{\begin{ex} %
 }\newcommand{\eex}{\end{ex}}
\newcommand{\bhyp}{\begin{hyp} %
}\newcommand{\ehyp}{\end{hyp}}

\usepackage{hyperref}
\hypersetup{
 colorlinks  = true, %
 urlcolor   = black, %
 linkcolor  = black, %
 citecolor  = black %
}
\makeatletter
\renewcommand\@makefnmark{\hbox{\@textsuperscript{\normalfont\color{blue}\@thefnmark}}}
\renewcommand\@makefntext[1]{%
 \parindent 1em\noindent
      \hb@xt@1.8em{%
        \hss\@textsuperscript{\normalfont\@thefnmark}}#1}
\makeatother

\definecolor{teal}{rgb}{0.0, 0.5, 0.5}

\def\oT{\Td }

\def\Td{T+\theta}
\def\td{t+\theta}

\newcommand{\eqdef}{\vcentcolon=}\renewcommand{\eqdef}{=}
\def\K{K}\def\K{C}

\def\mesf{m}
\newcommand{\mestx}[5]{m^{#1,#2}_{#5}(#3,#4)}
\newcommand{\mesp}[2]{m(#1,#2)}

\newcommand{\mes}[3]{m_{#3}(#1,#2)}

\def\bar{\overline}
\def\FT{\F^T}\def\FT{\check{\F}}
\def\theF{F}
\begin{document}
\title{Markovian Anticipated Backward Stochastic Differential Equations and Their Time Discretization}

{ \let\thefootnote\relax\footnotetext{
{This research has benefited from the support of (by alphabetical order): \textit{Chair Capital Markets Tomorrow: Modeling and Computational Issues} under the aegis of the Institut Europlace de Finance, a joint initiative of Laboratoire de Probabilit\'es, Statistique et Modélisation (LPSM) / Université Paris Cit\'e and Cr\'edit Agricole CIB; \textit{Chair Futures of Quantitative Finance}, a partnership between LPSM at Université Paris Cit\'e, CERMICS at École nationale des ponts et chauss\'ees, and BNP Paribas Global Markets.}}
}
\author{Cyril B\'en\'ezet\thanks{Université Paris-Saclay, CNRS, Univ Evry, ensIIE, Laboratoire de Mathématiques et Modélisation d'Evry, 91037, Evry-Courcouronnes, France ({\tt cyril.benezet@ensiie.fr}).}
\and
St\'ephane Cr\'epey\thanks{Université
Paris Cité, Laboratoire de Probabilités, Statistique et Modélisation (LPSM), CNRS UMR 8001 ({\tt stephane.crepey@lpsm.paris}). 
} 
\and
Aur\'elien Grenard\thanks{Laboratoire de Probabilités, Statistique et Modélisation (LPSM), Sorbonne Université et Université Paris Cité, CNRS UMR 8001}
}
\date{%
\today}

\maketitle

\begin{abstract}
    We study anticipated backward stochastic differential equations (ABSDEs) whose driver depends on a measure-valued random function of the future solution. In a Brownian filtration, we apply existing non-Markovian well-posedness results to this framework, see \cite{yang2013some,cheridito2017bse}.
    For Markovian data and compatible anticipated operators, we show that the anticipated term and both components of the solution can be represented as deterministic functions of time and the current factor state.
    Under additional regularity and consistency assumptions, we prove that an implicit time-discretization scheme achieves the classical square-root convergence rate. We give explicit examples and compare direct numerical estimates of the margin valuation adjustment for a call and a butterfly with estimates from classical BSDE proxies.
\end{abstract}

\def\keywordname{{\bfseries Keywords:}}
\def\keywords#1{\par\addvspace\baselineskip\noindent\keywordname\enspace
\ignorespaces#1}

\vspace{2mm}

\section{Introduction}\label{s:intro} 

Classical BSDEs
\begin{align}\label{eq:classical_bsde}
Y_t = \xi + \int_t^T f(s, Y_s, Z_s) ds - \int_t^T Z_s dW_s, \quad 0 \leq t \leq T,
\end{align}
where $\xi$ is the terminal condition, $f$ is the driver, and $(Y,Z)$ the solution, are widely studied since the pioneer work of \citet{pardoux1990adapted}, see also \cite{el1997backward}. Here, the driver only depends on the values of the solution at current time, making the equation ``local in time''. 
In the classical Markovian setting, the value process has the form $Y_t=u(t,X_t)$ for a deterministic function $u$ of time and the current state of the factor process $X$ \citep{el1997backward}.

ABSDEs arise in several applications.  \citet{peng2009anticipated} initially introduced them for dealing with stochastic optimal control problems with delay. 
Further papers in this direction include
\citet{chen2010maximum} and
\citet{meng2025general}. For pointwise delays, \citet{hujiang2019explicit} analyze explicit time-discretization schemes. On the financial side,
regulated financial institutions must hold collateral and capital against their potential future losses.  
\citet{basel2016fundamental} proposed moving from value-at-risk to expected shortfall for trading book capital requirements.
On top of the traditional credit valuation adjustment (CVA) for counterparty default risk,
the pricing of derivative instruments incorporates various valuation adjustments (XVAs) including margin valuation adjustment (MVA) for the cost of having to raise segregated collateral in the form of initial margin, funding valuation adjustment (FVA) for the cost of having to raise rehypothecable collateral in the form of variation margin, and capital valuation adjustment (KVA) for the cost of having to remunerate shareholders for their capital at risk. 
When accounted for in a dynamic XVA setup, collateral and capital loop lead to XVA ABSDEs.  
The MVA equation of 
\citet{AgarwalDeMarcoGobetLopezNoubiagainZhou18}
is thus already an ABSDE.
As reviewed in \citet[Chapter VII]{crepey2026xva} building on \citet{crepey2020capital}, the fact that the KVA reserve is eligible to capital at risk, itself usable as variation margin, leads to a system of ABSDEs for the FVA and the KVA. 

With these motivations in mind,
we consider in this paper a class of ABSDEs,
encompassing both \citet{peng2009anticipated} and \citet{crepey2020capital}, 
whose driver at time $t$ depends 
on a measure-valued random function of the restriction to $[t,T+\theta]$ of the processes $Y$ and $Z$. Moreover, with numerical approximation in mind, we also deal with the Markovian specification of this setup,
an issue that has received little attention in the literature so far.
General non-Markovian well-posedness results for anticipated
generators are available in \citet{yang2013some} in a Brownian filtration
and in \citet{cheridito2017bse} in a general filtration. We use these
results for the measure-valued operators considered here.
\citet{AgarwalDeMarcoGobetLopezNoubiagainZhou18} anticipate through a real valued random function of the restriction to $[t,T+\theta]$ of the process $Y$, while we also include $Z$; 
\citet{klimsiak2023nonlinear} extend \citet{cheridito2017bse}
to broader classes of drivers, e.g.\ non-Lipschitz, quadratic-type growth in 
$z$,
or drivers depending on the martingale part of the solution a more general way,
but still on this martingale part only, i.e.\ ``$\int_{t}^{\cdot} Z_s dW_s$'' in the Brownian case, as opposed to $Y$ and $Z$ themselves in our case;
like \citet{peng2009anticipated}, but for systems of ABSDEs with quadratic coefficients, \citet*{hu2025multi} anticipate via functions of the random variables $Y_{t+\theta(t)}$ and $Z_{t+\theta(t)}$ for some deterministic time-dependent delay $\theta$, by contrast with functionals of the processes $Y$ and $Z$ after $t$ in our case.

Here are our main results.
We construct progressively measurable conditional-law
operators and specialize the existing non-Markovian stability and
well-posedness results to our measure-valued framework.
For compatible Markovian data, we show that the anticipated term and the solution admit deterministic representations on the original factor state space. We use this structure to prove that an implicit time-discretization scheme retains the classical square-root convergence rate under additional regularity and consistency assumptions.

The rest of the paper is organized as follows. Section \ref{s:absde} introduces the anticipated operators
and records the non-Markovian stability and well-posedness results needed
below, together with the Picard construction used in the Markovian case.
Section~\ref{s:markov} establishes the Markovian representation of $(Y,Z)$ and the spatial Lipschitz and temporal H\"older regularity of the value function.
Section \ref{se:approx} proves that the implicit time-discretization scheme for classical BSDEs extends to the anticipated framework, without any loss in convergence rate, and the section concludes with explicit solutions and discretization errors for two examples of \citet{peng2009anticipated}.  Sections~\ref{s:mva} through \ref{s:mvabis} revisit from the Markovian ABSDE perspective of this paper the MVA ABSDE of 
\citet{AgarwalDeMarcoGobetLopezNoubiagainZhou18}.

Our main theoretical contribution is a Markovian representation on the original state space of the factor process despite the dependence on the conditional distribution of future values. We prove that an implicit scheme for Markovian ABSDEs with measure-valued anticipation retains the classical square-root time-discretization rate under additional regularity and consistency assumptions. This analysis complements the work of \citet{AbbasturkiCrepeyLiSaadeddine23}, who analyze regression error at a fixed time mesh for an explicit XVA scheme and also present an implicit/Picard variant.
For the MVA model of \citet{AgarwalDeMarcoGobetLopezNoubiagainZhou18}, we verify the assumptions of the convergence theorem and use direct computations to assess classical BSDE proxies. At the baseline margin period and with 200 time steps, the direct MVA estimates are $14.7\%$ lower for the call and $5.5\%$ higher for the butterfly than those obtained with the nonlinear proxy (see Tables~\ref{tab:cvar-call} and~\ref{tab:cvar-butterfly}).

\newcommand{\vertiii}[1]{{\left\vert\kern-0.25ex\left\vert\kern-0.25ex\left\vert #1 
    \right\vert\kern-0.25ex\right\vert\kern-0.25ex\right\vert}}
    \renewcommand{\vertiii}[1]{{\left\vert #1 \right\vert}}
    \newcommand{\vertii}[1]{{\left\vert\kern-0.25ex\left\vert #1 
    \right\vert\kern-0.25ex\right\vert}}
    \renewcommand{\vertii}[1]{{\left\vert #1 \right\vert}}
\subsection{Notations}
We denote by $|\cdot|$ the Euclidean norm of a vector (or matrix) in the dimension(s) of its argument.
Given nonnegative constants $ T $ (a maturity) and $\theta$ (a terminal delay) and a filtered probability space $(\Omega,\cA,\F=(\F_t)_{0\le t\le \oT},\P)$, where the filtration $\F$ satisfies the usual conditions, we denote by $Prog$ the progressive sigma algebra on $\Omega\times[0,T]$ and 
we consider the following spaces of $m$-dimensional processes $U$, given positive integers $m, p \ge 1$:
\begin{align*}
\cH^p(\F,\bR^m) &\eqdef  \left\{\F\text{ progressive processes } U    \,;\, \Vert U \Vert_{\cH^p}^p \eqdef  \esp{\int_0^{\oT} |U_t|^p dt}  < \infty\right\}, \\
\cS^2(\F,\bR^m) &\eqdef  \left\{ \F\text{ adapted continuous processes } U    \,;\, \Vert U \Vert_{\cS^2}^2 \eqdef  \esp{\sup_{0 \le t \le \oT} |U_t|^2} < \infty\right\}.
\end{align*}
As usual, processes in \(\mathcal H^p\) are identified up to \(dt\otimes d\mathbb P\)-a.e. equality, whereas processes in \(\mathcal S^2\) are identified up to indistinguishability, so  that $\Vert \cdot \Vert_{\cH^2}$ and $\Vert \cdot \Vert_{\cS^2}$ define respective norms on $\cH^2(\F,\R^m)$ and $\cS^2(\F,\bR^m)$ and that, for any $\beta \ge 0$, 
\begin{align*} 
&\Vert U \Vert_{\cH^2_\beta} \eqdef  \esp{\int_0^{\Td } |U_t|^2 e^{\beta t} dt}^{\frac 12} \quad  \mbox{and } \Vert U \Vert_{\cS^2_\beta} \eqdef  \esp{\sup_{0 \le t \le \oT} |U_t|^2 e^{\beta t}}^{\frac12}
\end{align*}
define norms respectively equivalent to $\Vert \cdot \Vert_{\cH^2} \equiv \Vert \cdot\Vert_{\cH^2_0}$ on $\cH^2(\F,\bR^m)$ and to $\Vert \cdot \Vert_{\cS^2} \equiv \Vert \cdot \Vert_{\cS^2_0}$ on $\cS^2(\F,\bR^m)$.
For $\beta \ge 0$, $0\leq s\leq t\leq  \Td $ and for $U \in \cH^2(\F,\R^m)$, resp. $ \cS^2(\F,\R^m)$, let also 
\begin{align*} 
&\Vert U \Vert_{\cH^2_\beta  (s,t)} \eqdef  \esp{\int_s^t |U_r|^2 e^{\beta r} dr}^{\frac 12}\mbox{ and } 
\Vert U \Vert_{\cH^2_\beta ( t)} \eqdef  \Vert U \Vert_{\cH^2_\beta (0,t)}\mbox{ , resp. }  \\
&\Vert U  \Vert_{\cS^2_\beta  (s,t)} \eqdef  \esp{\sup_{s \le r \le t} |U_r|^2 e^{\beta r}}^{\frac 12}\mbox{ and } 
\Vert U  \Vert_{\cS^2_\beta( t)} \eqdef  \Vert U  \Vert_{\cS^2_\beta (0,t)}. 
\end{align*}

We denote by $T_\sharp\mu$ the pushforward measure $\mu \circ (T^{-1} )$ of a measure $\mu$ by a map $T$. Given a Polish space $(E,d_E)$, we denote by $\cB(E)$ the Borel sigma-algebra on $E$ and by $\cP(E)$ the set of probability measures on $(E,\cB(E))$. For $p \ge 1$, we denote by $\cP_p(E)$ the subset of probability measures $\mu\in \cP(E)$ with finite $p$th moment, i.e.\ such that $\int_E d_E(e,e_0)^p \mu(de) < \infty$ holds for any fixed $e_0\in E$. We endow $\cP_p(E)$ with the $p$-Wasserstein distance defined by
\begin{align*}
\mathcal W_p(\mu,\mu') \eqdef  \left( \inf_{\pi \in \Pi(\mu,\mu')} \int_{E \times E} d_E(e,e')^p \pi(de,de') \right)^{\frac 1p}\sp  \mu,\mu' \in \cP_p(E),
\end{align*}
where $\Pi(\mu,\mu')$ is the set of probability measures on $E \times E$ with marginals $\mu$ and $\mu'$. By \citet[Theorem 6.18]{villani2009optimal}, $(\cP_p(E), \mathcal W_p)$ is a Polish space. 

We write a.s. and a.e. for $d\bP$ almost surely and $dt\otimes d\bP$ almost everywhere (on $[0,T+\theta]\times\Omega$, unless otherwise stated).
For a random variable $\varepsilon$ defined on $(\Omega,\cA,\P)$ and taking values in a Polish space $E$, we denote by $\cL(\varepsilon)$ its law, i.e.\ the probability measure on $(E,\cB(E))$ defined by $\cL(\varepsilon)(B) = \P(\varepsilon \in B)$, $B \in \cB(E)$, and for any $p \ge 1$, we say that $\varepsilon \in L^p(\Omega;E)$ if $\cL(\varepsilon) \in \cP_p(E)$, meaning that for any $e_0 \in E$, we have $\esp{d_E(\varepsilon,e_0)^p} < \infty$. For a sub-sigma-algebra $\mathcal F$ of $\cA$, we denote by $\cL(\varepsilon|\mathcal F) = \P(\varepsilon \in de | \mathcal F)$ the conditional law of $\varepsilon$ given $\mathcal F$, i.e.\ an $\mathcal F$-measurable random probability measure satisfying $\cL(\varepsilon | \mathcal F)(B)=\P(\varepsilon\in B\mid\mathcal F)$ almost surely for each $B\in\cB(E)$.  
For any $t \le \Td $, we denote by $\P_t(A)$ 
the $(\cF_t,\bP)$ conditional probability
of an event $A \in \cA$, 
by $\espc{t}{\xi}$ 
the $(\cF_t,\bP)$ conditional expectation 
of an integrable real random variable $\xi$, 
and by $\cL_t(\xi)$ the $(\cF_t,\bP)$ conditional law of an $E$ valued $\cA$ measurable random variable $\xi$, where $E$ is Polish.

We denote by $\K$ (or $\K(\rho)$) a generic positive constant (modulo perhaps dependence on parameters $\rho$ but only on $\rho$) that may change from line to line.

\def\sH{\mathscr H}
\def\sG{\mathscr H^{t,x,h}}
\section{Anticipated BSDEs in a Brownian Filtration Setup}\label{s:absde}

We introduce the anticipated operators used in this paper and
recall the stability and well-posedness results needed below as
specializations of the generalized ABSDE theory of
\citet{yang2013some,cheridito2017bse}.

Hereafter $\F$ is assumed to be the natural augmented filtration of  a $q$ variate Brownian motion $W = (W_t)_{0\le t\le \oT},$ for some positive integer $q$. We also denote by $\FT  = (\cF_t)_{t \in [0,T]}$ the restriction of $\F$ to $[0,T]$, for some maturity $T > 0$ and terminal delay $\theta \ge 0$. 

Given a positive integer $n$ , we consider the $n$ variate ABSDE
\beql{e:absde}
&Z_t = \Psi_t\sp  t \in (T, \Td ] \text{ and, for } t \in [0,\Td ], \\
&Y_t = \Phi_{t \vee T} + \int_{t \wedge T}^T f(s,Y_s,Z_s,\mes{Y}{Z}{s}) ds - \int_{t \wedge T}^T Z_s d W_s,
\eeql
where
\begin{itemize}
    \item $(\Phi,\Psi)$ is an $ \bR^n \times \bR^{n \times q}$ valued $\F$ adapted process,
    \item $f : \Omega \times [0,T] \times \R^n \times \R^{n \times q} \times \mathcal P_2(E) \to \R^n$ is a $Prog \otimes \cB^n \otimes \cB^{n\times q} \otimes \cB(\cP_2(E))$ measurable map, where $E$ is a Polish space,
    \item $\mesf : \bH^2(\F, \R^n \times \R^{n \times q}) \to \bH^0(\F,\cP_2(E)), (Y,Z) \mapsto \mes{Y}{Z}{} = (m_t(Y,Z))_{t \in [0,T]},$ with $\bH^0(\F,\cP_2(E))$ the set of $\cP_2(E)$ valued progressive processes, represents the anticipated term in the sense that, given $(Y,Z) \in \bH^2(\F; \R^n \times \R^{n \times q})$ and $t \in [0,T]$, the $\cP_2(E)$ valued variable $\mes{Y}{Z}{t}(\omega)$ depends on the processes $Y, Z$ at future times $s \in [t,\Td]$, but only via their $\F_t$ conditional distribution (see Assumption \ref{h:ass f}(iii) and Remark \ref{rem anticipatd} below).
\end{itemize}

\brem Even if the terminal delay $\theta$ is equal to $0$, at any time $t<T$, the anticipated term $\mes{Y}{Z}{t}$ still depends on the future (from $t$ to $T$) of the solution, so the equation is still an anticipated BSDE. However, as $t$ approaches $T$, the influence of the future path diminishes as the time-to-maturity $T-t$ decreases to $0$. If $\theta>0$, the influence of the future path remains significant up to the maturity. \erem

We call \textit{admissible kernel} $\rho,$ any Borel kernel $[0,T] \times \cB([0,\Td]) \ni (t,B) \mapsto \rho_t(B) \in \R_+$ with bounded mass $\sup_{t \in [0,T]} \rho_t([t,\Td]) \le \Lambda_\rho$ for some $\Lambda_\rho\ge0$, and such that, for every nonnegative Borel function $\varphi : [0,\Td] \to \bR$, 
\beql{e:h kernel}
\int_0^T \int_t^{\Td} \varphi_s \rho_t(ds) dt \le \Lambda_\rho \int_0^{\Td} \varphi_s ds.
\eeql
Both requirements are independent but needed in the sequel.
\begin{ex} Any kernel satisfying $\rho_t(ds) \le C ds$ is admissible, as $\sup_{t\in[0,T]} \rho_t([t,\Td]) \le \sup_{t\in[0,T]} C(\Td-t) = C(\Td)$, and for any nonnegative Borel function $\varphi : [0,\Td] \to \bR$,
\begin{align*}
    \int_0^T \int_t^{\Td} \varphi_s \rho_t(ds) dt \le C \int_0^T \int_t^{\Td} \varphi_s ds dt \le C \int_0^{\Td} \left(\varphi_s \int_0^{s \wedge T} dt\right) ds \le CT \int_0^{\Td} \varphi_s ds.
\end{align*}
The kernel $\rho_t(ds) = \delta_{t+\theta}(ds)$ is also admissible, as $\sup_{t\in[0,T]} \delta_{t+\theta}([t,\Td]) = 1$, and for any nonnegative Borel function $\varphi : [0,\Td] \to \bR$,
\begin{align*}
    \int_0^T \int_t^{\Td} \varphi_s \rho_t(ds) dt = \int_0^T \varphi_{t+\theta} dt = \int_{\theta}^{\Td} \varphi_s ds \le \int_0^{\Td} \varphi_s ds.
\end{align*}
\end{ex}

We will say that $(f, \Phi, \Psi, m)$ are \emph{ABSDE standard parameters} if they satisfy the following:
\bhyp\label{h:ass f}
\textbf{(i)} $(\Phi_t)_{T \le t \le \Td }$ is continuous, $(\Psi_t)_{T \le t \le \Td }$ is progressive, and $$\esp{\sup_{T \le s \le \Td } \vertii{\Phi_s}^2 + \int_T^{\Td } \vertiii{\Psi_s}^2 ds} < \infty.$$
\par\smallskip\noindent \textbf{(ii)}  There exists a real constant $\Lambda_f$ such that for any $(t,y,y',z,z',\mu,\mu') \in [0,T] \times (\R^n)^2\times (\R^{n \times q})^2 \times \cP_2(E)^2$,
    \begin{align*}
    \left| f(t, y,z,\mu)- f(t,y',z',\mu') \right| \le \Lambda_f\big(\vertii{ y-y' } +\vertiii{z-z'} +\mathcal{W}_2(\mu,\mu')\big)\sp  \bP\mbox{-a.s.},
    \end{align*}
    where, as usual, the dependence of $f$ on $\omega$ is suppressed from the notation. 
    In addition, $f(\cdot,0,0,\mes{0}{0}{\cdot}) \in \cH^2(\F, \bR^n)$.
\par\smallskip\noindent \textbf{(iii)} For any $(Y,Z),(Y',Z') \in \cH^2(\F, \bR^n\times\bR^{n\times q})$, we have 
\beql{eq:control mu}
&\mathcal{W}_2(\mes{Y}{Z}{t}(\omega),\mes{Y'}{Z'}{t}(\omega))^2 \le \\&\qqq\espc{t}{%
\int_t^{\Td }\big( \vertii{ Y_s-Y'_s}^2 + \vertiii{Z_s-Z'_s}^2\big) \rho_t(ds)}\sp\mbox{a.e.},
\eeql
for some admissible kernel $\rho$.
\ehyp
Under Assumption \ref{h:ass f} and in order to alleviate the notations, we denote $\Lambda := 1 \vee \Lambda_f \vee \Lambda_\rho$.

The assumptions on $\Phi,\Psi$ and $f$ are quite standard in BSDE setups.

\brem\label{rem anticipatd}
If $(Y,Z)$ and $(Y',Z')$ coincide a.e. on $[t,\Td]$, for some $t\in[0,T]$, then, under Assumption \ref{h:ass f}(iii), $\mes{Y}{Z}{s}=\mes{Y'}{Z'}{s}$ a.s. for $ds$-almost every $s\in[t,T]$. Thus the values of $(Y,Z)$ before $s$ are irrelevant to compute $\mes{Y}{Z}{s}$, motivating the anticipated terminology.
\erem

Assumption \ref{h:ass f}(iii) is satisfied for a wide class of anticipated terms, as the following lemma (see also the examples below) shows.

\bl\label{lem:mu prog}
Let there be given an admissible kernel $\rho$ and a map $\A : \cH^2(\F;\R^n\times\R^{n\times q}) \to L^2(\Omega\times[0,T],\cF_{\Td}\otimes\cB([0,T]),\bP\otimes dt;E)$ such that, for any $(Y,Z),(Y',Z')\in \cH^2(\F, \bR^n\times\bR^{n\times q})^2$,
\begin{align}\label{eq:H Lip}
  & \espc{t}{d_E(\A(t,Y,Z),\A(t,Y',Z'))^2} \le   \espc{t}{\int_t^{\Td }\big( \vertii{ Y_s-Y'_s }^2 + \vertiii{Z_s-Z'_s}^2\big) \rho_t(ds)}  
\end{align}
holds a.s., for $dt$-almost every $t\in[0,T]$. Then there exists $\mesf : \cH^2(\F,\bR^n \times \bR^{n \times q}) \to \cH^0(\F,\cP_2(E))$ such that Assumption \ref{h:ass f}(iii) is satisfied and, for any  $(Y,Z) \in \cH^2(\F,\bR^n \times \bR^{n \times q})$,
\begin{equation}\label{eq:m conditional law}
\mes{Y}{Z}{t}=\cL(\A(t,Y,Z)\mid\cF_t)\quad dt\otimes d\bP\text{ a.e.}
\end{equation}
Moreover, under Assumption \ref{h:ass f}(ii), $\int_0^T| f(s,Y_s,Z_s,\mes{Y}{Z}{s})| ds<+\infty$ a.s.
\el
\proof
We fix $(Y,Z) \in \cH^2(\F;\R^n\times\R^{n\times q})$. 

First, since $A(Y,Z) \in L^2(\bP \otimes dt;E)$, we have for any $e_0 \in E$,
\begin{align*}
\int_0^T \E[d_E(\A(t,Y,Z),e_0)^2] dt < \infty.
\end{align*}
In particular, $\esp{d_E(\A(t,Y,Z),e_0)^2} $ is finite for almost every $t \in [0,T]$. For any such $t$, since
\[\esp{\esp{d_E(\A(t,Y,Z),e_0)^2\mid\cF_t}} = \esp{d_E(\A(t,Y,Z),e_0)^2} < \infty,
\]
we have $\esp{d_E(\A(t,Y,Z),e_0)^2\mid\cF_t} < \infty$ almost surely, i.e. 
\begin{align}\label{eq:proba P2}
    \mathbb P\left[\mathcal L(\A(t,Y,Z)\mid\cF_t) \not\in \cP_2(E)\right] = 0.
\end{align}

We now construct a progressive version of $(\cL(\A(t,Y,Z)\mid\cF_t))_{t\in[0,T]}$. Since $\A(Y,Z)$ is an equivalence class, we fix a (measurable) representative. The resulting construction is independent of this choice up to \(dt\otimes d\mathbb P\)-a.e. equality.

As $E$ is a Polish space, the space $\cP_2(E)$ equipped with the $2$-Wasserstein topology is also a Polish space \citep[Theorems~8.3.2 and~8.9.4]{bogachev2007measure}. Moreover, one can choose a countable family $\{f_n\}_{n \ge 1}$ of continuous bounded real functions on $E$ that is convergence-determining, hence separates measures in $\cP_2(E)$ \citep[Theorem~2.18]{bain2009fundamentals}; that is, $ {\nu} =  {\nu}'$ if and only if $\int_E f_n \, d {\nu} = \int_E f_n \, d {\nu}'$ for all $n \ge 1$.

Consider the injective map $\mathcal I: \cP_2(E) \to \mathbb{R}^{\mathbb{N}}$ (endowed with its Borel product topology) defined by $\mathcal I(\nu) = \left( \int_E f_n \, d\nu \right)_{n \ge 1}$. As each $f_n$ is bounded and continuous, $\mathcal I$ is continuous and thus Borel measurable. By the Lusin-Souslin Theorem on injective Borel maps \citep[Theorem 15.1]{kechris2012classical}, the image $\mathcal P' := \mathcal I(\mathcal{P}_2(E))$ is a Borel subset of $\mathbb{R}^{\mathbb{N}}$, and the inverse map $\mathcal I^{-1}: \mathcal P' \to \mathcal{P}_2(E)$ is Borel measurable.

For each $n\ge1$, the real valued process
$(f_n(\A(t,Y,Z)))_{t\in[0,T]}$ is bounded and jointly measurable.
By the optional projection theorem
\citep[Theorem~16.17]{bass2011stochastic}, it admits an optional
projection $\tilde\nu^n$. In particular, for every
$t\in[0,T]$,
\[
\tilde\nu_t^n
=
\mathbb E[f_n(\A(t,Y,Z))\mid\mathcal F_t] = \int_E f_n d\mathcal L(\A(t,Y,Z)\mid\mathcal F_t)
\quad\text{a.s.}
\]
We consider the $\bR^{\mathbb N}$ valued process $\tilde\nu=(\tilde\nu^n)_{n\ge1}$. From the above identity, by definition of $\mathcal I$, we have for any $t \in [0,T]$, $\tilde\nu_t = (\int_E f_n d\mathcal L(\A(t,Y,Z)\mid\mathcal F_t))_{n \ge 1} = \mathcal I(\mathcal L(\A(t,Y,Z)\mid\mathcal F_t))$ almost surely, and from \eqref{eq:proba P2}, for almost every $t\in[0,T]$, we have $\tilde\nu_t \in \mathcal I(\cP_2(E)) = \cP'$ almost surely. In addition, since the family $(f_n)_{n\ge1}$ is countable, $\tilde\nu$ is optional.

Let $\mathcal N_2=\{(\omega,t)\in\Omega\times[0,T]:\tilde\nu_t(\omega)\notin\mathcal P'\}$. This set is optional as the preimage of the Borel set $\bR^{\mathbb N} \setminus \cP'$ by the optional process $\tilde\nu$. Moreover, one has by Fubini's theorem
\begin{align*}
(\bP \otimes dt)(\cN_2) = (\bP \otimes dt)(\tilde\nu \not\in \cP') = \int_0^T \bP(\tilde \nu_t \not \in \cP') dt = 0.
\end{align*}
We now define, for any fixed $e_0 \in E$,
\[
\nu_t=\tilde\nu_t\ind_{\mathcal N_2^c}+\mathcal I(\delta_{e_0})\ind_{\mathcal N_2},
\]
where $e_0\in E$ is fixed. Then $\nu$ is optional, takes values in $\mathcal P'$, and, by the previous computations, agrees $dt\otimes d\bP$-a.e. with $\tilde \nu_t = \mathcal I(\cL(\A(t,Y,Z)\mid\cF_t))$. Therefore
\[
\mes{Y}{Z}{t}:=\mathcal I^{-1}(\nu_t)
\]
is $\mathcal P_2(E)$ valued and optional (hence progressive), and satisfies \eqref{eq:m conditional law} as $\mathcal I^{-1}(\nu_t) = \mathcal I^{-1}(\tilde \nu_t) = \cL(\A(t,Y,Z)\mid\cF_t)$ almost everywhere.

Last, \eqref{eq:control mu} is an immediate consequence of \eqref{eq:H Lip}, as 
\begin{align*}
   & \mathcal{W}_2(\mes{Y}{Z}{t},\mes{Y'}{Z'}{t})^2 \le \espc{t}{d_E(\A(t,Y,Z),\A(t,Y',Z'))^2} \quad dt \otimes d\bP\text{ a.e.},
\end{align*} 
where the conditional law of $(\A(t,Y,Z),\A(t,Y',Z'))$ provides the coupling in the Wasserstein bound. Finally, by the triangle and Cauchy--Schwarz inequalities and Assumption \ref{h:ass f}(ii),
\begin{align*}
    \esp{\int_0^T |f(s,Y_s,Z_s,m_s(Y,Z))|ds} \le& \sqrt{T}\Vert f(\cdot,0,0,m_\cdot(0,0))\Vert_{\cH^2(T)} \\
    &+\Lambda\sqrt{T}\left(\Vert Y\Vert_{\cH^2(T)}+\Vert Z\Vert_{\cH^2(T)}\right)\\
    &+\Lambda\sqrt{T}\esp{\int_0^T \mathcal{W}_2(m_s(Y,Z),m_s(0,0))^2ds}^{\frac12}.
\end{align*}
Using \eqref{eq:control mu},
Fubini's theorem, and \eqref{e:h kernel}, we obtain
\begin{align*}
\esp{\int_0^T \mathcal{W}_2(m_s(Y,Z),m_s(0,0))^2ds}
&\le \esp{\int_0^T\int_s^{\Td}\left(|Y_u|^2+|Z_u|^2\right)\rho_s(du)ds}\\
&\le \Lambda\esp{\int_0^{\Td}\left(|Y_u|^2+|Z_u|^2\right)\,du}<\infty.
\end{align*}
This proves that $\int_0^T |f(s,Y_s,Z_s,m_s(Y,Z))|ds$ is almost surely finite.

\begin{ex}\label{e:eescond}
\emph{(i) Classical anticipated BSDEs (\cite{peng2009anticipated}):} $E = \R^n \times \R^{n \times q}$, $\A(t,Y,Z)=(Y_{\td},Z_{\td})$ for some $\theta \ge 0$, hence $ \mes{Y}{Z}{t}  := \cL_t(Y_{\td},Z_{\td})$, and $f(t,y,z,\mu) = \tilde f(t,y,z,\int y \mu(dy,dz), \int z \mu(dy,dz))$. In this case, the anticipated term depends on the conditional distribution of the solution at a single future time $t+\theta$. This is the original ABSDE framework of \citet{peng2009anticipated}, where the driver depends on $\mathbb{E}_t[Y_{\td}]$ and $\mathbb{E}_t[Z_{\td}]$.

Lemma \ref{lem:mu prog} provides the progressive process $\mesp{Y}{Z}$ satisfying \eqref{eq:m conditional law}. Regarding \eqref{eq:H Lip}, for any $(Y,Z),(Y',Z') \in \cH^2(\F, \bR^n\times\bR^{n\times q})$, for $dt$-almost every $0 \le t \le T$, we almost surely have
\begin{align*}
 &  \espc{t}{d_{\bR^n\times\bR^{n\times q}}((Y_{\td},Z_{\td}),(Y'_{\td},Z'_{\td}))^2} 
 =  \espc{t}{\big( \vertii{ Y_{\td}-Y'_{\td}}^2 + \vertiii{Z_{\td}-Z'_{\td}}^2\big) } \\ &\qqq = \espc{t}{%
\int_t^{\Td }\big( \vertii{ Y_s-Y'_s}^2 + \vertiii{Z_s-Z'_s}^2\big) \rho_t(ds)},
\end{align*}
where $\rho_t(ds) = \delta_{t+\theta}(ds)$ is the Dirac measure at $t+\theta$, with mass $1$.  

\noindent
\emph{(ii) Expected shortfall and FVA, KVA application:} 
$n=2$, with ABSDE solution $(Y^1,Z^1) = (\FVA,Z^\FVA)$ and $(Y^2,Z^2)=(\KVA,Z^\KVA)$, $E=\R,$ $\A(t,(Y^1,Y^2),(Z^1,Z^2))=\int_t^{\td} Z^1_s dW_s$, hence $\mes{Y}{Z}{t}:=\cL_t(\int_t^{\td} Z^1_s dW_s)$, and $f(t,y,z,\mu) = \tilde f(t,y,z,\ES^\alpha(\mu))$ for some $\alpha \in (0,1)$, where $\ES^\alpha(\mu):=\frac{1}{1-\alpha}\int_\alpha^1 \VaR^p(\mu) dp$  is the Expected Shortfall at level $\alpha$ of $\mu$, and $\VaR^\alpha(\mu) = \inf\{x \in \R : \mu((-\infty,x]) \ge \alpha\}$ is the quantile of $\mu$ at level $\alpha$.  The capital at risk of an investment bank can be modeled as an expected shortfall of its future trading gains/losses, with law $\mu$. The variation margin is a tracker of the mark-to-market of a bank's derivative portfolio, needing to be posted by the bank as collateral to its clients. As explained in \citet[Chapter VII]{crepey2026xva},
the fungibility between variation margin and capital at risk leads to an ABSDE of the above form (extended to a jump-diffusion setup encompassing the defaults of the clients of the bank) for the bank's FVA and KVA, i.e.\ the costs for the bank of funding its variation margin and of remunerating its shareholders for their capital at risk.

Lemma \ref{lem:mu prog} provides the progressive process $\mesp{Y}{Z}$ satisfying \eqref{eq:m conditional law}. Regarding \eqref{eq:H Lip}, for any $Z,Z'\in\cH^2(\F,\bR^{2\times q})$, for $dt$-almost every $0\le t\le T$, we almost surely have
\begin{align*}
 &  \espc{t}{d_{\bR}(\int_t^{\td} Z^1_s dW_s,\int_t^{\td} (Z')^1_s dW_s)^2   
} = \espc{t}{\left|\int_t^{\td} Z^1_s dW_s - \int_t^{\td} (Z')^1_s dW_s\right|^2} \\ &= \espc{t}{\int_t^{\td } \vertiii{Z^1_s-(Z')^1_s}^2ds} \le \espc{t}{\int_t^{\Td } \vertiii{Z_s-Z'_s}^2 \rho_t(ds)},
\end{align*}
where $\rho_t(ds)$ is the Lebesgue measure on $[t,\td]$, with mass $\theta$.

\noindent
\emph{(iii) Expected shortfall and MVA application:} The initial margin is an additional, segregated layer of collateral, posted by the bank as a guarantee against the gap risk of insufficient variation margin. Under the stylized specification considered in \citet[Section 3.1]{AgarwalDeMarcoGobetLopezNoubiagainZhou18} %
the claim value $Y$, including the cost of funding initial margin, satisfies an ABSDE with $n=q=1$, $E=\R$ and $\A(t,Y,Z)=Y_t-Y_{\td}$ for some $\theta\ge 0$. Extending the claim value by $Y_s=Y_T$ after maturity, this loss equals $Y_t-Y_{(t+\theta)\wedge T}$;
hence
$\mes{Y}{Z}{t} = \cL_t(Y_t-Y_{\td})$, and $f(t,y,z,\mu) = \tilde f(t,y,z,\ES^\alpha(\mu))$.

Lemma \ref{lem:mu prog} provides the progressive process $\mesp{Y}{Z}$ satisfying \eqref{eq:m conditional law}. Regarding \eqref{eq:H Lip}, for any $Y,Y'\in\cH^2(\F,\bR)$, for $dt$-almost every $0\le t\le T$, we almost surely have
\begin{align*}
 & \espc{t}{d_{\bR }( Y_t-Y_{\td},Y'_t-Y'_{\td})^2} 
 \le  2\espc{t}{\big( \vertii{ Y_{\td}-Y'_{\td}}^2 + \vertiii{Y_{t}-Y'_{t}}^2\big) } \\ &\qqq = \espc{t}{%
\int_t^{\Td } \vertii{ Y_s-Y'_s}^2  \rho_t(ds)},
\end{align*}
where $\rho_t(ds) = 2\delta_{t }(ds)+2\delta_{t+\theta}(ds)$, with mass 4.

\end{ex}

\brem\label{rem:general rho}
Note that \eqref{eq:control mu} is a Lipschitz-like assumption on $m$, the Lipschitz constant being hidden in
$\rho_t$. %
\erem

\subsection{Existence, Uniqueness and A Priori Estimates}

Let $f$ and $\mesf$ satisfy Assumptions \ref{h:ass f}(ii)-(iii). The composite generator
\begin{align}\label{eq:G}
\theF_t(Y,Z):=f(t,Y_t,Z_t,m_t(Y,Z))
\end{align}
is a generalized anticipated generator in the sense of
\citet{yang2013some}. The following estimate verifies their integrated
Lipschitz condition.

\bl\label{lem calcul f}
Let $f$ and $\mesf$ satisfy Assumptions \ref{h:ass f}(ii)-(iii). Then, for any $\beta \ge 0$ and any $(Y,Z ),(Y',Z ') ,(\tilde Y,\tilde Z),(\tilde Y',\tilde Z') \in \cH^2(\F,\bR^n\times \R^{n\times q})$, we have, for any $t \in [0,T]$,
\begin{align*}
&\Vert f(\cdot,Y_\cdot,Z _\cdot,\mes{\tilde Y}{\tilde Z}{\cdot}) - f(\cdot,Y_\cdot^\prime,Z _\cdot^\prime,\mes{\tilde Y'}{\tilde Z'}{\cdot}) \Vert_{\cH^2_\beta (t,T)}^2 \\
&\le 3\Lambda^2 \left(\Vert Y-Y^\prime\Vert_{\cH^2_\beta (t,T)}^2+\Vert Z -Z ^\prime \Vert_{\cH^2_\beta (t,T)}^2+%
\Lambda\Vert \tilde Y-\tilde Y' \Vert_{\cH^2_\beta(t,\Td)}^2 + %
\Lambda \Vert \tilde Z-\tilde Z'\Vert_{\cH^2_\beta(t,\Td)}^2 \right).
\end{align*}
In particular,
\begin{align*}
\Vert \theF(Y,Z)-\theF(Y',Z') \Vert_{\cH^2_\beta(t,T)}^2 &= \Vert f(\cdot,Y_\cdot,Z _\cdot,\mes{Y}{Z}{\cdot}) - f(\cdot,Y_\cdot^\prime,Z _\cdot^\prime,\mes{Y'}{Z'}{\cdot}) \Vert_{\cH^2_\beta (t,T)}^2  \\&\le 3 (%
{\Lambda}+1)\Lambda^2 \left(\Vert Y-Y^\prime \Vert^2_{\cH^2_\beta(t,\Td)} + \Vert Z -Z ^\prime \Vert^2_{\cH^2_\beta(t,\Td)}\right).
\end{align*}
\el

\proof
Using Assumption \ref{h:ass f}(ii)-(iii), we compute
\begin{align}
&\esp{\int_t^T e^{\beta s} \left|f(s,Y_s,Z _s,\mes{\tilde Y}{\tilde Z}{s}) - f(s,Y'_s,Z '_s,\mes{\tilde Y'}{\tilde Z'}{s})\right|^2 ds} \notag\\
&\le 3\Lambda^2 \esp{\int_t^T e^{\beta s}\left(|Y_s-Y'_s|^2 + |Z _s-Z '_s|^2 + \mathcal{W}_2(\mes{\tilde Y}{\tilde Z}{s},\mes{\tilde Y'}{\tilde Z'}{s})^2\right) ds } \notag\\
&= 3\Lambda^2\left(\Vert Y -Y'\Vert_{\cH^2_\beta (t,T)}^2 + \Vert Z -Z '\Vert_{\cH^2_\beta (t,T)}^2\right.\notag\\
&\qquad\left.{}+ \esp{\int_t^T e^{\beta s}\mathcal{W}_2(\mes{\tilde Y}{\tilde Z}{s},\mes{\tilde Y'}{\tilde Z'}{s})^2 ds }\right) \notag\\ 
&\le 3\Lambda^2 \left(\Vert Y-Y'\Vert_{\cH^2_\beta (t,T)}^2+\Vert Z -Z ' \Vert_{\cH^2_\beta (t,T)}^2 %
+\right.\notag\\&\left.\quad  \esp{\int_t^T e^{\beta s}\espc{s}{%
\int_s^{\Td } \left(\vertii{\tilde Y_r-\tilde Y'_r}^2 + \vertiii{\tilde Z_r-\tilde Z'_r}^2\right) \rho_s(dr)} ds}\right)\notag\\  
&\le 3\Lambda^2 \left(\Vert Y-Y'\Vert_{\cH^2_\beta (t,T)}^2+\Vert Z -Z ' \Vert_{\cH^2_\beta (t,T)}^2 %
+\right.\notag\\&\left.\quad  \esp{\int_t^T \espc{s}{%
\int_s^{\Td } e^{\beta r}\left(\vertii{\tilde Y_r-\tilde Y'_r}^2 + \vertiii{\tilde Z_r-\tilde Z'_r}^2\right) \rho_s(dr)} ds}\right)\notag\\
&\le 3\Lambda^2 \left(\Vert  Y-Y'\Vert_{\cH^2_\beta (t,T)}^2+\Vert Z -Z ' \Vert_{\cH^2_\beta (t,T)}^2\right.\notag\\
&\qquad\left.{}+\Lambda\Vert \tilde Y-\tilde Y' \Vert_{\cH^2_\beta(t,\Td)}^2 + %
\Lambda \Vert \tilde Z-\tilde Z'\Vert_{\cH^2_\beta(t,\Td)}^2 \right),
\label{calcul f Lip}
\end{align}
where we used \eqref{e:h kernel} for the last inequality. \finproof

\bcor \label{cor:h Yang Eliott}
Let $f$ and $\mesf$ satisfy Assumptions \ref{h:ass f}(ii)-(iii). Then Assumptions (H3), (H4), (H5) from \cite{yang2013some} are satisfied by the composite generator \eqref{eq:G}, that is
\begin{itemize}
    \item[(H3) -- ] $\theF(t,Y,Z) = f(t,Y_t,Z_t,m_t(Y,Z))$ is $\cF_t$-measurable for any $t \in [0,T]$ and any $(Y,Z) \in \cH^2(\F,\R^n)\times\cH^2(\F,\R^{n\times q})$,
    \item[(H4) -- ] For any $\beta \ge 0$ and for any $(Y,Y',Z,Z') \in \cH^2(\F,\R^n)^2 \times \cH^2(\F,\R^{n\times q})^2$, we have $$\Vert \theF(\cdot,Y,Z) - \theF(\cdot,Y',Z') \Vert_{\cH^2_\beta(t,T)}^2 \le C
    \left(\Vert Y-Y'\Vert_{\cH^2_\beta(t,\Td)}^2 + \Vert Z-Z'\Vert_{\cH^2_\beta(t,\Td)}^2\right),$$
    \item[(H5) -- ] We have $\Vert \theF(\cdot,0,0) \Vert_{\cH^2(T)}^2 < \infty$. 
\end{itemize}
\ecor
\proof
Fix $\beta \ge 0$, $t \in[0,T]$ and $(Y,Y',Z,Z') \in \cH^2(\F,\R^n)^2 \times \cH^2(\F,\R^{n\times q})^2$. Assumption (H3) is trivially satisfied in our setting, while (H4)  (for $C:=3\Lambda^2(\Lambda+1)$) is a consequence of the previous lemma. Last, (H5) is in force by Assumption \ref{h:ass f}-(ii), as $\theF(\cdot,0,0) = f(\cdot,0,0,m_\cdot(0,0))$.
\finproof

\medskip\noindent Under Assumption \ref{h:ass f}, since the terminal condition $Y_t=\Phi_t$ on $[T,\Td]$ has finite $\cS_2(T,\Td)$ norm, we have the classical result that a solution $(Y,Z) \in \cH^2(\F,\bR^n \times \bR^{n \times q})$ is in fact in $\cS^2(\F,\bR^n) \times \cH^2(\F, \bR^{n\times q})$: 
see e.g. \cite[Theorem 3.2]{yang2013some}.
\begin{pro}\label{pro: H to S}
For $(f,\Phi,\Psi,\mesf)$ satisfying Assumption \ref{h:ass f}, let
$(Y,Z)$ be an $\cH^2(\F,\bR^n)\times\cH^2(\F,\bR^{n\times q})$
solution to \eqref{e:absde}. Then $Y\in\cS^2(\F,\bR^n)$.
\end{pro}

\medskip\noindent We now state the a priori estimates satisfied for general ABSDEs. Under Assumption \ref{h:ass f}, they follow from \citet[Proposition 3.4]{yang2013some}.

\begin{pro}\label{ABSDE a priori}
For $i=1,2$, let $(Y^i,Z^i)\in\cH^2(\F,\bR^n\times\bR^{n\times q})$
solve \eqref{e:absde} with parameters
$(f^i,\Phi^i,\Psi^i,m^i)$ satisfying Assumption~\ref{h:ass f}, with
the Lipschitz and kernel admissibility constants bounded by $\Lambda^i$.
Set $\delta Y=Y^1-Y^2$, $\delta Z=Z^1-Z^2$,
$\delta\Phi=\Phi^1-\Phi^2$, $\delta\Psi=\Psi^1-\Psi^2$, and
\[
\delta_2f_t
=f^1(t,Y^2_t,Z^2_t,m^1_t(Y^2,Z^2))
 -f^2(t,Y^2_t,Z^2_t,m^2_t(Y^2,Z^2)).
\]
Fix $\beta=8+24(\Lambda^1)^2(\Lambda^1+1)$. There exists $\K=\K(T,\theta,\Lambda^1)$ such that
\begin{align}
&\label{eq: delta Y}\Vert \delta Y \Vert_{\cH^2_\beta (T)}^2 + \Vert \delta Z \Vert_{\cH^2_\beta (T)}^2 \le \K\left(\Vert\delta\Phi\Vert_{\cS^2_\beta(T,\Td )}^2 + \Vert\delta_2 f\Vert_{\cH^2_\beta (T)}^2 + \Vert \delta\Psi\Vert_{\cH^2_\beta (T,\Td )}^2\right).
\end{align} 
In addition, there exists a real constant $\K =\K(T, \theta, \Lambda^1)$ such that
\beql{sup,T}
\Vert\delta Y\Vert_{\cS^2_\beta (T)}^2
\le \K \left(\Vert\delta_2 f\Vert_{\cH^2_\beta (T)}^2+\Vert\delta\Phi\Vert_{\cS^2_\beta (T,\Td )}^2+\Vert\delta\Psi\Vert_{\cH^2_\beta (T,\Td )}^2\right).
\eeql
\end{pro}
\proof
Observe that $(Y^i,Z^i), i=1,2$ solve the following ABSDEs
\begin{align*}
&Z^i_t = \Psi^i_t\sp  t \in (T, \Td ] \text{ and, for } t \in [0,\Td ], \\
&Y^i_t = \Phi^i_{t \vee T} + \int_{t \wedge T}^T \hat \theF(s,Y^i,Z^i) + \varphi^i_s ds - \int_{t \wedge T}^T Z^i_s d W_s,
\end{align*}
where $\hat \theF(t,Y,Z) := \theF^1(t,Y,Z) - \theF^1(t,0,0)$, $\varphi^1_t = \theF^1(t,0,0)$ and $\varphi^2_t = \theF^2(t,Y^2,Z^2) - \theF^1(t,Y^2,Z^2) + \theF^1(t,0,0)$ (recall \eqref{eq:G}). By Corollary \ref{cor:h Yang Eliott}, $\hat \theF$ satisfy to (H3) and (H4) from \cite{yang2013some}, and to $\hat \theF(t,0,0) = 0$. Applying \cite[Proposition 3.4, Eqn. (3.3)]{yang2013some}, we obtain, for $\beta=8+24(\Lambda^1)^2(\Lambda^1+1)$,
\begin{align*}
&\|\delta Y\|_{\cH^2_\beta(T)}^2 + \|\delta Z\|_{\cH^2_\beta(T)}^2 \\ \le& \K \left(\esp{e^{\beta T}|\delta \Phi_T|^2} + \|\delta \Phi\|_{\cH^2_\beta(T,\Td)}^2 + \|\delta \Psi\|_{\cH^2_\beta(T,\Td)}^2 + \|\delta_2 f \|_{\cH^2_\beta(T)}^2 \right) \\
\le& \K\left(\|\delta \Phi\|_{\cS^2_\beta(T,\Td)}^2 + \|\delta \Psi\|_{\cH^2_\beta(T,\Td)}^2 + \|\delta_2 f \|_{\cH^2_\beta(T)}^2 \right)
\end{align*}
where we observed that $\varphi^1-\varphi^2 = \delta_2 f$. Similarly, from \cite[Proposition 3.4, Eqn. (3.4)]{yang2013some} and by equivalence of weighted and unweighted norms, we get
\begin{align*}
    \|\delta Y\|_{\cS^2_\beta(T)}^2 \le \K\left(\|\delta \Phi\|_{\cS^2_\beta(T,\Td)}^2 + \|\delta \Psi\|_{\cH^2_\beta(T,\Td)}^2 + \|\delta_2 f  \|_{\cH^2_\beta(T)}^2 \right).
\quad\finproof
\end{align*}

\begin{cor}
Let $(f^\alpha, \Phi^\alpha, \Psi^\alpha, \mesf^\alpha, \alpha \in \bR) $ be a family of parameters satisfying  Assumption \ref{h:ass f} with $\Lambda$ independent of $\alpha$. Assume that, for each $\alpha\in\bR$, there exists an $\cH^2(\F,\bR^n) \times \cH^2(\F,\bR^{n\times q})$ solution $(Y^{\alpha}, Z^{\alpha})$ to the ABSDE \eqref{e:absde} with parameters $(f^\alpha, \Phi^\alpha, \Psi^\alpha, \mesf^\alpha)$.
Assume in addition that, as $\alpha \rightarrow \alpha_0\in\R$, we have
\begin{align*} 
 & \left\Vert f^\alpha\left(\cdot,Y^{\alpha_0},Z^{\alpha_0},\mesf^{\alpha}_{\cdot}(Y^{\alpha_0},Z^{\alpha_0})\right)-f^{\alpha_0}\left(\cdot,Y^{\alpha_0},Z^{\alpha_0},\mesf^{\alpha_0}_{\cdot}(Y^{\alpha_0},Z^{\alpha_0})\right)\right\Vert_{\cH^2(T)} \to 0, \\
&\Vert\Phi^\alpha-\Phi^{\alpha_0}\Vert_{\cS^2(T,\Td )} \to 0, \mbox{ and } \Vert\Psi^\alpha-\Psi^{\alpha_0}\Vert_{\cH^2(T,\Td )} \to 0.
\end{align*}
Then the function $\alpha \rightarrow (Y^{\alpha}, Z^{\alpha})$ from $\bR$ to $\cS^2(\F,\bR^{n})\times \cH^2(\F,\bR^{n \times q})$ is continuous at $\alpha_0$.
\end{cor}
 \proof We have
 \begin{align*}
 \|Y^\alpha-Y^{\alpha_0}\|_{\cS^2}^2
&\le
\|Y^\alpha-Y^{\alpha_0}\|_{\cS^2(T)}^2
+
 \|\Phi^\alpha-\Phi^{\alpha_0}\|_{\cS^2(T,\Td)}^2,\\
\|Z^\alpha-Z^{\alpha_0}\|_{\cH^2}^2
&=
\|Z^\alpha-Z^{\alpha_0}\|_{\cH^2(T)}^2
+\|\Psi^\alpha-\Psi^{\alpha_0}\|_{\cH^2(T,\Td)}^2.
 \end{align*}
 The second terms on the right-hand sides converge to $0$ by assumption, while the first terms converge to $0$ as an immediate consequence of the a priori estimates \eqref{eq: delta Y}-\eqref{sup,T} applied with $(f^1,\Phi^1,\Psi^1,\mesf^1)=(f^\alpha,\Phi^\alpha,\Psi^\alpha,\mesf^\alpha)$ and $(f^2,\Phi^2,\Psi^2,\mesf^2)=(f^{\alpha_0},\Phi^{\alpha_0},\Psi^{\alpha_0},\mesf^{\alpha_0})$, using the equivalence of the $\cH^2$ (resp. $\cS^2$) and $\cH^2_\beta$ (resp. $\cS^2_\beta$) norms and noting that $\delta_2 f$, $\delta\Phi$ and $\delta\Psi$ all converge to $0$ as $\alpha \to \alpha_0$ by assumption.\ \finproof

 \medskip\noindent We conclude this section with well-posedness results for the ABSDEs \eqref{e:absde}. Again, under Assumption \ref{h:ass f}, using Corollary \ref{cor:h Yang Eliott}, existence and uniqueness follow from
\citet[Theorem~3.2]{yang2013some} (see also \citet[Proposition~3.7 and Remark~3.8]{cheridito2017bse}). But the following Picard construction of a solution will prove useful for the rest of the paper.

For $(\tilde Y,\tilde Z)\in\cH^2(\F,\bR^n\times\R^{n\times q})$,
define $\Gamma(\tilde Y,\tilde Z)=(Y,Z)$ as the solution on $[0,T]$
of the classical BSDE with terminal condition $\Phi_T$ and driver
$f(t,y,z,m_t(\tilde Y,\tilde Z))$, extended by $(\Phi,\Psi)$ on
$[T,\Td]$. Lemma~\ref{lem calcul f} gives
\[
\|f(\cdot,0,0,m_\cdot(\tilde Y,\tilde Z))\|_{\cH^2(T)}^2
\le 2\|f(\cdot,0,0,m_\cdot(0,0))\|_{\cH^2(T)}^2
 +2\Lambda^3\|(\tilde Y,\tilde Z)\|_{\cH^2}^2.
\]
Thus $\Gamma$ is well defined by
\citet[Theorem~2.1]{el1997backward}, and its first component belongs
to $\cS^2(\F,\bR^n)$.

\bt\label{th:ex uni}
Let $(f,\Phi,\Psi,m)$ satisfy Assumption~\ref{h:ass f}.
\par\smallskip\noindent \textbf{(i)} The ABSDE \eqref{e:absde} admits a unique
$\cS^2(\F,\bR^n)\times\cH^2(\F,\bR^{n\times q})$ solution $(Y,Z)$.
It is the unique fixed point of $\Gamma$, which is a contraction
for a sufficiently large exponential weight $\beta$.
\par\smallskip\noindent \textbf{(ii)} For any
$(Y^0,Z^0)\in\cH^2(\F,\bR^n\times\R^{n\times q})$, the iterates
$(Y^{k+1},Z^{k+1})=\Gamma(Y^k,Z^k)$ converge to $(Y,Z)$ in $\cH^2$
and $dt\otimes d\mathbb P$-almost everywhere.
Moreover, $(Y^k)_{k\ge1}$ converges to $Y$ in $\cS^2(\FT,\bR^n)$.
\et
\proof
{\rm
 {(i)}} %
Note that a pair $(Y,Z)$ is a fixed point of $\Gamma$ if and only if it solves the ABSDE. We prove that $\Gamma$  is a contraction of $(\cH^2(\F,\bR^n\times\R^{n\times q}), \Vert \cdot \Vert_{\beta})$, for $\beta$ large enough, which will be enough to obtain the existence and uniqueness of an $\cH^2(\F,\bR^n\times\R^{n\times q})$ solution to \eqref{e:absde}. Then, by Proposition \ref{pro: H to S}, we obtain that $(Y,Z) \in \cS^2(\F,\bR^n) \times \cH^2(\F,\bR^{n \times q})$, proving (i).

For $(\tilde{Y},\tilde{Z}),(\tilde{Y}',\tilde{Z}') \in \cH^2(\F,\bR^n \times \bR^{n\times q})$, we set $(Y,Z) \eqdef  \Gamma  (\tilde{Y},\tilde{Z})$, $(Y',Z') \eqdef   \Gamma (\tilde{Y}',\tilde{Z}')$, $\delta Y \eqdef  Y-Y'$, $\delta Z \eqdef  Z-Z'$, $\delta   \tilde{Y} \eqdef  \tilde{Y}-\tilde{Y}'$ and $\delta   \tilde{Z} \eqdef  \tilde{Z}-\tilde{Z}'$. Note that $\delta   Y = \delta   Z = 0$ on $(T,\Td ]$, so that in particular $\Vert(\delta   Y, \delta   Z)\Vert_{\cH^2_\beta} = \Vert(\delta   Y, \delta   Z)\Vert_{\cH^2_\beta(T)}$.
By the Itô formula, the Cauchy-Schwarz inequality, and the Young inequality, we have, as also $Y_T=Y'_T=\Phi_T$ (cf.\ the beginning of the proof of Proposition \ref{ABSDE a priori}),
\begin{align*}
&|\delta Y_0|^2  + \int_0^{T} e^{\beta s} \left(\beta|\delta Y_s|^2 + |\delta Z_s|^2\right)ds \\
&= 2\int_0^T e^{\beta s}    \delta Y^\top_s \big( f(s,Y_s,Z_s,\mes{\tilde Y}{\tilde Z}{s})-f(s,Y^\prime_s,Z^\prime_s,\mes{\tilde Y'}{\tilde Z'}{s})\big) ds  \\ &\qqq -2\int_0^T e^{\beta s} \delta Y_s^{\top} \delta Z_s dW_s \\
&\leq  \int_0^T e^{\beta s}   (\frac\beta 2 |\delta Y_s|^2 + \frac{2}{\beta}|f(s,Y_s,Z_s,\mes{\tilde Y}{\tilde Z}{s})-f(s,Y^\prime_s,Z^\prime_s,\mes{\tilde Y'}{\tilde Z'}{s})|^2 )ds \\
&\qqq -2\int_0^T e^{\beta s} \delta Y_s^{\top} \delta Z_s dW_s.
\end{align*}
Hence we obtain by Assumption \ref{h:ass f}, with $\Lambda$ the Lipschitz constant of $f$,
\begin{align*}
& \esp{\int_0^{T} e^{\beta s} (\frac{\beta}{2}|\delta Y_s|^2+|\delta Z_s|^2)ds} \\
&\le  \frac{2}{\beta}\esp{\int_0^T e^{\beta s}|f(s,Y_s,Z_s,\mes{\tilde Y}{\tilde Z}{s})-f(s,Y^\prime_s,Z^\prime_s,\mes{\tilde Y'}{\tilde Z'}{s})|^2ds} \\
& \le \frac{6\Lambda^2}{\beta} \esp{\int_0^T e^{\beta s}(|\delta Y_s|^2 + |\delta Z_s|^2) ds} + \frac{6\Lambda^3}{\beta} \esp{\int_0^{\Td} e^{\beta s}(|\delta   \tilde{Y}_s|^2+|\delta   \tilde{Z}_s|^2) ds}. %
\end{align*}
For $\beta>2 \vee (6 \Lambda^2 + 12 \Lambda^3)%
$, this implies
\beql{e:contrac}
\Vert (\delta Y,\delta Z) \Vert_{\cH^2_\beta}^2 = \Vert (\delta Y,\delta Z) \Vert_{\cH^2_\beta(T)}^2 
&\le \frac{6\Lambda^3}{\beta-6\Lambda^2}%
 \Vert (\delta   \tilde{Y},\delta   \tilde{Z}) \Vert_{\cH^2_\beta}^2 \le \frac12 \Vert (\delta   \tilde{Y},\delta   \tilde{Z}) \Vert_{\cH^2_\beta}^2 ,
\eeql
which shows that $\Gamma$  is a contraction of $\cH^2(\F,\bR^n\times\R^{n\times q})$, hence \eqref{e:absde} admits a unique $\cH^2(\F,\bR^n\times\R^{n\times q})$ solution.
{\rm
\hfill\break
{(ii)}} %
First, from the Banach fixed-point theorem, $(Y^k,Z^k)$ converges to $(Y,Z)$ in $\cH^2_\beta$, where $\beta=8+24\Lambda^2(\Lambda+1)>2 \vee (6 \Lambda^2 + 12 \Lambda^3)$.
From \eqref{e:contrac}, Fubini-Tonelli's theorem  and the Cauchy-Schwarz inequality, we obtain
\begin{align*}
    &\esp{\int_0^{\Td} \sum_{k \ge 0}\left(|Y^{k+1}_t-Y^k_t|+|Z^{k+1}_t-Z^k_t| \right)dt} \\ &\qquad= \sum_{k \ge 0} \esp{\int_0^{\Td} \left(|Y^{k+1}_t-Y^k_t|+|Z^{k+1}_t-Z^k_t|\right)dt } \\ &\qquad\le \sqrt{2(\Td)}\sum_{k \ge 0} \Vert (Y^{k+1}-Y^k,Z^{k+1}-Z^k) \Vert_{\cH^2_\beta} \\ &\qquad\le \sqrt{2(\Td)} \Vert (Y^1-Y^{0},Z^1-Z^{0}) \Vert_{\cH^2_\beta} \sum_{k \ge 0} 2^{-\frac k 2} \\ &\qquad< \infty,
\end{align*}
so that $\sum_{k \ge 0} \left(|Y^{k+1}-Y^k|+|Z^{k+1}-Z^k|\right) < \infty$ almost everywhere. Hence the sequence $(Y^k,Z^k)$ is a Cauchy (hence convergent) sequence almost everywhere, and its limit is identified with $(Y,Z)$ by the convergence in $\cH^2$.

To prove the convergence of $(Y^k)_{k\ge1}$ in $\cS^2(\FT ,\R^n)$, we apply the estimate \eqref{sup,T} to the two classical BSDEs defining $(Y^{k+1},Z^{k+1})= \Gamma (Y^k,Z^k)$ and $(Y^k,Z^k)= \Gamma (Y^{k-1},Z^{k-1})$. As the terminal conditions coincide, this yields, for some constant $C\ge0$ independent of $k$,
\begin{align*}
\Vert  Y^{k+1}-Y^k \Vert_{\cS^2_\beta(T)}^2
&\le C\Vert f(\cdot,Y^k,Z^k,\mes{Y^k}{Z^k}{\cdot})-f(\cdot,Y^k,Z^k,\mes{Y^{k-1}}{Z^{k-1}}{\cdot})\Vert_{\cH^2_\beta(T)}^2 \\
&\le C\Lambda^3\Vert (Y^k-Y^{k-1},Z^k-Z^{k-1}) \Vert_{\cH^2_\beta}^2 \\
&\le C\Lambda^3 2^{-k+1}\Vert (Y^1-Y^0,Z^1-Z^0) \Vert_{\cH^2_\beta}^2,
\end{align*}
where we used Assumption \ref{h:ass f} and \eqref{e:contrac}. Hence $\sum_{k\ge1}\Vert Y^{k+1}-Y^k \Vert_{\cS^2_\beta(T)}<\infty$, so $(Y^k)_{k\ge1}$ is Cauchy in the Banach space $\cS^2(\FT ,\R^n)$. Since already $(Y^k)_{k\ge1}$ converges to $Y$ in $\cH^2(\FT ,\R^n)$, this proves convergence also in $\cS^2(\FT ,\R^n)$. \finproof

\section{Markovian ABSDEs}\label{s:markov}

When the randomness in the data is driven by an underlying Markov factor process $X$, we seek representations of the anticipated term and the solution $(Y,Z)$ as deterministic functions of time and the current factor state. The resulting regularity estimates are used to analyze the time-discretization scheme in Section~\ref{se:approx}.

The key ABSDE technical challenge in the Markovian case is to establish that the anticipated term inherits the Markov property. This requires showing that conditional distributions of functionals of future paths can be expressed as deterministic (measure valued) functions of the current state, despite their apparent dependence on future randomness. %

We consider the following Markovian ABSDE setup: For $(t,x) \in [0,T ] \times \bR^d$,
\beql{e:mabsde}
& X_s = x + \int_t^{s} b(r,X_r) dr + \int_t^{s} \sigma(r,X_r) dW_r, \quad s \in [t,\Td ], \\
&Y_s = \Phi(s \vee T,X_{s \vee T}) + \int_{s \wedge T}^T f(r,X_r,Y_r,Z_r,\mestx{t}{x}{Y}{Z}{r}) dr\\
&\qquad {}- \int_{s \wedge T}^T Z_r d W_r, \quad s \in [t,\Td ], \\
&Z_s = \Psi(s,X_{s \vee T}), \quad s \in (T, \Td ],
\eeql
for measurable maps $(b,\sigma)  : [0,\Td ] \times \R^d \to \R^d \times \R^{d \times q}$, $ (\Phi,\Psi)  : [0,\Td ] \times \R^d \to \R^n \times \R^{n \times q}$, $f : [0,T] \times \R^d \times \R^n \times \R^{n \times q} \times \cP_2(E)\to \R^n$ and $\mesf : [0,T]\times\bR^d\times\bH^2(\F,\bR^n \times \bR^{n\times q}) \to \bH^0(\F,\cP_2(E))$, where $d\ge 1$ is an integer.

If $(X,Y,Z)$ solves \eqref{e:mabsde}, we extend the processes to $[0,t)$ by setting $X_s=x$, $Z_s=0$, and by defining
$(Y_s)_{0\le s\le t}$ as the unique solution of the deterministic anticipated equation
$$
Y_s=Y_t+\int_s^t
f(r,x,Y_r,0,\mestx{t}{x}{Y}{Z}{r})\,dr,
\qquad 0\le s\le t,
$$
where existence and uniqueness of solutions to this ODE follow from the same contraction argument as in Theorem~\ref{th:ex uni}, applied on \([0,t]\) with \(Z=0\) on $[0,t]$ and $(Y,Z)$ solving \eqref{e:mabsde} on $[t,\Td]$ to be used for the anticipated term.

We denote by $\cF^{t} = (\cF^{t}_s)_{0 \le s \le \Td }$ the filtration such that, for all $0 \le s \le \Td$, $\cF^t_s$ is the usual augmentation of $\sigma(W_r-W_t, t \le r \le t \vee s)$. 

We say that the coefficients are standard Markovian parameters if they satisfy the following:
\bhyp\label{h:ass b sigma f}
\textbf{(i)} The maps $\Phi$ and $\Psi$ are continuous, such that \beql{e:lipterm}\esp{\sup_{T \le t \le \Td } \vertii{ \Phi(t,0) }^2 + \int_T^{\Td } \vertiii{\Psi(t,0)}^2 dt} < \infty,\eeql and there exists a real constant $\Lambda $ such that, for any $(t,x,x') \in [T,\Td ] \times \bR^d \times \bR^d$,
\begin{align*}
\vertii{\Phi(t,x)-\Phi(t,x')}+\vertiii{\Psi(t,x)-\Psi(t,x')}\le\Lambda|x-x'|. 
\end{align*}
Last, there exists a measurable map $\tilde\Psi : [T,\Td ] \times \R^d \to \R^{n \times d}$ such that $\Psi=\tilde\Psi\sigma$ holds on $[T,\Td ]$.
\par\smallskip\noindent \textbf{(ii)} For any $(t,x,x',y,y',z,z',\mu,\mu') \in [0,T] \times (\R^d)^2 \times (\R^n)^2\times (\R^{n \times q})^2 \times \cP_2(E)^2$, we have
\begin{align*}
&\left| f(t,x,y,z,\mu) - f(t,x^\prime,y^\prime,z^\prime,\mu^\prime) \right| \le \Lambda(|x-x^\prime|+|y-y^\prime|+|z-z^\prime|+\mathcal{W}_2(\mu,\mu^\prime)).
\end{align*}
In addition, $f(\cdot,0,0,0,\mestx{0}{0}{0}{0}{\cdot}) \in \bH^2(\F,\bR^n)$. %
\par\smallskip\noindent \textbf{(iii)} For every $(t,x)\in[0,T]\times\R^d$, $\mesf^{t,x}$ sends
$\cH^2(\F^{t},\mathbb R^n\times\mathbb R^{n\times q})$
into $\cH^0(\F^{t},\cP_2(E))$, and
Assumption~\ref{h:ass f}(iii) holds with $\F$ replaced by
$\F^{t}$, with the same kernel $\rho$ and constant $\Lambda$. In addition, we assume that, for any $(t,x),(t',x')\in[0,T]\times\R^d$ with $t \le t'$, and any $(Y,Z) \in \mathcal H^2(\F^{t'},\mathbb R^n\times\mathbb R^{n\times q})$,
\begin{align}
 \|\mathcal{W}_2\!\left(m^{t,x}(Y,Z),m^{t',x'}(Y,Z)\right)\|_{\mathcal H^2(T)}^2
 \le \Lambda\|X^{t,x}-X^{t',x'}\|_{\mathcal S^2}^2,
\end{align}
\par\smallskip\noindent \textbf{(iv)} The maps $b$ and $\sigma$ are continuous on $[0,\Td ]\times\bR^d$ and, for any $(t,x,x') \in [0,\Td ]\times(\bR^d)^2$,
\begin{align*}
&\left|b(t,x)-b(t,x^\prime)\right|+\left|\sigma(t,x)-\sigma(t,x^\prime)\right| \le \Lambda|x-x^\prime|, \\
& \left|b(t,x)\right|+\left|\sigma(t,x)\right| \leq \Lambda(1+|x|).
\end{align*}
\ehyp

\noindent
Under Assumption \ref{h:ass b sigma f}(iv), \citet*[Theorems 2.2 and 2.4]{touzi2012optimal} show that $X^{t ,x}$ is uniquely defined in $\cS^2(\F^{t},\bR^d) \subset \cH^2(\F^{t},\bR^d)$, satisfying
\begin{align}
\label{eq: norme X} &\Vert X^{t,x} \Vert_{\cS^2}^2 \le C(1+|x|^2), \\
\label{eq: norm X-X'} &\Vert X^{t,x}-X^{t',x'} \Vert_{\cS^2}^2 \le C(|x-x'|^2+(1+|x|^2+|x'|^2)|t-t'|).
\end{align} 

\subsection{Existence, Uniqueness and Markovian estimates}

In the next result, we show how Assumption \ref{h:ass b sigma f} implies Assumption \ref{h:ass f}, so that Theorem \ref{th:ex uni} applies to the Markovian case.

\bt\label{th:ex uni marko}
Under Assumption \ref{h:ass b sigma f}, for any $(t ,x) \in [0,T ] \times \R^d$, 
the system \eqref{e:mabsde} admits a unique $\cS^2(\F^{t},\R^d)\times\cS^2(\F^{t},\R^n)\times\cH^2(\F^{t},\R^{n\times q})$ solution $(X^{t,x},Y^{t,x},Z^{t,x})$.
\et
\proof
Let $\Phi^{t,x} \eqdef  \Phi(\cdot,X^{t,x}_\cdot)$, $\Psi^{t,x} \eqdef  \Psi(\cdot,X^{t,x}_\cdot)$ and, for $(\omega,s,y,z,\mu) \in \Omega \times [0,T] \times \R^n \times \R^{n \times q} \times \cP_2(E)$, $f^{t ,x}(\omega,s,y,z,\mu) \eqdef  f(s,X^{t ,x}_s(\omega),y,z,\mu)$. Note that $f^{t,x}$ is $Prog^t \otimes \cB^n \otimes \cB^{n\times q} \otimes \cB(\cP_2(E))$ measurable, where $Prog^t$ is the progressive sigma-algebra associated with $\F^t$. Then the equations \eqref{e:mabsde} for $(Y^{t,x},Z^{t,x})$ are of the form \eqref{e:absde} with initial time $0$ replaced by $t$, filtration $\F$ replaced by $\F^t$, Brownian motion $W$ replaced by $(W_s-W_t)_{t \le s \le \Td}$, and parameters $(f^{t,x},\Phi^{t,x},\Psi^{t,x},\mesf^{t,x})$. %
The proof of Theorem \ref{th:ex uni} will then apply verbatim, with
integrals over $[t,T]$ instead of $[0,T]$.

We now need to prove that Assumption \ref{h:ass f} holds (with filtration $\F^{t}$) in order to apply Theorem \ref{th:ex uni}.

Under Assumption \ref{h:ass b sigma f}(i), $\Phi^{t,x}$ and $\Psi^{t,x}$ are $\F^{t}$ adapted and continuous, 
and \eqref{eq: norme X} yields
\begin{align*}
\Vert \Phi^{t,x} \Vert^2_{\cS^2(T,\Td )} &= \esp{\sup_{T \le s \le \Td } |\Phi(s,X^{t ,x}_s)|^2} 
\\ &\le 2 \esp{\sup_{T \le s \le \Td } |\Phi(s,X^{t ,x}_s) - \Phi(s,0)|^2} + 2\esp{\sup_{T \le s \le \Td } |\Phi(s,0)|^2} \\
&\le 2\Lambda^2 \Vert X^{t,x} \Vert_{\cS^2}^2 + 2 \Vert \Phi(\cdot,0) \Vert_{\cS^2(T,\Td )}^2 < \infty,
\end{align*}
as well as
\begin{align*}
\Vert \Psi^{t,x} \Vert^2_{\cH^2(T,\Td )} &= \esp{\int_T^{\Td } |\Psi(s,X^{t ,x}_s)|^2 ds} \\
&\le 2 \esp{\int_T^{\Td } |\Psi(s,X^{t ,x}_s)-\Psi(s,0)|^2 ds} + 2\esp{\int_T^{\Td } |\Psi(s,0)|^2ds} \\
&\le 2 \Lambda^2 \Vert X^{t,x} \Vert_{\cH^2(T,\Td )}^2 + 2 \Vert \Psi(\cdot,0)\Vert_{\cH^2(T,\Td )}^2 < \infty.
\end{align*}
Hence Assumption \ref{h:ass f}(i) holds.

We have, for $(\omega,s,y,y',z,z',\mu,\mu') \in \Omega \times [0,T] \times (\R^n)^2 \times (\R^{n \times q})^2 \times (\cP_2(E))^2$,
\begin{align*}
&\left|f^{t ,x}(\omega,s,y,z,\mu)-f^{t ,x}(\omega,s,y',z',\mu')\right|  = \left|f(s,X^{t ,x}_s(\omega),y,z,\mu)-f(s,X^{t ,x}_s(\omega),y',z',\mu')\right| \\ 
&\quad\le \Lambda\left(|y-y'|+|z-z'|+\mathcal{W}_2(\mu,\mu')\right),  \\
&\esp{\int_0^T |f^{t ,x}(s,0,0,\mestx{t}{x}{0}{0}{s})|^2 ds}   = \esp{\int_0^T |f(s,X^{t ,x}_s,0,0,\mestx{t}{x}{0}{0}{s})|^2 ds} \\
&\quad\le 3\Lambda^2\Vert X^{t,x}\Vert^2_{\cH^2(T)} + 3\Lambda^2 \Vert \cW_2(m^{t,x}(0,0),m^{0,0}(0,0))\Vert_{\cH^2(T)}^2 \\ &\qquad+ 3 \Vert f(\cdot,0,0,0,\mestx{0}{0}{0}{0}{\cdot}) \Vert^2_{\cH^2(T)} \\
&\quad\le 3\Lambda^2\Vert X^{t,x}\Vert^2_{\cH^2(T)} + 3\Lambda^3 \Vert X^{t,x}-X^{0,0}\Vert_{\cS^2}^2 + 3 \Vert f(\cdot,0,0,0,\mestx{0}{0}{0}{0}{\cdot}) \Vert^2_{\cH^2(T)} \\
&\quad\le C(1+|x|^2) < \infty,
\end{align*}
so that Assumption \ref{h:ass f}(ii) holds, while Assumption \ref{h:ass f}(iii) holds by Assumption \ref{h:ass b sigma f}(iii).\\
In conclusion, $(f^{t,x},\Phi^{t,x},\Psi^{t,x},\mesf^{t,x})$ satisfies Assumption \ref{h:ass f}. Theorem \ref{th:ex uni} thus ensures existence and uniqueness of an $\cS^2(\F^t,\bR^n) \times \cH^2(\F^t,\bR^{n \times q})$ solution $(Y^{t,x},Z^{t,x})$ to the Markovian ABSDE \eqref{e:mabsde}.
The solution on $[t,\Td]$ is then uniquely extended to $[0,\Td]$ as explained below \eqref{e:mabsde}.\ \finproof

{%
\brem\label{rem:markov-terminal-integrability}
For the existence and uniqueness conclusion of Theorem~\ref{th:ex uni marko},
the spatial Lipschitz condition on $\Phi$ and $\Psi$ in
Assumption~\ref{h:ass b sigma f}(i) 
can be dropped provided \eqref{e:lipterm} is replaced by
\[
 \mathbb E\!\left[
 \sup_{T\leq s\leq\Td}|\Phi(s,X_s^{t,x})|^2
 +\int_T^{\Td}|\Psi(s,X_s^{t,x})|^2\,ds
 \right]<\infty\sp (t,x)\in[0,T]\times\mathbb R^d.
\]
The proof uses the terminal Lipschitz condition only to establish
this integrability. The subsequent regularity results retain their original
assumptions: terminal integrability alone does not imply Lipschitz dependence
on the initial state.
\erem
}

Using the stability estimate \eqref{eq: delta Y}-\eqref{sup,T} and the equivalence between weighted (with weight $\beta=8+24\Lambda^2(\Lambda+1)$, independent of $(t,x)$ and of the grid) and unweighted norms, we also obtain the following quadratic growth together with H\"older in time and Lipschitz in space dependence with respect to the initial condition.
\begin{pro}\label{markov a priori}
Under Assumption \ref{h:ass b sigma f}, for $(t,x) \in [0,T] \times \bR^d$, let $(X^{t,x},Y^{t,x},Z^{t,x})$ be the unique $\cS^2(\F^{t},\bR^d)\times\cS^2(\F^{t},\bR^n)\times\cH^2(\F^{t},\bR^{n\times q})$ solution to \eqref{e:mabsde} as per Theorem \ref{th:ex uni marko}. Then there exists a constant $C \ge 0$ such that, for all $(t,x) \in [0,T]\times\R^d$,
\beql{e:noprimes}
\Vert Y^{t,x} \Vert_{\cS^2}^2 + \Vert Z^{t,x} \Vert_{\cH^2}^2 \leq C(1+|x|^2).
\eeql
Moreover, there exists a constant $C' \ge 0$ %
such that, for all $(t,x),(t',x') \in [0,T] \times \R^d$,
\beql{e:primes}
\Vert Y^{t,x}-Y^{t',x'} \Vert_{\cS^2}^2 + \Vert Z^{t,x}-Z^{t',x'} \Vert_{\cH^2}^2 \leq C'(|x-x'|^2+(1+|x|^2+|x'|^2)|t-t'|).
\eeql
\end{pro}
\proof 
Note that $(Y,Z)=(0,0)$ is the unique $\cS^2(\F^t,\bR^n)\times\cH^2(\F^t,\bR^{n\times q})$ solution to \eqref{e:absde} with parameters $(f,\Phi,\Psi,\mesf)=(0,0,0,\mesf)$.\\
By construction of the deterministic extension on \([0,t)\), the extended pair \((Y^{t,x},Z^{t,x})\) solves \eqref{e:absde} on \([0,\Td]\), %
with parameters \((f^{t,x},\Phi^{t,x},\Psi^{t,x},\mesf^{t,x})\).\\
From the a priori estimates \eqref{eq: delta Y}-\eqref{sup,T}, with $\beta$ large enough, we obtain the existence of $\K \ge 0$ such that
\begin{align*} 
&\Vert Y^{t,x}\Vert_{\cS^2}^2 + \Vert Z^{t,x} \Vert_{\cH^2}^2
\le \Vert Y^{t,x}\Vert_{\cS^2(T)}^2 + \Vert Y^{t,x}\Vert_{\cS^2(T,\Td )}^2 + \Vert Z^{t,x} \Vert_{\cH^2(T)}^2 + \Vert Z^{t,x} \Vert_{\cH^2(T,\Td )}^2\\
& = \Vert Y^{t,x}\Vert_{\cS^2(T)}^2 + \Vert \Phi(\cdot,X^{t,x}_\cdot)\Vert_{\cS^2(T,\Td )}^2 + \Vert Z^{t,x} \Vert_{\cH^2(T)}^2 + \Vert \Psi(\cdot,X^{t,x}_\cdot) \Vert_{\cH^2(T,\Td )}^2\\
& \le \K \left(\Vert f(\cdot,X^{t,x}_\cdot,0,0,\mestx{t}{x  }{0}{0}{\cdot})\Vert_{\cH^2 (T)}^2 + \Vert\Phi(\cdot,X^{t,x}_\cdot)\Vert_{\cS^2(T,\Td )}^2+\Vert\Psi(\cdot,X^{t,x}_\cdot)\Vert_{\cH^2(T,\Td )}^2\right).%
\end{align*} 
We then compute, using Assumption \ref{h:ass b sigma f},
\begin{align*} 
&\Vert Y^{t,x}\Vert_{\cS^2}^2 + \Vert Z^{t,x} \Vert_{\cH^2}^2 \\ &\le \K\left(\Lambda^2 \Vert X^{t,x}\Vert_{\cH^2(T)}^2 + \Lambda^2 \Vert \cW_2(m^{t,x}(0,0),m^{0,0}(0,0))\Vert_{\cH^2(T)}^2\right.\\
&\qquad\left.{}+\Vert f(\cdot,0,0,0,\mestx{0}{0}{0}{0}{\cdot}) \Vert_{\cH^2(T)}^2 + \Lambda^2\Vert X^{t,x} \Vert_{\cS^2(T,\Td )}^2\right.\\&\left.\quad\quad\quad + \Vert \Phi(\cdot,0)\Vert_{\cS^2(T,\Td )}^2 + \Lambda^2\Vert X^{t,x}\Vert_{\cH^2(T,\Td )}^2 + \Vert \Psi(\cdot,0) \Vert_{\cH^2(T,\Td )}^2 \right)
\\
&\le \K\left( \Lambda^2(\Td+1) \Vert X^{t,x}\Vert_{\cS^2}^2 + \Lambda^3\Vert X^{t,x}-X^{0,0}\Vert_{\cS^2}^2 + \Vert f(\cdot,0,0,0,\mestx{0}{0}{0}{0}{\cdot}) \Vert_{\cH^2(T)}^2
\right.\\&\left.\quad\quad\quad
+ \Vert \Phi(\cdot,0)\Vert_{\cS^2(T,\Td )}^2 + \Vert \Psi(\cdot,0) \Vert_{\cH^2(T,\Td )}^2 \right) \\
&\le C(1+|x|^2),
\end{align*}
where we used \eqref{eq: norme X} for the last inequality. This proves \eqref{e:noprimes}.

To derive \eqref{e:primes}, we compute, similarly to \eqref{eq: delta Y}-\eqref{sup,T}, assuming without loss of generality that $t \le t'$,%
\begin{align*}
&\Vert Y^{t,x}-Y^{t',x'} \Vert_{\cS^2}^2 + \Vert Z^{t,x}-Z^{t',x'} \Vert_{\cH^2}^2 \\ \le& \Vert Y^{t,x}-Y^{t',x'} \Vert_{\cS^2(T)}^2 + \Vert \Phi(\cdot,X^{t,x})-\Phi(\cdot,X^{t',x'}) \Vert_{\cS^2(T,\Td )}^2 \\ &+ \Vert Z^{t,x}-Z^{t',x'} \Vert_{\cH^2(T)}^2 + \Vert \Psi(\cdot,X^{t,x})-\Psi(\cdot,X^{t',x'}) \Vert_{\cH^2(T,\Td )}^2 \\
\le& \K\left(\left\Vert\begin{aligned} &f(\cdot,X^{t,x},Y^{t',x'},Z^{t',x'},\mestx{t}{x}{Y^{t',x'}}{Z^{t',x'}}{\cdot})\\[-1mm]&{}-f(\cdot,X^{t',x'},Y^{t',x'},Z^{t',x'},\mestx{t'}{x'}{Y^{t',x'}}{Z^{t',x'}}{\cdot})\end{aligned}\right\Vert_{\cH^2(T)}^2 \right.\\&\left. + \Vert \Phi(\cdot,X^{t,x})-\Phi(\cdot,X^{t',x'}) \Vert_{\cS^2(T,\Td )}^2 + \Vert \Psi(\cdot,X^{t,x})-\Psi(\cdot,X^{t',x'}) \Vert_{\cH^2(T,\Td )}^2\right) \\
\le& \K\left(\Vert X^{t,x}-X^{t',x'}\Vert_{\cH^2(T)}^2 + \Vert \cW_2(m^{t,x}(Y^{t',x'},Z^{t',x'}),m^{t',x'}(Y^{t',x'},Z^{t',x'}))\Vert_{\cH^2(T)}^2 \right.\\&\left. +\Vert X^{t,x}-X^{t',x'}\Vert_{\cS^2(T,\Td )}^2 + \Vert X^{t,x}-X^{t',x'}\Vert_{\cH^2(T,\Td )}^2\right) \\
\le& \K\Vert X^{t,x}-X^{t',x'}\Vert_{\cS^2}^2 \le C(|x-x^\prime|^2+(1+|x|^2+|x'|^2)|t-t^\prime|),
\end{align*}
where we used \eqref{eq: norm X-X'} for the last inequality.
~\finproof

\subsection{Semigroup Properties}

In this section, we prove that, in this Markovian setting, for each $0 \le t \le s \le \Td $ and $x \in \bR^d$, $(Y^{t,x}_s,Z^{t,x}_s)$ can be represented as a measurable function of time $s$ and state $X^{t,x}_s$. This is similar to what is obtained for the classical BSDEs without anticipated feature in \citet{el1997backward}, modulo the following result, which proves that the anticipated term is itself nothing but a ($\cP_2(E)$ valued) function of time and state.

Let $\cE$ denote the sigma-algebra $\cB_e$ on $\R^d$ of \citet[Lemma~4.1]{el1997backward}, generated by the maps $x\mapsto\mathbb E\int_t^T\varphi(s,X_s^{t,x})\,ds$ for $t\in[0,T)$ and bounded continuous $\varphi$. These maps are continuous in $x$ by \eqref{eq: norm X-X'}. Conversely, taking $\varphi(s,y)=a_\epsilon(s)g(y)$ with $g\in C_b(\R^d)$ and $a_\epsilon$ nonnegative, continuous, of unit integral and supported in $[t,t+\epsilon]$, the resulting maps converge pointwise to $g$ by continuity of $X^{t,x}$ at $t$. Hence $\cE=\cB(\R^d)$ (see also \citet[Theorem 4.5]{hamadene2026multidimensional}).

In order to deal with the anticipated term, we need the following additional assumption, which we prove to be satisfied in a fairly general setting.

\bhyp\label{h:anticip marko}
For any $\cB([0,\Td]\times\bR^d)$ measurable $(u,v) : [0,\Td ] \times \R^d \to \R^n \times \R^{n \times q}$ such that, for any $(t_0,x_0) \in [0,T] \times \R^d$, $(u(\cdot,X^{t_0,x_0}_\cdot),v(\cdot,X^{t_0,x_0}_\cdot))\ind_{[t_0,\Td]}
\in\cH^2(\F^{t_0},\R^n\times\R^{n\times q})$, there exists a $\cB([0,T]\times\bR^d)$ measurable map $\mesf^{u,v} : [0,T] \times \R^d \to \cP_2(E)$ such that, for any $(t_0,x_0) \in [0,T] \times \R^d$,
\begin{align*}
\mestx{t_0}{x_0}{(u(\cdot,X^{t_0, x_0}_{\cdot})}{v(\cdot,X^{t_0, x_0}_\cdot))\ind_{[t_0,\Td]}}{\cdot}= \mesf^{u,v}(\cdot,X^{t_0, x_0}_{\cdot}), \quad \text{a.e. on } [t_0,T]\times\Omega. %
\end{align*}
\ehyp

Throughout this subsection, to alleviate the notations, whenever $m^{t_0,x_0}$ is applied to
$(u(\cdot,X^{t_0,x_0}_\cdot),v(\cdot,X^{t_0,x_0}_\cdot))$,
both arguments are understood to be multiplied by $\ind_{[t_0,\Td]}$.

\begin{lem}\label{lem:mu marko rep}
Assume that, for all $(u,v)$ as in Assumption \ref{h:anticip marko}, there exists a measurable map $A^{u,v} : [0,T] \times \R^d \times \cC([0,\Td],\R^q)\to E$ such that for all $(t_0,x_0) \in [0,T] \times \R^d$, $\cL(A^{u,v}(t_0,x_0,(W-W_{t_0})\ind_{[t_0,\Td]})) \in \cP_2(E)$ and $\mestx{t_0}{x_0}{u(\cdot,X^{t_0,x_0}_\cdot)}{v(\cdot,X^{t_0,x_0}_\cdot)}{t}(\omega) = \cL(A^{u,v}(t,X^{t_0,x_0}_t, (W-W_t)\ind_{[t,\Td]})|\cF_t)(\omega)$ for almost every $(t,\omega)\in[t_0,T]\times\Omega$.\\
Then Assumption \ref{h:anticip marko} is satisfied, with $\mesf^{u,v}$ defined by
\begin{align}\label{eq:mu u v prop}
\mesf^{u,v}(t,x) &= \cL(A^{u,v}(t,x, (W-W_t)\ind_{[t,\Td]}))\sp  (t,x)\in[0,T]\times\R^d.
\end{align}
\end{lem}

\begin{proof}
Fix a map $(u,v)$ as in Assumption \ref{h:anticip marko} and consider $(t_0,x_0) \in [0,T] \times \R^d$, $t \in [t_0,T]$ and $\mesf^{u,v}$ as in \eqref{eq:mu u v prop}.\\
Since $(t,\omega)\mapsto (W-W_t)(\omega)\ind_{[t,\Td]}$ is measurable, the map $(t,x)\mapsto\mesf^{u,v}(t,x)$ is measurable. %
For any bounded continuous map $\varphi : E \to \R$, we have, almost everywhere on $[t_0,T]\times\Omega$,
\begin{align*}
\int_E \varphi(e) \mestx{t_0}{x_0}{u(\cdot,X^{t_0,x_0}_\cdot)}{v(\cdot,X^{t_0,x_0}_\cdot)}{t}(de) &= \esp{\varphi(A^{u,v}(t,X^{t_0,x_0}_t, (W-W_t)\ind_{[t,\Td]})) | \cF_t} \\
&= \esp{\varphi(A^{u,v}(t,x, (W-W_t)\ind_{[t,\Td]}))}_{\big|x = X^{t_0,x_0}_t} \\
&= \int_E \varphi(e) \mesf^{u,v}(t,X^{t_0,x_0}_t)(de),
\end{align*}
where we used the fact that $X^{t_0,x_0}_t$ is $\cF_t$ measurable while $(W-W_t)\ind_{[t,\Td]}$ is independent from $\cF_t$ for the second equality, and the definition of $\mesf^{u,v}$ for the last equality. This proves (considering a countable family of test functions that separate measures as in Lemma \ref{lem:mu prog}) that $\mestx{t_0}{x_0}{u(\cdot,X^{t_0,x_0}_\cdot)}{v(\cdot,X^{t_0,x_0}_\cdot)}{t}(\omega) = \mesf^{u,v}(t,X^{t_0,x_0}_t(\omega))$ a.e., as desired.
\end{proof}

\begin{pro}\label{pro:mu pathdep}
Assume that, for every $(t_0,x_0) \in [0,T]\times\R^d$ and $(Y,Z)\in\cH^2(\F,\R^n\times\R^{n\times q})$, $\mestx{t_0}{x_0}{Y}{Z}{t}(\omega) = \cL(A(t,Y\ind_{[t,\Td ]},Z\ind_{[t,\Td ]},X^{t_0,x_0}_{\cdot \vee t},W_{\cdot \vee t}-W_t) | \cF_t)(\omega)$ almost everywhere, where $A : [0,T]\times L^2([0,\Td],\R^n) \times L^2([0,\Td],\R^{n\times q}) \times \cC([0,\Td],\R^d) \times\cC([0,\Td],\R^q) \to E$ is a measurable map such that, for all $(u,v)$ as in Assumption \ref{h:anticip marko} and $(t,x) \in [0,T]\times\R^d$, $\cL(A(t,u(\cdot,X_\cdot^{t,x})\ind_{[t,\Td ]},v(\cdot,X_\cdot^{t,x})\ind_{[t,\Td ]},X^{t,x}_{\cdot\vee t},W_{\cdot\vee t}-W_t))\in \cP_2(E)$.\\
Then Assumption \ref{h:anticip marko} holds, with, for any measurable $(u,v)$ as in Assumption \ref{h:anticip marko}, $\mesf^{u,v}$ defined by
\begin{align*}
\mesf^{u,v}(t,x) &= \cL(A(t,u(\cdot,X_\cdot^{t,x})\ind_{[t,\Td ]},v(\cdot,X_\cdot^{t,x})\ind_{[t,\Td ]},X^{t,x}_{\cdot\vee t},W_{\cdot\vee t}-W_t)),\\[-1mm]&\hspace{2em}(t,x)\in[0,T]\times\R^d.
\end{align*}
\end{pro}
\begin{proof}
First, $X$ being a strong solution to the first equation in \eqref{e:mabsde}, by \citet[Theorem~18.14]{kallenberg1997foundations} (including the clock in the state), there exists a measurable $\psi : [0,T] \times \R^d \times \cC([0,\Td ],\bR^q) \to \cC([0,\Td ],\bR^d)$ such that, for any $t \in [0,T]$ and $\xi \in L^2(\cF_t,\R^d)$,
\beql{e:XW}
X^{t,\xi}_\cdot = \psi(t,\xi,W_{\cdot\vee t}-W_t).
\eeql
By the flow property, $X^{t_0,x_0} \ind_{[t,\Td ]}$ is indistinguishable from $X^{t,X^{t_0,x_0}_t}\ind_{[t,\Td ]}$, hence, for any $(u,v)$ as in Assumption \ref{h:anticip marko} and any $(t_0,x_0) \in [0,T] \times \R^d$, we almost everywhere have on $[t_0,T]\times\Omega$,
\begin{align*}
&\mestx{t_0}{x_0}{u(\cdot,X^{t_0,x_0}_\cdot)}{v(\cdot,X^{t_0,x_0}_\cdot)}{t}\\&= \cL(A(t,u(\cdot,X^{t_0,x_0}_\cdot)\ind_{[t,\Td ]},v(\cdot,X^{t_0,x_0}_\cdot)\ind_{[t,\Td ]},X^{t_0,x_0}_{\cdot \vee t},W_{\cdot \vee t}-W_t) | \cF_t) \\
&= \cL(A(t,u(\cdot,X^{t,X^{t_0,x_0}_t}_\cdot)\ind_{[t,\Td ]},v(\cdot,X^{t,X^{t_0,x_0}_t}_\cdot)\ind_{[t,\Td ]},X^{t,X^{t_0,x_0}_t}_{\cdot\vee t},W_{\cdot \vee t}-W_t) | \cF_t) \\
&= \cL\Big( A\big(t,u(\cdot,\psi(t,X^{t_0,x_0}_t,W_{\cdot \vee t}-W_t))\ind_{[t,\Td ]},v(\cdot,\psi(t,X^{t_0,x_0}_t,W_{\cdot \vee t}-W_t))\ind_{[t,\Td ]},\\&\qquad\psi(t,X^{t_0,x_0}_t,W_{\cdot\vee t}-W_t),W_{\cdot\vee t}-W_t\big) | \cF_t) \\
&= \cL\Big(A^{u,v}(t,X^{t_0,x_0}_t,W_{\cdot\vee t}-W_t) \mid \cF_t\Big),
\end{align*}
where \begin{align*}A^{u,v}(t,x,w) := A(t,&u(\cdot,\psi(t,x,w_{\cdot \vee t}-w_t))\ind_{[t,\Td ]},v(\cdot,\psi(t,x,w_{\cdot \vee t}-w_t))\ind_{[t,\Td ]},\\ &\psi(t,x,w_{\cdot \vee t}-w_t)_{\cdot\vee t},w_{\cdot \vee t}-w_t),\end{align*} which is well defined for almost every $w$ in the Wiener measure, and we extend it measurably and arbitrarily to the whole path space. The result then follows from Lemma \ref{lem:mu marko rep}.
\end{proof}
\begin{pro}\label{pro:mu integral}
    Assume that $E=\R^m$ and that, for every $(t_0,x_0)\in[0,T]\times\bR^d$ and $(Y,Z)\in\cH^2(\F,\R^n\times\R^{n\times q})$, $\mestx{t_0}{x_0}{Y}{Z}{t}(\omega) = \cL(\int_t^{\td} A(s,X^{t_0,x_0}_s,Y_s,Z_s) dW_s | \cF_t)(\omega)$ for almost every $(t,\omega)\in[0,T]\times\Omega$, where $A : [0,T+\theta]\times\R^d\times\R^n\times\R^{n\times q} \to \R^{m \times q}$ is a measurable map such that $A(\cdot,X^{t,x}_\cdot,Y,Z) \in \bH^2(\F,\R^{m \times q})$ for all $(t,x) \in [0,T]\times\bR^d$ and $(Y,Z) \in \bH^2(\F,\R^n\times\R^{n\times q})$, where $m \ge 1$ is an integer. Then Assumption \ref{h:anticip marko} holds, with, for any $(u,v)$ as in Assumption \ref{h:anticip marko} , $\mesf^{u,v}$ defined by
\begin{align*}
\mesf^{u,v}(t,x) &= \cL\left(\int_t^{t+\theta} A(s,X^{t,x}_s,u(s,X^{t,x}_s),v(s,X^{t,x}_s)) dW_s\right)\sp  (t,x)\in[0,T]\times\R^d.
\end{align*}
\end{pro}
\begin{proof}
Fix $(u,v)$ as in Assumption \ref{h:anticip marko}, and define for $(t,i) \in [0,T]\times\bR^m$ and $t \le s \le \Td$, $I^{t,x,i}_s = i+\int_t^s A(r,X^{t,x}_r,u(r,X^{t,x}_r),v(r,X^{t,x}_r)) dW_r$. Observe that $(X^{t,x},I^{t,x,i})$ is a strong solution the system of SDEs given by the first equation in \eqref{e:mabsde}, and $dI^{t,x,i}_s = A(s,X^{t,x}_s,u(s,X^{t,x}_s),v(s,X^{t,x}_s)) dW_s$ on $[t,\Td]$ and $I^{t,x,i}_t=i$. As in the previous proof, by \citet[Theorem~18.14]{kallenberg1997foundations}, there exists a measurable $(\psi,\psi_I) : [0,T] \times \bR^d \times \bR^m \times \cC([0,\Td],\bR^q) \to \cC([0,\Td],\bR^d\times\bR^m)$ such that, for any $t \in [0,T]$ and $(\xi,\xi_I) \in L^2(\cF_t;\bR^d) \times L^2(\cF_t,\bR^m)$, $(X^{t,\xi}_\cdot, I^{t,\xi,\xi_I}_\cdot) = (\psi,\psi_I)(t,\xi,\xi_I,W_{\cdot \vee t}-W_t)$.

Now, we have
\begin{align*}
    &\mestx{t_0}{x_0}{u(\cdot,X^{t_0,x_0}_\cdot)}{v(\cdot,X^{t_0,x_0}_\cdot)}{t} \\ =& \cL(I^{t_0,x_0,0}_{\td}-I^{t_0,x_0,0}_t | \cF_t) \\ =& \cL(I^{t,X^{t_0,x_0}_t,0}_{\td} | \cF_t) \\ =& \cL(\psi_I(t,X^{t_0,x_0}_t,0,W_{\cdot\vee t}-W_t)_{\td}  | \cF_t),
\end{align*}
and we conclude by applying Lemma \ref{lem:mu marko rep} to $A^{u,v}(t,x,w) := \psi_I(t,x,0,w_{\cdot\vee t}-w_t)_{\td}$.
\end{proof}

\noindent We then have the following representation result.

\bt\label{th:ex flow}
 Under Assumptions \ref{h:ass b sigma f} and \ref{h:anticip marko}, there exists a $\cB([0,\Td]\times\bR^d)$ measurable map  $$(u,v) : [0,\Td ] \times \bR^d \to \R^n \times\R^{n \times d}$$ such that, for any $(t,x)\in[0,T]\times\R^d$, $u(t,x) = Y^{t,x}_t$ and, $ds \otimes d\P$ almost surely on $[t,\Td ]$,
 \beql{e:cinlar}
 Y_s^{t,x}=u(s,X_s^{t,x}) \quad \text{ and } \quad Z_s^{t,x}=v(s,X^{t,x}_s) \sigma(s,X_s^{t,x}).
 \eeql
 Moreover, the function $u$ is globally Lipschitz continuous in its space variables and locally $\frac12$-H\"older continuous in its time variable on $[0,T] \times \R^d$.
\et
\proof
For any $(t,x) \in [0,T] \times \bR^d$ and $(\tilde Y,\tilde Z) \in \cH^2(\F^{t},\bR^n\times\R^{n\times q})$, we define $\Gamma^{t,x}(\tilde Y,\tilde Z) \eqdef  (Y,Z)$ as follows: $(Y,Z)_{|[t,T]}$ is defined as the unique 
$\cH^2((\F^{t})^T,\bR^n \times \bR^{n \times q})$
solution to the classical BSDE
\begin{align*}
&Y_s = \Phi(T,X^{t,x}_T) + \int_{s}^T f(r,X^{t,x}_r,Y_r,Z_r,\mestx{t}{x}{\tilde Y}{\tilde Z}{r}) dr - \int_{s}^T Z_r d W_r, \quad s \in [t,T],
\end{align*}
we set $Z=0$ on $[0,t)$ and $Y_{|[0,t]}$ is the solution to the ODE
\begin{align*}
&Y_s = Y_t + \int_{s}^t f(r,x,Y_r,0,\mestx{t}{x}{\tilde Y}{\tilde Z}{r}) dr, \quad s \in [0,t],
\end{align*}
and we eventually set $(Y,Z)=(\Phi(\cdot,X^{t,x}_\cdot),\Psi(\cdot,X^{t,x}_\cdot))$ on $[T,\Td ]$.

From Theorem \ref{th:ex uni}(ii), we know that the sequence of processes $(Y^{t,x,k},Z^{t,x,k})_{k \ge 0}$ defined by $(Y^{t,x,0}, Z^{t,x,0}) = (0,0)$ and, for $k \ge 0$, $(Y^{t,x,k+1},Z^{t,x,k+1})=\Gamma^{t,x}(Y^{t,x,k},Z^{t,x,k})$, converges almost everywhere to $(Y^{t,x},Z^{t,x})$ on $[t,T]$, hence on $[t,\Td]$ (as all iterates with $k \ge 1$ coincide on $[T,\Td]$).

We now prove by induction that, for any $k \ge 0$, $Y^{t,x,k}_s=u_k(s,X^{t,x}_s)$ and $Z^{t,x,k}_s=(v_k\sigma)(s,X^{t,x}_s)$ almost everywhere on $[t,\Td]$ for some $\cB([0,\Td]\times\bR^d)$ measurable map $(u_k,v_k):[0,\Td ]\times\R^d\to\R^n\times\R^{n\times d}$.

Since $(Y^{t,x,0},Z^{t,x,0})=(0,0)$, the property is satisfied for $k=0$. Assume that the property holds for some $k\ge0$. From Assumption \ref{h:anticip marko} applied to $u_k$ and $v_k\sigma$, we get $\mestx{t}{x}{Y^{t,x,k}}{Z^{t,x,k}}{s}=\mesf^k(s,X^{t,x}_s) \eqdef  \mesf^{u_k,v_k\sigma}(s,X^{t,x}_s)$ where $\mesf^k$ is a $\cP_2(E)$ valued measurable map. Then, on $[t,T]$, $(Y^{t,x,k+1},Z^{t,x,k+1})$ is the unique $\cS^2(\F^t,\bR^n)\times\cH^2(\F^t,\bR^{n\times q})$ solution to the classical BSDE
\begin{align*}
Y_s = \Phi(T,X^{t,x}_T) + \int_{s}^T f^{k+1}(r,X^{t,x}_r,Y_r,Z_r) dr - \int_{s}^T Z_r dW_r,
\end{align*}
where
\begin{align*}
f^{k+1} : [0,T] \times \R^d \times \R^n \times \R^{n \times q} &\to \R^n \\
(t,x,y,z) &\mapsto f(t,x,y,z,\mesf^k(t,x)).
\end{align*}
Note that for every $(t,x)\in[0,T]\times\R^d$, $\esp{\int_t^T
|f^{k+1}(s,X^{t,x}_s,0,0)|^2 ds} < \infty$
by Assumption \ref{h:ass f} and the admissibility of the Picard
iterates. Applying the Picard argument in the proof of \citet[Theorem 4.1]{el1997backward}, using \citet[Lemma 4.1]{el1997backward} at each step, see also \citet[Theorem 4.5]{hamadene2026multidimensional}, we obtain the existence of a $\cB([0,T])\otimes\cE=\cB([0,T]\times\bR^d)$ measurable map $(u_{k+1},v_{k+1}) : [0,T] \times \bR^d \to \R^n \times \R^{n \times d}$ such that, for all $(t,x) \in [0,T]\times\R^d$, $Y^{t,x,k+1}_t = u_{k+1}(t,x)$ and $(Y^{t,x,k+1}_s,Z^{t,x,k+1}_s)=(u_{k+1},v_{k+1}\sigma)(s,X^{t,x}_s)$, almost everywhere on $[t,T]$. We eventually set $(u_{k+1},v_{k+1})(s,x) \eqdef  (\Phi(s,x), \tilde\Psi(s,x))$ for $(s,x) \in [T,\Td ]\times\R^d$ (recall Assumption \ref{h:ass b sigma f}(i)), so $(Y^{t,x,k+1},Z^{t,x,k+1})=(u_{k+1},v_{k+1}\sigma)(\cdot,X^{t,x})$ holds almost everywhere on $[t,\Td ]$.

We define maps $u : [0,\Td ]\times\R^d\to \R^n$ and $z : [0,\Td ]\times\R^d\to\R^{n\times q}$ componentwise by
\begin{align*}
&u^i(t,x) \eqdef \begin{cases} \lim_{k \to \infty} u_k^i(t,x) & \text{ if it exists in } \R \\ 0 & \text{ otherwise } \end{cases}, \\ &z^{i,j}(t,x) \eqdef \begin{cases} \lim_{k \to \infty} (v_k\,\sigma)^{i,j}(t,x) & \text{ if it exists in } \R \\ 0 & \text{ otherwise. } \end{cases}
\end{align*}
Since $u_k$ and $v_k\sigma$ are $\cB([0,\Td]\times\bR^d)$ measurable, so are $u$ and $z$. Moreover, by the $ds\otimes d\P$ a.e. convergence of $(Y^{t,x,k},Z^{t,x,k})$ towards $(Y^{t,x},Z^{t,x})$, we have, for any $(t,x)\in[0,T]\times\R^d$, almost everywhere on $[t,\Td ]$,
\begin{align*}
Y_s^{t,x,i} &= \lim_{k\to\infty} Y_s^{t,x,k,i} = \lim_{k\to\infty} u^i_k(s,X^{t,x}_s) = u^i(s,X^{t,x}_s), \\
Z_s^{t,x,i,j} &= \lim_{k\to\infty} Z_s^{t,x,k,i,j} = \lim_{k\to\infty} (v_k\sigma)^{i,j}(s,X^{t,x}_s) = z^{i,j}(s,X^{t,x}_s).
\end{align*}
Hence we have, almost everywhere on $[t,\Td ]$,
\begin{align*}
u(s,X^{t,x}_s) = Y^{t,x}_s \quad \text{and} \quad z(s,X^{t,x}_s) = Z^{t,x}_s.
\end{align*}
Now set $v \eqdef  z \sigma^\dagger$, where $\sigma^\dagger$ denotes the Moore-Penrose pseudo-inverse of $\sigma$; this map is $\cB([0,\Td]\times\bR^d)$ measurable. Since, for every $k$,
\begin{align*}
(v_k\sigma)(s,X^{t,x}_s) = (v_k\sigma)(s,X^{t,x}_s)\,\sigma(s,X^{t,x}_s)^\dagger\sigma(s,X^{t,x}_s),
\end{align*}
passing to the limit yields, $ds \otimes d\P$ almost surely on $[t,\Td ]$,
\begin{align*}
z(s,X^{t,x}_s) = (z\sigma^\dagger)(s,X^{t,x}_s)\sigma(s,X^{t,x}_s) = (v\sigma)(s,X^{t,x}_s).
\end{align*}
Finally, by Theorem \ref{th:ex uni}(ii), since $Y^{t,x,k}_t$ and $Y^{t,x}_t$ are $\cF^t_t$ measurable, hence deterministic, we have
\begin{align*}
|u_k(t,x)-Y^{t,x}_t|^2 = |Y^{t,x,k}_t-Y^{t,x}_t|^2 \le \Vert Y^{t,x,k}-Y^{t,x} \Vert_{\cS^2(t,T)}^2 \to 0.
\end{align*}
Therefore $u(t,x)=\lim_{k\to\infty}u_k(t,x)=Y^{t,x}_t$.

Finally, let $(t,t',x,x')\in[0,T]^2\times(\R^d)^2$, and assume e.g. $t \le t'$. By Proposition \ref{markov a priori}, there exists $C \ge 0$ such that
\begin{align*}
|u(t,x)-u(t,x')|^2 &= |Y^{t,x}_t-Y^{t,x'}_t|^2 \le \Vert Y^{t,x}-Y^{t,x'} \Vert_{\cS^2}^2 \\
&\le C|x-x'|^2.
\end{align*}
Thus $u(t,\cdot)$ is globally Lipschitz continuous, uniformly with respect to $t$. Moreover, one has, using 
\begin{align*}
|u(t,x)-u(t',x)|^2 &= |Y^{t,x}_t-Y^{t',x}_{t'}|^2 \\ &\le 2|Y^{t,x}_t-Y^{t',x}_t|^2 + 2|Y^{t',x}_t-Y^{t',x}_{t'}|^2 \\ &\le 2 \Vert Y^{t,x}-Y^{t',x} \Vert^2_{\cS^2(t,T)} + 2|Y^{t',x}_t-Y^{t',x}_{t'}|^2 \\ &\le 2C(1+|x|^2)|t-t'| \\ &\qquad {}+ 2|t-t'|\esp{\int_t^{t'} |f(r,x,Y^{t',x}_r,0,\mestx{t'}{x}{Y^{t',x}}{Z^{t',x}}{r})|^2 dr} \\ &\le C(1+|x|^2)|t-t'|,
\end{align*}
where we used Proposition \ref{markov a priori} for the first term, Cauchy-Schwarz inequality and the a priori estimates for the second term.
This proves that $u(\cdot,x)$ is locally $\frac12$-H\"older continuous.\
\finproof

\section{The ABSDE Implicit Time-Discretization Scheme}\label{se:approx}
\def\Delta{\delta}
\def\pi{\timestep}\def\abspi{\timestep}

As an application of the above results, we study a time-discretization scheme for the Markovian ABSDE \eqref{e:mabsde}, in line with the one for classical BSDEs originally introduced in \citet{bouchard2004discrete}. For notational simplicity, we present the time-discretization scheme in the scalar case \(n=1\), while \(d\) and \(q\) remain arbitrary. The scheme and the convergence analysis extend componentwise to arbitrary \(n\), provided the corresponding vector-valued assumptions are imposed.

\subsection{Additional Assumptions}\label{sse:strucass}
In order to obtain a convergence result, we need to make the following additional assumptions on the data.

\begin{hyp}\label{hyp: holder data}
    $\Phi, \Psi, b, \sigma, f$ and $\mesf$ satisfy:
    \par\smallskip\noindent \textbf{(i)} For all $(t,s,x) \in [T,\Td ]^2 \times \bR^d$, $|\Phi(t,x)-\Phi(s,x)|+|\Psi(t,x)-\Psi(s,x)| \le \Lambda |t-s|^{\frac12}$,
    \par\smallskip\noindent \textbf{(ii)} For all $(t,s,x) \in [0,\Td]^2\times\bR^d$, $|b(t,x)-b(s,x)|+|\sigma(t,x)-\sigma(s,x)| \le \Lambda |t-s|^{\frac12}$,
    \par\smallskip\noindent \textbf{(iii)} For any $(t,s,x,y,z,\mu) \in [0,T]^2\times\bR^d\times\bR\times\bR^q\times\cP_2(E)$,
\begin{align*}|f(t,x,y,z,\mu)-f(s,x,y,z,\mu)| \le \Lambda |t-s|^{\frac12},\end{align*}
    \par\smallskip\noindent \textbf{(iv)} There exists $\tilde m : [0,T] \times \R^d \to \cP_2(E)$ such that, for any $(t,x) \in [0,T]\times\R^d$, $m^{t,x}_s(Y^{t,x},Z^{t,x}) = \tilde m(s,X^{t,x}_s)$ almost everywhere on $[t,T]\times\Omega$, and such that for any $(t,x),(s,y) \in [0,T] \times \R^d$,
    \begin{align}\label{e:tmiscont}
    \mathcal{W}_2(\tilde m(t,x), \tilde m(s,y)) \le \Lambda((1+|x|+|y|)|t-s|^{\frac12} + |x-y|).
    \end{align}
\end{hyp}

The first three requirements are standard assumptions regarding the coefficients. The last one involves the Markovian representation of the anticipated term (available e.g. as soon as Theorem \ref{th:ex flow} applies) along the ABSDE solution. We show in the lemma below that it is satisfied for (some of) the particular cases of interest to us, among those of Example \ref{e:eescond}.

\begin{lem}\label{l:yorint}
    Let Assumptions \ref{h:ass b sigma f} %
    and \ref{hyp: holder data}(i) hold.
    \par\smallskip\noindent \textbf{(i)} Assume $m^{t_0,x_0}_t(Y,Z) = \cL_t(Y_{t+\theta})$ for any $(t_0,x_0)\in[0,T]\times\bR^d$ and $(Y,Z) \in \bH^2(\F, \R^n \times \R^{n \times q})$, almost everywhere on $[0,T]\times\Omega$. Then Assumption \ref{hyp: holder data}(iv) holds.
    \par\smallskip\noindent \textbf{(ii)} Assume $m^{t_0,x_0}_t(Y,Z) = \cL_t(\int_t^{t+\theta} Z_s dW_s)$ for any $(t_0,x_0)\in[0,T]\times\bR^d$ and $(Y,Z) \in \bH^2(\F, \R^n \times \R^{n \times q})$, almost everywhere on $[0,T]\times\Omega$. Then Assumption \ref{hyp: holder data}(iv) holds.
\end{lem}
\begin{proof} {\rm \textbf{(i)}} %
First, the flow and conditioning argument as in the proof of Proposition \ref{pro:mu pathdep} applies to this case and proves Assumption \ref{h:anticip marko}. Under Assumption \ref{h:ass b sigma f}, %
Theorem \ref{th:ex flow} then provides a $\cB([0,\Td]\times\bR^d)$ measurable map $(u,v) : [0,\Td] \times \R^d \to \R^n \times \R^{n \times d}$ such that, for any $(t,x) \in [0,T] \times \R^d$, $(Y^{t,x},Z^{t,x})=(u,v\,\sigma)(\cdot,X^{t,x})$. Hence, $\tilde m$ of Assumption \ref{hyp: holder data}(iv) is given by $m^{u,v\,\sigma}$ in Assumption \ref{h:anticip marko}, hence $\tilde m(t,x) = \cL(u(t+\theta,X^{t,x}_{t+\theta}))$, by Proposition \ref{pro:mu pathdep}.
Now, let $(t,x),(s,y) \in [0,T]\times\R^d$. One has, using the regularity of $u$ from Theorem \ref{th:ex flow} and from Assumption \ref{hyp: holder data}(i) for the regularity of $\Phi$,
\begin{align*}
\mathcal{W}_2^2(\tilde m(t,x),\tilde m(s,y)) &= \mathcal{W}_2^2(\cL(u(t+\theta,X^{t,x}_{t+\theta})),\cL(u(s+\theta,X^{s,y}_{s+\theta}))) \\ &\le \esp{|u(t+\theta,X^{t,x}_{t+\theta})-u(s+\theta,X^{s,y}_{s+\theta})|^2} \\ &\le C\left(|t-s|\esp{(1+|X^{t,x}_{t+\theta}|^2) + |X^{s,y}_{s+\theta}|^2}+\esp{|X^{t,x}_{t+\theta}-X^{s,y}_{s+\theta}|^2}\right) \\ &\le C ((1+|x|^2+|y|^2)|t-s| + |x-y|^2),
\end{align*}
which gives Assumption \ref{hyp: holder data}(iv).
\par\smallskip\noindent \textbf{(ii)} From Proposition \ref{pro:mu integral}, Assumption \ref{h:anticip marko} is satisfied. Again, Theorem \ref{th:ex flow} yields  $(Y^{t,x}_s,Z^{t,x}_s) = (u,v\,\sigma)(s,X^{t,x}_s)$. Define $z=v\,\sigma$. The field $\tilde m$ of Assumption \ref{hyp: holder data}(iv) is then given by $m^{u,z}$ in Assumption \ref{h:anticip marko}, hence $\tilde m(t,x) = \cL(\int_t^{t+\theta} z(r,X^{t,x}_r) dW_r)$, by Proposition \ref{pro:mu integral}, and more generally $\tilde m(t,X^{t_0,x_0}_t)=\cL_t(\int_t^{t+\theta} Z^{t_0,x_0}_r\,dW_r)$ almost surely.

Let $(t,x),(s,y) \in [0,T]\times\R^d$. One has, %
with $I = [t,t+\theta]$ and $J=[s,s+\theta]$,
\begin{align*}
\mathcal{W}_2^2(\tilde m(t,x),\tilde m(s,y)) &= \mathcal{W}_2^2(\cL(\int_t^{t+\theta} Z^{t,x}_u dW_u), \cL(\int_s^{s+\theta} Z^{s,y}_u dW_u)) \\ &\le \esp{|\int_t^{t+\theta} Z^{t,x}_u dW_u - \int_s^{s+\theta} Z^{s,y}_u dW_u|^2} \\ &\le \esp{\int_{I \cap J} |Z^{t,x}_u-Z^{s,y}_u|^2 du} + \esp{\int_{I\setminus J} |Z^{t,x}_u|^2 du}\\ &\qquad {}+ \esp{\int_{J\setminus I} |Z^{s,y}_u|^2 du}.
\end{align*}
Regarding the first term, from \eqref{e:primes}, one gets $$\esp{\int_{I\cap J} |Z^{t,x}_u-Z^{s,y}_u|^2 du} \le \Vert Z^{t,x}-Z^{s,y} \Vert_{\cH^2}^2 \le C(|x-y|^2 + (1+|x|^2+|y|^2)|t-s|).$$
Regarding the two last terms, noticing that $I\setminus J$ and $J\setminus I$ are intervals of length at most $|t-s|$, estimates concluding the proof of Assumption \ref{hyp: holder data}(iv) follow from the fact that, for $t_0 \le a<b$ and $x_0 \in \R^d$,
\begin{align}\label{e:lxab}
\esp{\int_a^b |Z^{t_0,x_0}_s|^2 ds} \le C(1+|x_0|^2)(b-a).
\end{align} 
To prove \eqref{e:lxab}, assume first that $a<b\le T$. We compute, using Theorem \ref{th:ex flow}, the flow property of $X$ and the representation \eqref{e:XW},
\begin{align*}
    \esp{\int_a^b |Z^{t_0,x_0}_s|^2 ds} &= \esp{\int_a^b |z(s,X^{t_0,x_0}_s)|^2 ds} = \esp{\int_a^b |z(s,X^{a,X^{t_0,x_0}_a}_s)|^2 ds} \\ &= \esp{\int_a^b |z(s,\psi_s(a,X^{t_0,x_0}_a,W_{\cdot \vee a} - W_a))|^2 ds} \\
    &= \esp{\esp{\int_a^b |z(s,\psi_s(a,x,W_{\cdot \vee a} - W_a))|^2 ds}_{|x=X^{t_0,x_0}_a}} \\
    &= \esp{\esp{\int_a^b |z(s,X^{a,x}_s)|^2ds}_{|x=X^{t_0,x_0}_a}} \\
    &= \esp{\esp{\int_a^b |Z^{a,x}_s|^2 ds}_{|x=X^{t_0,x_0}_a}}.
\end{align*}
Now, for any $x \in \R^d$, one has $Z^{b,x}_s = 0$ if $s \le b$, by construction. Hence
\begin{align*}
    \esp{\int_a^b |Z^{a,x}_s|^2 ds} = \esp{\int_a^b |Z^{a,x}_s - Z^{b,x}_s|^2 ds} \le \Vert Z^{a,x} - Z^{b,x} \Vert_{\cH^2}^2 \le C(1+|x|^2)(b-a),
\end{align*}
by \eqref{e:primes} again. Therefore
\begin{align*}
    \esp{\int_a^b |Z^{t_0,x_0}_s|^2 ds} \le \esp{C(1+|X^{t_0,x_0}_a|^2)|a-b|} \le C(1+|x_0|^2)(b-a).
\end{align*}
Now, if $T < a < b \le \Td$, we have $Z^{t_0,x_0}_r = \Psi(r,X^{t_0,x_0}_r)$ for $r \in [a,b]$, hence
\begin{align*}
    \esp{\int_a^b |Z^{t_0,x_0}_r|^2 dr} = \esp{\int_a^b |\Psi(r,X^{t_0,x_0}_r)|^2 dr} \le C(1+|x_0|^2)(b-a).
\end{align*}
Finally, if $a \le T < b \le \Td$, the result follows by writing
\[
 \esp{\int_a^b |Z^{t_0,x_0}_r|^2 dr} = \esp{\int_a^T |Z^{t_0,x_0}_r|^2 dr} + \esp{\int_T^b |Z^{t_0,x_0}_r|^2 dr},
\]
and applying the previous cases. We are done.
\end{proof}

\begin{rem}
The case $m_t(Y,Z) = \cL_t(Z_{t+\theta})$ is not covered by Lemma \ref{l:yorint}. Indeed,  the above derivations exploit the H\"older regularity of the $Y$ component of the Markovian ABSDE solution, which is not guaranteed regarding the $Z$ process. 
Hence the results of this section do not apply to this case.
\end{rem}

For $ \x $ fixed in $\bR^d$, we consider the solution $(X,Y,Z)$ to \eqref{e:mabsde} with initial condition $(0,\x)$ of $X$. Let \(\widetilde m\) be the map introduced in Assumption \ref{hyp: holder data}(iv). Since \(\widetilde m\) is continuous and \(X\) is continuous and adapted, \((\widetilde m(t,X_t))_{t\in[0,T]}\) is progressive and a version of \(m^{0,\x}(Y,Z)\). Throughout this section, we identify \(m^{0,\x}(Y,Z)\) with this version. To alleviate the notations, we denote $m \equiv m^{0,\x}$.%

\brem
A priori, $m(Y,Z)$ is only defined $dt \otimes d\bP$-a.e. Here, in order to consider discrete schemes, it has to be evaluated at deterministic grid times, hence the need for choosing a (measurable) representative of it.
\erem

\subsection{Zhang's Lemma}\label{sse:Zlem}

Given integers $N' \ge N\ge 1$, we fix a time-grid $ \{0 = t_0 < \dots < t_N=T<t_{N+1}<\dots<t_{N'}=\Td \}$ of mesh size $\abspi  \eqdef  \max_{0 \le n < N'} \pi_n$, where $\pi_n=t_{n+1}-t_n$, and we set $I_m=[t_m,t_{m+1})$, $m<N'-1$, and $I_{N'-1}=[t_{N'-1},t_{N'}]$.

Defining
\begin{align}\label{eq:Z bar}
    \tilde Z^\pi_{t_n} \eqdef  \pi_n^{-1}\espc{t_n}{\int_{t_n}^{t_{n+1}} Z_s ds}, \quad 0 \le n < N',
\end{align}
we have the following result (\citet{zhang2001some}).
\begin{lem} \label{lem:Z error}
    Under Assumptions \ref{h:ass b sigma f}, \ref{h:anticip marko} and \ref{hyp: holder data}, there exists a constant $C \ge 0$ such that,
    \begin{align*}
        \sum_{n=0}^{N'-1} \int_{t_n}^{t_{n+1}} \esp{|Z_t-\tilde Z^\pi_{t_n}|^2} dt \le C \abspi .
    \end{align*}
\end{lem}
\begin{proof}
    By Assumption \ref{hyp: holder data}(iv), $(Y,Z)$ is the solution to the classical BSDE
    \begin{align*}
    Y_t = \Phi(T,X_T) + \int_t^T f(s,X_s,Y_s,Z_s,\tilde\mesf(s,X_s)) ds - \int_t^T Z_s dW_s, \quad 0 \le t \le T,
    \end{align*}
    Following the proof of \citet[Theorem 3.4.3]{zhang2001some}, we mollify in $(x,y,z)$ the driver $F:(s,x,y,z) \mapsto f(s,x,y,z,\tilde m(s,x))$ (which is only locally H\"older in time), and the derived estimates for $Z^\varepsilon$ (where $\varepsilon$ is the mollification parameter), being uniform in $\varepsilon$ as the first derivatives of $F^\varepsilon$ are uniformly bounded with respect to $\varepsilon$, allow us to pass to the limit by BSDE stability to get
        \begin{align*}
        \sum_{n=0}^{N-1} \int_{t_n}^{t_{n+1}} \esp{|Z_t-\tilde Z^\pi_{t_n}|^2} dt \le C \abspi .
    \end{align*}
    It remains to control the sum over $N \le n < N'$, which is easily done as follows, since $Z = \Psi(\cdot,X)$ on $(T,\Td ]$ (and we choose a version of $Z$ such that we also have $Z_T=\Psi(T,X_T)$). By Jensen's inequality and using Assumptions \ref{h:ass b sigma f} and \ref{hyp: holder data}(i), we have
    \begin{align*}
    &\sum_{n=N}^{N'-1} \int_{t_n}^{t_{n+1}} \esp{|Z_t-\tilde Z^\pi_{t_n}|^2} dt \\ \le&  2 \sum_{n=N}^{N'-1} \int_{t_n}^{t_{n+1}} \esp{|Z_t-Z_{t_n}|^2} dt + 2 \sum_{n=N}^{N'-1} \pi_n\esp{|Z_{t_n}-\tilde Z^\pi_{t_n}|^2} \\
    \le& 2 \sum_{n=N}^{N'-1} \int_{t_n}^{t_{n+1}} \esp{|\Psi(t,X_t)-\Psi(t_n,X_{t_n})|^2} dt \\ &+ 2 \sum_{n=N}^{N'-1} \pi_n \esp{|\Psi(t_n,X_{t_n})-\pi_n^{-1}\espc{t_n}{\int_{t_n}^{t_{n+1}}\Psi(s,X_s) ds}|^2} \\
    \le& C \abspi  + 2 \sum_{n=N}^{N'-1} \pi_n \esp{|\espc{t_n}{\int_{t_n}^{t_{n+1}} \Psi(t_n,X_{t_n})-\Psi(s,X_s) \frac{ds}{\pi_n}}|^2}\\
    &\le C\abspi  + 2 \sum_{n=N}^{N'-1} \int_{t_n}^{t_{n+1}} \esp{|\Psi(t_n,X_{t_n})-\Psi(s,X_s)|^2} ds \\
    &\le C \abspi ,
    \end{align*}
    where $C\ge 0$ is a constant that can change from line to line (but is independent of $\pi$).
\end{proof}

\subsection{The Discrete-Time Scheme}\label{sse:thesche}

In order to discretise in time the Markovian ABSDE, we first consider $X^\pi$ defined by the (continuous-time version of the) Euler-Maruyama scheme $X^\pi$ of $X$, defined by $X^\pi_{t_0} ={\rm x}$ and, for $t_n \le t \le t_{n+1}, 0 \le n < N'$,
\begin{align*}
X^\pi_{t} &= X^\pi_{t_n} + b(t_n,X^\pi_{t_n})(t-t_n) + \sigma(t_n,X^\pi_{t_n})(W_t-W_{t_n}).  
\end{align*}
By \citet[Theorem 10.2.2]{kloeden1992numerical}, under Assumption \ref{h:ass b sigma f}(iv) and Assumption~\ref{hyp: holder data}(ii),
\begin{align}\label{e:euler}
    \esp{\sup_{0 \le t  \le \Td } |X^\pi_t-X_t|^2} \le C\abspi   .
\end{align}

Under Assumption \ref{h:ass b sigma f}(i), we readily obtain the following.
\begin{lem}\label{lem:terminal_conditions}
    Under Assumption \ref{h:ass b sigma f}(i) and (iv) and Assumption~\ref{hyp: holder data}(ii), we have
    \begin{align*}
        \esp{\sup_{T \le t \le \Td } |\Phi(t,X^\pi_t)-\Phi(t,X_t)|^2} + \esp{\sup_{T<t\le \Td } | \Psi(t,X^\pi_t)-\Psi(t,X_t) |^2} \le C\Lambda^2\abspi .
    \end{align*}
\end{lem}

\noindent Regarding the ABSDE, we introduce the following scheme: $Y^\pi_{t_n} = \Phi(t_n,X^\pi_{t_n}) \mbox{ and }  Z^\pi_{t_n}  = \Psi(t_n,X^\pi_{t_n})\sp  N \le n \le N' \mbox{ , and,   for } 0 \le n < N,$
\begin{align*}
 &   Z^\pi_{t_n}  = \pi_n^{-1}\espc{t_n}{(W_{t_{n+1}}-W_{t_n})Y^\pi_{t_{n+1}}} , \\
&    Y^\pi_{t_n} = \espc{t_n}{Y^\pi_{t_{n+1}}} + f(t_n, X^\pi_{t_n}, Y^\pi_{t_{n}}, Z^\pi_{t_n}, \mesf^{\pi}_{t_{n}})\pi_n,  
\end{align*}
where, for $0 \le n < N$,  $\mesf^{\pi}_{t_n}$ is a $\cP_2(E)$ valued, $\cF_{t_n}$ measurable random variable, approximating the anticipated term.

At the \(n\)-th step of the backward recursion, before computing $Y^\pi_{t_n}$, the variables
\[
(Y^\pi_{t_k})_{k>n},\qquad (Z^\pi_{t_k})_{k\ge n},
\]
as well as \(X^\pi\), are already available, since \(Z^\pi_{t_n}\) is computed before \(Y^\pi_{t_n}\). With these quantities held fixed, we assume that 
\[
m^\pi_{t_n}=\mathcal M^\pi_{t_n}(Y^\pi_{t_n}),
\]
for some map $\mathcal M^\pi_{t_n} : L^2(\cF_{t_n}) \to L^2(\cF_{t_n}, \cP_2(E))$, where the dependence of \(\mathcal M^\pi_{t_n}\) on the  quantities already available before computing $Y^\pi_{t_n}$ is suppressed from the notation.

In order to have a well-defined scheme, we introduce the following assumption on $ \cM^\pi_{t_n}$.

\begin{hyp}\label{h:stability}
     We assume that %
     for all $\chi,\chi' \in L^2(\cF_{t_n})$,
\begin{align}\label{eq: stability}
    \esp{\mathcal{W}_2^2(\mathcal M^\pi_{t_n}(\chi), \mathcal M^\pi_{t_n}(\chi'))} \le \Lambda \esp{|\chi-\chi'|^2}.
\end{align}
\end{hyp}

\bl \label{lem: scheme defined}
Under Assumptions \ref{h:ass b sigma f} and \ref{h:stability}, for any grid and $0 \le n \le N'$, $Y^\pi_{t_n}$ is uniquely defined in $L^2(\cF_{t_n},\R)$, as soon as $\abspi^2 \Lambda^2(1+\Lambda) < \frac12$,
 and $Z^\pi_{t_n}$ is uniquely defined in $L^2(\cF_{t_n},\R^q)$.
\el

\proof Fix $0 \le n < N$ and suppose by backward induction that the future grid values $(Y^\pi_{t_k},Z^{\pi}_{t_k})_{k>n}$ have been constructed. After computing \(Z^\pi_{t_n}\), keep these quantities fixed and consider the map
\begin{align*}
    \chi \mapsto \espc{t_n}{Y^\pi_{t_{n+1}}} &+ f(t_n,X^\pi_{t_n},\chi, Z^\pi_{t_n},\mathcal M^\pi_{t_n}(\chi))\pi_n.%
\end{align*}
Then this map is a contraction of $L^2(\cF_{t_n},\R)$ whenever $\Lambda^2 \abspi^2(1+\Lambda)  < \frac12$, as
\begin{align*}
    &\esp{|f(t_n,X^\pi_{t_n},\chi, Z^\pi_{t_n},\mathcal M^{\pi}_{t_n}(\chi))\pi_n - f(t_n,X^\pi_{t_n},\chi', Z^\pi_{t_n},\mathcal M^{\pi}_{t_n}(\chi'))\pi_n|^2} \\ &\le 2\Lambda^2 \pi_n^2 \esp{|\chi-\chi'|^2 + \mathcal{W}_2^2(\mathcal M^{\pi}_{t_n}(\chi),\mathcal M^{\pi}_{t_n}(\chi'))} \\
    &\le 2 \Lambda^2 \abspi ^2 (1+\Lambda)\esp{|\chi-\chi'|^2%
    }.%
\end{align*}
Hence it has a unique fix-point $ Y^\pi_{t_n}$.

Regarding $Z^\pi_{t_n}$, the conditional Cauchy-Schwarz inequality yields $$\esp{|Z^\pi_{t_n}|^2} \le q \pi_n^{-1} \esp{|Y^\pi_{t_{n+1}}|^2} < \infty.\  \finproof$$

\subsection{Continuous-Time Interpolated Scheme}\label{sse:CTI}

Now, assuming that the discrete scheme well-defined, e.g. under Assumption \ref{h:ass b sigma f} and \ref{h:stability} by the previous lemma, using the Brownian martingale representation property, for each $0 \le n < N$, there exists a square-integrable process $\overline Z^\pi$ such that
\begin{align}\label{e:YZb}
    Y^\pi_{t_n} &= \espc{t_n}{Y^\pi_{t_{n+1}}} +\pi_n f(t_n, X^\pi_{t_n}, Y^\pi_{t_{n}}, Z^\pi_{t_n}, \mesf^{\pi}_{t_{n}})\\ &= Y^\pi_{t_{n+1}} + \pi_nf(t_n, X^\pi_{t_n}, Y^\pi_{t_{n}}, Z^\pi_{t_n}, \mesf^{\pi}_{t_{n}})  - \int_{t_n}^{t_{n+1}} \overline Z^\pi_s dW_s.
\end{align}
We then define, for each $0 \le n < N$ and $t_n \le t \le t_{n+1}$,
\beql{ypit}
    \overline{Y}^\pi_t \eqdef  Y^\pi_{t_n} - f(t_n,X^\pi_{t_n},Y^\pi_{t_n},Z^\pi_{t_n},\mesf^{\pi}_{t_n})(t-t_n) + \int_{t_n}^t \overline Z^\pi_s dW_s.
\eeql
Multiplying by $(W_{t_{n+1}}-W_{t_n})$ and taking conditional expectation, we obtain by It\^o isometry
\begin{align*}
    \espc{t_n}{Y^\pi_{t_{n+1}}(W_{t_{n+1}}-W_{t_n})} = \espc{t_n}{\int_{t_n}^{t_{n+1}} \overline Z^\pi_s ds},
\end{align*}
i.e., dividing by $\pi_n$,
\begin{align}\label{e:Z esp}
    Z^\pi_{t_n} = \pi_n^{-1}\espc{t_n}{\int_{t_n}^{t_{n+1}} \overline   Z^\pi_s ds}.
\end{align}

We also define $\overline{Y}^\pi_s = \Phi(s,X^\pi_s)$ and $\overline Z^\pi_s = \Psi(s,X^\pi_s)$ for $s \in (T,\Td]$.

\subsection{Preparatory Results}\label{sse:prepa}

Now, in order to prove convergence of the discrete scheme, we need the following consistency assumption regarding the anticipated term.

\begin{hyp}\label{h:discrete anticip}
    There exists $C \ge 0$, independent of the grid and of $n \in \{0,\dots,N'\}$, such that, for any $0 \le n < N$,
\begin{align}
    \label{eq: diff cont disc anticip} \esp{\mathcal{W}_2^2(\mesf^{\pi}_{t_n}, \tilde m(t_n,X_{t_n}))} \le 
    C\left(\abspi + \max_{n \le k \le N} \esp{|Y^\pi_{t_k}-Y_{t_k}|^2} + \esp{\int_{t_n}^{T} |Z_t-\overline Z^\abspi_t|^2 dt}\right).
\end{align} 
\end{hyp}
The following lemma shows that this is satisfied in the two pilot cases of Lemma \ref{l:yorint}. In each case, we use the continuous field $\tilde m$ constructed in that lemma.

    \begin{lem} Let Assumptions \ref{h:ass b sigma f} and \ref{h:anticip marko} hold.
\par\smallskip\noindent \textbf{(i)} In the setting of Lemma~\ref{l:yorint}(i), let Assumption~\ref{hyp: holder data}(ii) hold and set $\mesf^\pi_{t_n} = \cL_{t_n}(Y^\abspi_{t_{\kappa(n)}})$, where $\kappa(n) = \inf \{k \in \{n, \dots, N'\} | t_n+\theta \le t_{k}\}$. Then Assumptions \ref{h:stability} and \ref{h:discrete anticip} hold.
\par\smallskip\noindent \textbf{(ii)} Under Assumption \ref{hyp: holder data}, assume that $t_n+\theta$ is a grid point for any $0 \le n < N$. In the setting of Lemma~\ref{l:yorint}(ii), consider $\mesf^\pi_{t_n} \eqdef \cL_{t_n}(\sum_{k=n}^{\kappa(n)-1} Z^\abspi_{t_k}(W_{t_{k+1}}-W_{t_k}))$, where $\kappa(n)$ is such that $t_n+\theta = t_{\kappa(n)}$. Then, Assumptions \ref{h:stability} and \ref{h:discrete anticip} hold.
    \end{lem}

  \begin{proof}
    {\rm \textbf{(i)}} \textit{(Assumption \ref{h:stability}.)} If $\theta>0$, then $\kappa(n)>n$, hence $\cM^\pi(\chi) = \cL_{t_n}(Y^\pi_{t_{\kappa(n)}})$ does not depend on $\chi$, so that \eqref{eq: stability} is trivially satisfied. Otherwise, $\theta=0$ and $\cM^\pi_{t_n}(\chi) = \delta_\chi$, so $\esp{\mathcal{W}_2^2(\cM^\pi_{t_n}(\chi),\cM^\pi_{t_n}(\chi'))}=\esp{|\chi-\chi'|^2}$ and \eqref{eq: stability} is satisfied.
    
    \textit{(Assumption \ref{h:discrete anticip}.)} Regarding \eqref{eq: diff cont disc anticip}, we compute 
    \begin{align*}
        \esp{\mathcal{W}_2^2(m^\pi_{t_n},\tilde m(t_n,X_{t_n}))} &= \esp{\mathcal{W}_2^2(\cL_{t_n}(Y^\pi_{t_{\kappa(n)}}), \cL_{t_n}(Y_{t_n+\theta}))} \\ &\le \esp{|Y^\pi_{t_{\kappa(n)}}-Y_{t_n+\theta}|^2} \\ &\le 2\esp{|Y^\pi_{t_{\kappa(n)}}-Y_{t_{\kappa(n)}}|^2} + 2\esp{|Y_{t_{\kappa(n)}}-Y_{t_n+\theta}|^2}.
    \end{align*}
    If $\kappa(n) \le N$, Theorem \ref{th:ex flow} gives $\esp{|Y_{t_{\kappa(n)}}-Y_{t_n+\theta}|^2} \le C\abspi$, so we obtain
    \begin{align*}
        \esp{\mathcal{W}_2^2(m^\pi_{t_n},\tilde m(t_n,X_{t_n}))} \le C\left(\max_{n \le k \le N} \esp{|Y^\pi_{t_k}-Y_{t_k}|^2} + \abspi\right),
    \end{align*}
    which implies \eqref{eq: diff cont disc anticip}. Otherwise, $\kappa(n) > N$, and Assumption \ref{hyp: holder data}(i) implie, by definition of $\kappa(n)$, $\esp{|Y_{t_{\kappa(n)}}-Y_{t_n+\theta}|^2} \le 
    C|t_{\kappa(n)}-(t_n+\theta)| \le C|t_{\kappa(n)}-t_{\kappa(n)-1}| \le C\abspi$ and we have, using also \eqref{e:euler},
    \begin{align*}
        \esp{\mathcal{W}_2^2(m^\pi_{t_n},\tilde m(t_n,X_{t_n}))} \le C(\esp{|\Phi(t_{\kappa(n)},X^\pi_{t_{\kappa(n)}})-\Phi(t_{\kappa(n)},X_{t_{\kappa(n)}})|^2} + \abspi) \le C\abspi,
    \end{align*}
    which implies again \eqref{eq: diff cont disc anticip}.
    \par\smallskip\noindent \textbf{(ii)} \textit{(Assumption \ref{h:stability}.)} As $m^\pi_{t_n}$ does not depend on $Y^\abspi_{t_n}$, \eqref{eq: stability} trivially holds.
    
    \textit{(Assumption \ref{h:discrete anticip}.)} Regarding \eqref{eq: diff cont disc anticip}, we compute, with $\tilde Z^\abspi$ introduced in \eqref{eq:Z bar},
    \begin{align*}
       & \esp{\mathcal{W}_2^2(m^\pi_{t_n},\tilde m(t_n,X_{t_n}))} \le  \esp{\big|\int_{t_n}^{t_n+\theta} Z_s dW_s - \sum_{k=n}^{\kappa(n)-1} Z^\abspi_{t_k}(W_{t_{k+1}}-W_{t_k})\big|^2} \\&\qqq = \esp{\sum_{k=n}^{\kappa(n)-1} \int_{t_k}^{t_{k+1}} |Z_s - Z^\abspi_{t_k}|^2 ds } \le \esp{\sum_{k=n}^{N'-1} \int_{t_k}^{t_{k+1}} |Z_s - Z^\abspi_{t_k}|^2 ds }\\&\qqq \le 2\esp{\sum_{k=n}^{N-1} \int_{t_k}^{t_{k+1}} |Z_s - \tilde Z^\abspi_{t_k}|^2 ds } + 2 \esp{\sum_{k=n}^{N-1} \pi_k |\tilde Z^\abspi_{t_k} - Z^\abspi_{t_k}|^2 } \\ &\qqq\qqq+ \esp{\sum_{k=N}^{N'-1} \int_{t_k}^{t_{k+1}} |Z_s - Z^\abspi_{t_k}|^2 ds }.
    \end{align*}
    From Lemma \ref{lem:Z error}, the first term is upper bounded by $C\abspi$, while for the second term, we compute for each $n \le k \le N-1$,
    \begin{align*}
\esp{|\tilde Z^\pi_{t_k}-Z^\pi_{t_k}|^2} = \esp{\left|\espc{t_k}{\pi_k^{-1}\int_{t_k}^{t_{k+1}} (Z_s - \overline Z^\abspi_s) ds}\right|^2} \le \pi_k^{-1}\esp{\int_{t_k}^{t_{k+1}} |Z_s - \overline Z^\abspi_s|^2 ds}.
\end{align*}
Regarding the last term, we compute  
\begin{align*}
    \sum_{k=N}^{N'-1} \int_{t_k}^{t_{k+1}} \esp{|\Psi(s,X_s)-\Psi(t_k,X^\pi_{t_k})|^2} ds \le C \sum_{k=N}^{N'-1} \int_{t_k}^{t_{k+1}} (\abspi + \esp{|X_s-X^\pi_{t_k}|^2}) ds \le C\abspi.
\end{align*}
Hence
\begin{align*}
    \esp{\mathcal{W}_2^2(m^\pi_{t_n},\tilde m(t_n,X_{t_n}))}  &\le C\abspi + 2\int_{t_n}^T \esp{|Z_s - \overline Z^\abspi_s|^2} ds,
\end{align*}
which proves \eqref{eq: diff cont disc anticip}.
    \end{proof}

In order to control the error between $(Y,Z)$ and $(\overline{Y}^\pi,\overline{Z}^\pi)$, we also need the following generalization of the classical discrete Gronwall's lemma.

\begin{lem}\label{lem:gronwall}
    Let %
    $(e_n)_{n=0}^N$, $(f_n)_{n=0}^{N-1}$ and $(\varepsilon_n)_{n=0}^{N-1}$ be sequences of non-negative real numbers. Suppose there exists a constant $G \ge 0$ such that
    \begin{align*}
        e_n + \frac12 f_n \le (1+G\pi_n)(e_{n+1} + \pi_n E_n + \pi_n F_n) + \varepsilon_n, \sp 0 \le n \le N-1,
    \end{align*}
    where $E_n = \max_{n \le k \le N} e_k$ and $F_n = \sum_{k=n}^{N-1} f_k$ (and $F_N=0$).\\
    Then, assuming $\abspi \le \timestep_0(G)$, where $\timestep_0(G)>0$ is such that $3(1+G\timestep_0)\timestep_0 \le \frac12$,
    \begin{align*}
        E_0 + F_0  \le \K(G,T)\left( e_N + \sum_{k=0}^{N-1} \varepsilon_k\right).
    \end{align*}
\end{lem}
\begin{proof} First, define, for $0 \le n \le N$, $A_n \eqdef  e_n + \frac12 F_n$ and $B_n = \max_{n \le k \le N} A_k$, and observe that for fixed $n$, for $n \le k \le N$, $e_k \le A_k \le B_n$, so $e_n \le E_n \le B_n$. One also has $F_n = 2A_n - 2e_n \le 2 A_n \le 2 B_n$.
    One then computes %
    \begin{align*}
        A_n &= e_n + \frac12 f_n + \frac12 F_{n+1} \\ 
        &\le (1+G\pi_n)\,e_{n+1} + \frac12\,F_{n+1} + (1+G\pi_n)\,\pi_n\,(E_n+F_n) + \varepsilon_n \\
        &\le e_{n+1} + \frac12 F_{n+1} + G \pi_n e_{n+1} + 3(1+G \pi_n)\pi_n B_n + \varepsilon_n\\
        &\le (1+G\pi_n)B_{n+1} + 3(1+G \pi_n)\pi_n B_n + \varepsilon_n.
    \end{align*}
    Since $B_n=\max(A_n,B_{n+1})$, we also have
    \begin{align*}
        B_n \le (1+G\pi_n)B_{n+1} + 3(1+G \pi_n)\pi_n B_n + \varepsilon_n,
    \end{align*}
    hence
    \begin{align*}
        (1-3(1+G \pi_n)\pi_n)B_n \le (1+G\pi_n)B_{n+1} + \varepsilon_n.
    \end{align*}
    Since $\abspi$ is such that $3(1+G\abspi)\abspi \le \frac12$, we get
    \begin{align*}
        B_n \le (1+G_1 \pi_n)B_{n+1}+ 2\varepsilon_n,
    \end{align*}
    where $G_1 := 2(G+3+3G \timestep_0(G))$.

    From the classical discrete Gronwall's lemma, we then obtain, as $e_N=A_N=B_N$, that
    \begin{align*}
        B_0 \le e^{G_1 T}\left(e_N + 2\sum_{j=0}^{N-1}\varepsilon_j\right).
    \end{align*}
    Last, as $E_0 \le B_0$ and $F_0 \le 2 A_0 \le 2 B_0$, we obtain
    \begin{align*}
        E_0 + F_0 \le 3 B_0 \le 3e^{G_1 T}\left(e_N + 2\sum_{j=0}^{N-1}\varepsilon_j\right),
    \end{align*}
    which gives the result for $\K(G,T) = 6\,e^{G_1 T}$.
\end{proof}

\subsection{Convergence Analysis}

\bt\label{th:approx_scheme_error}
Under Assumptions \ref{h:ass b sigma f}, \ref{h:anticip marko}, \ref{hyp: holder data}, \ref{h:stability} and \ref{h:discrete anticip}, there exists a constant $C\ge0$ (independent of $\pi$) such that, for sufficiently small $\abspi$,
\begin{align*}
\sup_{t \in [0,\Td ]}\esp{|Y_t-\overline{Y}^\pi_t|^2} + \esp{\int_0^{\Td } |Z_t-\overline Z^\pi_t|^2\,dt}\le C\,\abspi .
\end{align*}
\et

\proof \textit{(Local error estimate.)}
For $0\le n<N$ and $t_n\le t<t_{n+1}$, set
\begin{align*}
\delta Y_t&\eqdef Y_t-\overline{Y}_t^\pi,\qquad \delta Z_t\eqdef Z_t-\overline Z_t^\pi, \\
\delta f_t&\eqdef  f(t,X_t,Y_t,Z_t,\tilde m(t,X_{t}))-f(t_n,X^\pi_{t_n},Y^\pi_{t_n},Z^\pi_{t_n},\mesf^{\pi}_{t_n}).
\end{align*}
For each $0\le n<N$ and $t_n\le t<t_{n+1}$, applying It\^o's formula to $|\delta Y_t|^2$ yields
\begin{align*}
\esp{|\delta Y_t|^2} + \esp{\int_t^{t_{n+1}}|\delta Z_s|^2ds}
= \esp{|\delta Y_{t_{n+1}}|^2} + 2\esp{\int_t^{t_{n+1}} \delta Y^{\top}_s\,\delta f_s\,ds}.
\end{align*}
Using Young's inequality $2ab \le \alpha a^2 + \alpha^{-1}b^2$ for a parameter $\alpha>0$ to be chosen later,
\begin{align}\label{eq:local_energy_new}
\esp{|\delta Y_t|^2}&+\esp{\int_t^{t_{n+1}}|\delta Z_s|^2ds} \\
\nonumber&\le \esp{|\delta Y_{t_{n+1}}|^2} + \alpha\esp{\int_t^{t_{n+1}}|\delta Y_s|^2ds} + \frac{1}{\alpha}\esp{\int_t^{t_{n+1}}|\delta f_s|^2ds}.
\end{align}
By the Lipschitz property of $f$ in $(x,y,z,\mu)$ and its H\"older regularity in time (see Assumptions \ref{h:ass b sigma f} and \ref{hyp: holder data}(iii)), for $s\in[t_n,t_{n+1})$,
\begin{align*}
|\delta f_s|^2 &\le C\Big( |s-t_n| + |X_s-X^\pi_{t_n}|^2 + |Y_s-Y^\pi_{t_n}|^2 + |Z_s-Z^\pi_{t_n}|^2 + \mathcal{W}_2^2(\tilde m(s,X_s),\mesf^{\pi}_{t_n}) \Big) \\
&\le C\Big( \abspi  + |X_s-X^\pi_{t_n}|^2 + |Y_s-Y_{t_n}|^2 + |\delta Y_{t_n}|^2 \\ &\qquad + |Z_s-\tilde Z^\pi_{t_n}|^2 + |\tilde Z^\pi_{t_n}-Z^\pi_{t_n}|^2 \\ &\qquad + \mathcal{W}_2^2(\tilde m(s,X_s),\tilde m(t_n,X_{t_n})) + \mathcal{W}_2^2(\tilde m(t_n,X_{t_n}),\mesf^{\pi}_{t_n}) \Big),
\end{align*}
where $\tilde Z^\pi_{t_n}$ is defined in \eqref{eq:Z bar}.

For any $t_n \le s \le t_{n+1}$, we have, from \eqref{e:euler} and from Theorem \ref{th:ex flow}, for some constant $C\ge0$,
\begin{align*}
    \esp{|X_s-X^\pi_{t_n}|^2} &\le 2\esp{|X_s-X_{t_n}|^2} + 2\esp{|X_{t_n}-X^\pi_{t_n}|^2} \le C\abspi , \\
    \esp{|Y_s-Y_{t_n}|^2} &= \esp{|u(s,X_s)-u(t_n,X_{t_n})|^2} \le C\abspi .
\end{align*}
In addition, from \eqref{e:Z esp} and the definition of $\tilde Z^\pi_{t_n}$, by Jensen's inequality, we get
\begin{align} \label{eq:Z_bar}
\esp{|\tilde Z^\pi_{t_n}-Z^\pi_{t_n}|^2} \le \esp{\left|\espc{t_n}{\pi_n^{-1}\int_{t_n}^{t_{n+1}} \delta Z_s ds}\right|^2} \le \pi_n^{-1}\esp{\int_{t_n}^{t_{n+1}} |\delta Z_s|^2 ds}.
\end{align}
Last, the anticipated terms are controlled by Assumptions \ref{hyp: holder data}(iv) and \ref{h:discrete anticip}:
\begin{align*}
&\esp{\mathcal{W}_2^2(\tilde m(s,X_s),\tilde m(t_n,X_{t_n}))} + \esp{\mathcal{W}_2^2(\mesf^{\pi}_{t_n}, \tilde m(t_n,X_{t_n}))} \\ \le &C\abspi + C\max_{n \le k \le N} \esp{|\delta Y_{t_k}|^2} + C\esp{\int_{t_n}^{T} |\delta Z_t|^2 dt}.
\end{align*}

All in all, we have shown that, for any $t_n \le s \le t_{n+1}$,
\begin{align*}
&\esp{|\delta f_s|^2} \\ \le& C\Big( \abspi  + \max_{n \le k \le N }\esp{|\delta Y_{t_k}|^2} + \esp{|Z_s-\tilde Z^\pi_{t_n}|^2}\\ &\qquad {}+ \pi_n^{-1} \int_{t_n}^{t_{n+1}} \esp{|\delta Z_u|^2} du + \int_{t_n}^{T} \esp{|\delta Z_u|^2} du \Big),
\end{align*}
hence, for any $t_n \le t < t_{n+1}$,
\begin{align*}
    \esp{|\delta Y_t|^2}+\esp{\int_t^{t_{n+1}}|\delta Z_s|^2ds}
\le& \esp{|\delta Y_{t_{n+1}}|^2} + \alpha\esp{\int_t^{t_{n+1}}|\delta Y_s|^2ds} \\ &\qquad {}+ \frac{C}{\alpha}\Big( \pi_n\abspi + \pi_n  \max_{n \le k \le N}\esp{|\delta Y_{t_k}|^2}\\ &\qquad\quad {}+ \int_{t_n}^{t_{n+1}} \esp{|Z_s-\tilde Z^\pi_{t_n}|^2} ds \\ &\quad+ \int_{t_n}^{t_{n+1}} \esp{|\delta Z_s|^2} ds + \pi_n   \int_{t_n}^{T} \esp{|\delta Z_s|^2} ds \Big).
\end{align*}

\textit{(Discrete error recursion.)}  Using Gronwall's lemma on the interval $[t_n, t_{n+1}]$, we obtain, for each $t_n \le t \le t_{n+1}$,
\begin{align}\label{e:gronwall}
\esp{|\delta Y_t|^2} &\le e^{\alpha \pi_n } \Big(\esp{|\delta Y_{t_{n+1}}|^2} + \frac{C}{\alpha}\Big( \pi_n\abspi + \pi_n  \max_{n \le k \le N}\esp{|\delta Y_{t_k}|^2} \\ \nonumber &\qquad+ \int_{t_n}^{t_{n+1}} \esp{|Z_s-\tilde Z^\pi_{t_n}|^2} ds + \int_{t_n}^{t_{n+1}} \esp{|\delta Z_s|^2} ds  +  \pi_n \int_{t_n}^{T} \esp{|\delta Z_s|^2} ds \Big)\Big),
\end{align}
and substituting this estimate back into the previous inequality to get
\begin{align}
    \nonumber &\esp{|\delta Y_t|^2}+\esp{\int_t^{t_{n+1}}|\delta Z_s|^2ds}
\\ \label{eq:local_energy_final} \le& (1+\alpha \pi_n  e^{\alpha \pi_n })\Big(\esp{|\delta Y_{t_{n+1}}|^2}  + \frac{C}{\alpha}\Big( \pi_n\abspi + \pi_n \max_{n \le k \le N} \esp{|\delta Y_{t_k}|^2} \\ 
&\qquad+ \int_{t_n}^{t_{n+1}} \esp{|Z_s-\tilde Z^\pi_{t_n}|^2} ds  + \int_{t_n}^{t_{n+1}} \esp{|\delta Z_s|^2} ds  + \pi_n  \int_{t_n}^{T} \esp{|\delta Z_s|^2} ds \Big)\Big). \nonumber
\end{align}
Choosing $\alpha$ large enough to absorb the penultimate term $\int_{t_n}^{t_{n+1}} \esp{|\delta Z_s|^2} ds$ in the left hand side, and then $\abspi$ small enough, we obtain, for $t=t_n$,
\begin{align*}
    &\esp{|\delta Y_{t_n}|^2}+\frac12\esp{\int_{t_n}^{t_{n+1}}|\delta Z_s|^2ds}\\ &\le (1+C \pi_n )\Big(\esp{|\delta Y_{t_{n+1}}|^2}  + \pi_n\abspi + \int_{t_n}^{t_{n+1}} \esp{|Z_s-\tilde Z^\pi_{t_n}|^2} ds \\ &  + \pi_n \max_{n \le k \le N} \esp{|\delta Y_{t_k}|^2} + \pi_n  \int_{t_n}^{T} \esp{|\delta Z_s|^2} ds \Big).
\end{align*}
Denoting $e_n := \esp{|\delta Y_{t_n}|^2}$, $E_n := \max_{n \le k \le N} e_k$, $f_n := \int_{t_n}^{t_{n+1}} \esp{|\delta Z_s|^2} ds$, $F_n = \sum_{k=n}^{N-1} f_k = \int_{t_n}^T \esp{|\delta Z_s|^2} ds$ and $\varepsilon_n = (1+C\pi_n)(\pi_n\abspi + \int_{t_n}^{t_{n+1}} \esp{|Z_s-\tilde Z^\abspi_{t_n}|^2} ds)$, the above writes, for any $0 \le n < N$,
\begin{align*}
e_n + \frac12 f_n \le (1+C\pi_n)(e_{n+1} + \pi_n E_n + \pi_n F_n) + \varepsilon_n,
\end{align*}
with $\sum_{n=0}^{N-1} \varepsilon_n \le C\abspi$ using $\sum_{n=0}^{N-1}\pi_n=T$ and Lemma \ref{lem:Z error}.

\textit{(Convergence estimate.)} The extended Gronwall lemma \ref{lem:gronwall} then yields
\begin{align}
 \max_{0 \le n \le N }\esp{|\delta Y_{t_n}|^2} + \int_0^T \esp{|\delta Z_s|^2} ds &\le C\left(\esp{|\delta Y_T|^2}  + \abspi\right) \le C\abspi, \label{eq:Y_conv}
\end{align}
where we used Lemma \ref{lem:terminal_conditions}.

To conclude, coming back to \eqref{e:gronwall} and using \eqref{eq:Y_conv} and Lemma \ref{lem:Z error}, we obtain, for each $t \in [0,T]$,
\begin{align*}
\esp{|\delta Y_t|^2} &\le C\abspi .
\end{align*}
Finally, using Lemma \ref{lem:terminal_conditions} to obtain $\sup_{t \in [T,\Td]} \esp{|\delta Y_t|^2} + \int_T^{\Td} \esp{|\delta Z_t|^2} dt \le C\abspi$ allows to conclude the proof.
\finproof

\mathchardef\piconst="119

{
\begin{rem}[Piecewise constant reconstruction]\label{rem:piecewise-constant}
Under the hypotheses of Theorem~\ref{th:approx_scheme_error}, set
$Y_t^{\rm pc}=Y^\pi_{t_n}$ and $Z_t^{\rm pc}=Z^\pi_{t_n}$ on
$[t_n,t_{n+1})$, with $Y_T^{\rm pc}=Y_T^\pi$. Then
\[
 \sup_{t\leq T}\mathbb E|Y_t-Y_t^{\rm pc}|^2
 +\mathbb E\!\int_0^T|Z_t-Z_t^{\rm pc}|^2dt\leq C\abspi.
\]\end{rem}
{\noindent \textit{Proof}. $\, $}
For $Y$, write, for $t\in[t_n,t_{n+1})$,
\[
 \mathbb E|Y_t-Y_t^{\rm pc}|^2
 \leq 2\mathbb E|Y_t-Y_{t_n}|^2
 +2\mathbb E|Y_{t_n}-Y^\pi_{t_n}|^2.
\]
The second term is bounded by $C\abspi$ by
Theorem~\ref{th:approx_scheme_error}, since
$Y^\pi_{t_n}=\overline Y^\pi_{t_n}$.
For the first term, $Y_t=u(t,X_t)$ and the regularity of $u$ in
Theorem~\ref{th:ex flow} give
\[
 \mathbb E|Y_t-Y_{t_n}|^2
 \leq C\bigl(t-t_n+\mathbb E|X_t-X_{t_n}|^2\bigr)\leq C\abspi,
\]
where $\mathbb E|X_t-X_{t_n}|^2\leq C(t-t_n)$ follows from
Assumption~\ref{h:ass b sigma f}(iv).
For $Z$, let $\tilde Z^\pi$ be the conditional average defined in
\eqref{eq:Z bar}. By \eqref{e:Z esp} and Jensen's inequality,
\[
 \sum_{n=0}^{N-1}\pi_n
 \mathbb E|\tilde Z^\pi_{t_n}-Z^\pi_{t_n}|^2
 \leq\mathbb E\!\int_0^T|Z_t-\overline Z^\pi_t|^2dt.
\]
Thus, writing $Z_t-Z_t^{\rm pc}=(Z_t-\tilde Z^\pi_{t_n})
+(\tilde Z^\pi_{t_n}-Z^\pi_{t_n})$, the bound follows from
$|a+b|^2\leq2|a|^2+2|b|^2$, Lemma~\ref{lem:Z error}, and
Theorem~\ref{th:approx_scheme_error}.\ \finproof
}

We conclude this section by applying the discretization scheme to two examples of \citet{peng2009anticipated}, using exact conditional expectations.

\bex
Let $X_t=x_0+W_t$, $t_n=n\timestep$, $T=N\timestep$ and $\theta=\ell\timestep$ for positive integers $N,\ell$. Write $\Delta W_n=W_{t_{n+1}}-W_{t_n}$. In each example, the stated solution also specifies the terminal data on $[T,T+\theta]$.

\noindent
\emph{(i)} \cite[Example 4.3]{peng2009anticipated}
Let $Y_t = t X_t$ for $t \in [0,\Td]$. One easily computes $\espc{t}{Y_{\td}} = (\td)X_t$ for $0 \le t \le T$. It\^o's formula gives $dY_t = X_t dt + t dW_t = \frac{\espc{t}{Y_{\td}}}{\td} dt + t dW_t$, hence setting $Z_t=t$, $t\in[0,\Td]$, we obtain that $(Y,Z)$ solves the ABSDE with driver $-\frac{\espc{t}{Y_{\td}}}{\td}$ and terminal condition $Y_t=tX_t$, $Z_t=t$, $t \in [T,\Td]$. Uniqueness follows from Theorem~\ref{th:ex uni marko}. The uniform time-regularity conditions in Assumption~\ref{hyp: holder data}(i) and (iii) fail for the terminal function and the driver, respectively.

Regarding the discretization scheme, with $m^\pi_{t_n}=\mathcal L_{t_n}(Y^\pi_{t_{n+\ell}})$, backward induction gives $Y^\pi_{t_n}=Y_{t_n}$ and $Z^\pi_{t_n}=t_{n+1}$ for $n<N$. Thus $Y$ is exact on the grid, but not between dates: the martingale increment $t_{n+1}\Delta W_n$ gives $\overline Z^\pi_t=t_{n+1}$ on $[t_n,t_{n+1})$, whereas $Z_t=t$. The reconstruction~\eqref{ypit} gives the errors
\[
 \mathbb E\int_0^T |Z_t-\overline Z^\pi_t|^2\,dt=\frac{T\timestep^2}{3},
 \qquad \sup_{t\le T}\mathbb E|Y_t-\overline Y^\pi_t|^2=\frac{4\timestep^3}{27}.
\]

\noindent
\emph{(ii)} \cite[Example 5.3]{peng2009anticipated} Let $Z_t = 2 X_t$ for $t \in [0,\Td]$. One easily computes $\sqrt{\frac{\piconst}{2\theta}}\espc{t}{|Z_{t+\theta}-Z_t|} = 2$ for $0 \le t \le T$. Let $Y_t = X^2_t+t-2T$ for $t \in [0,\Td]$. It\^o's formula gives $dY_t = 2 X_t dW_t + 2 dt = \sqrt{\frac{\piconst}{2\theta}}\espc{t}{|Z_{t+\theta}-Z_t|} dt + Z_t dW_t$, so $(Y,Z)$ solves the ABSDE with driver $-\sqrt{\frac{\piconst}{2\theta}}\espc{t}{|Z_{t+\theta}-Z_t|}$ and terminal condition $Y_t = X^2_t+t-2T$, $Z_t=2X_t$, $t \in [T,\Td]$. Note that the quadratic terminal function falls outside Assumption~\ref{h:ass b sigma f}(i). However, Brownian fourth moments give the integrability required to apply Theorem~\ref{th:ex uni marko} via Remark~\ref{rem:markov-terminal-integrability}.

Regarding the discretization scheme, with $m^\pi_{t_n}=\mathcal L_{t_n}(Z^\pi_{t_{n+\ell}})$, the backward step recovers both grid values: $Z^\pi_{t_n}=2X_{t_n}$, and the driver $-2$ cancels the $2\timestep$ in $\mathbb E_{t_n}[Y_{t_{n+1}}]=Y_{t_n}+2\timestep$. Here the drift in $dY_t=2\,dt+2X_t\,dW_t$ is constant, so the reconstruction~\eqref{ypit} recovers both $Y$ and $Z$ between dates as well.
\eex

\begingroup
\mathchardef\Delta="7101
\mathchardef\delta="710E
\section{\texorpdfstring{\citet{AgarwalDeMarcoGobetLopezNoubiagainZhou18}'s MVA ABSDE Example}{Agarwal et al.'s MVA ABSDE Example}: The Markovian ABSDE Perspective}\label{s:mva}

 In the remaining sections of the paper we revisit \citet{AgarwalDeMarcoGobetLopezNoubiagainZhou18}'s MVA ABSDE example.
 
\def\Delta{\theta}
\def\m0{m}

\subsection{\texorpdfstring{\citet{AgarwalDeMarcoGobetLopezNoubiagainZhou18}'s Setup}{Agarwal et al.'s Setup}}

Fix $\Delta>0$. Assuming Black--Scholes dynamics 
\[
 dS_t=\mu S_tdt+\sigma S_tdW_t, 
\]
the risk-neutral price process $ V^{bs}$
of an option with payoff $\Phi(S_T)$ solves (assuming constant drifts $\mu$ above and risk-free rate $r$ below)
\begin{equation}\label{eq:bs}
 V^{bs}_t=\Phi(S_T)+\int_t^T 
 \left[ Z^{bs}_s\sigma^{-1}(r-\mu) - r{\color{black}V_s^{bs}}\right]
 ds-\int_t^T Z^{bs}_sdW_s  ,
\end{equation}
for some progressive integrable process $Z^{bs}$,
while the value process accounting for \citet{AgarwalDeMarcoGobetLopezNoubiagainZhou18}'s MVA (of an ES initial margin) solves
\begin{equation}\label{eq:cvar-mkabsde-numerical}
 V_t=\Phi(S_T) +\int_t^T\left[
 Z_s\sigma^{-1}(r-\mu)
 +R\,\ES^{\alpha}_s
 \bigl(V_s-V_{(s+\Delta)\wedge T}\bigr)
- rV_s \right]ds-\int_t^TZ_sdW_s ,
\end{equation}
for some progressive integrable process $Z$.
Here $R$ is the funding rate for initial margin
minus the rate paid by the clearing house on the deposit.
Hence their {\color{black}${\rm MVA}_t=V_t-V_t^{bs}$} solves
\beql{eq:cvar-mkabsde-mva}
& {\rm MVA}_t= \int_t^T\Big[
 \zeta_s\sigma^{-1}(r-\mu)
 +R\,\ES^{\alpha}_s
 \bigl(V^{bs}_s-V^{bs}_{(s+\Delta)\wedge T}+{\rm MVA}_s-{\rm MVA}_{(s+\Delta)\wedge T} \bigr)
 \\&\qqq - r  {\rm MVA}_s  \Big] ds-\int_t^T \zeta_s dW_s ,
\eeql
for some progressive integrable process $\zeta(=Z-Z^{bs})$.

\subsection{Mapping With This Paper's Setup}
In this setup, the unknowns $(Y,Z)$ of our scheme are therefore
$({\rm MVA},\zeta)$, with terminal condition ${\rm MVA}_T=0$.
The Black--Scholes price $V^{bs}$ is known analytically.
{\color{black}Writing $\bar t=(t+\Delta)\wedge T$ and
$m_t=\mathcal L(-V_{\bar t}\mid\mathcal F_t)$, conditional cash invariance
\citep{artzner1999coherent} gives
\[
 \ES_t^\alpha(V_t-V_{\bar t})=V_t+\ES^\alpha(m_t).
\]
This
identifies the generator of \eqref{eq:cvar-mkabsde-mva} as
\begin{equation}\label{eq:mva-generator}
 f^{mva}(t,x,y,z,m)=(R-r)y+\frac{r-\mu}{\sigma}z
 +R\left[v^{bs}(t,x)+\ES^{\alpha}(m)\right].
\end{equation}
Here $v^{bs}(t,x)$ is the analytic Black--Scholes price at time $t$ and spot
$x$, $y$ and $z$ represent the MVA and its control $\zeta$, and
$\ES^{\alpha}(m)$ is the expected shortfall of a loss with law $m$.}
The dependence of the conditional risk measure on the future value of the
solution makes \eqref{eq:cvar-mkabsde-mva} (like \eqref{eq:cvar-mkabsde-numerical} in the first place) an anticipated, nonlinear
equation.

{%
On a grid $t_n=n\timestep$ with $\timestep=T/N$ and $\theta/\timestep$ an integer, set
$\bar n=\min\{n+\theta/\timestep,N\}$. Start from $\mathrm{MVA}^{\timestep}_T=0$.
For $n=N-1,\ldots,0$, the MVA values at later grid dates are already known and determine 
\[
 c_n^{\timestep}=\ES^\alpha_{t_n}\!\left(-v^{bs}(t_{\bar n},S^{\timestep}_{t_{\bar n}})
                                  -\mathrm{MVA}^{\timestep}_{t_{\bar n}}\right).
\]
The backward scheme of Section~\ref{sse:thesche}, with
generator~\eqref{eq:mva-generator}, then reads
\begin{equation}\label{eq:mva-grid-step}
\begin{aligned}
 \zeta^{\timestep}_{t_n}
 &=\mathbb E_{t_n}\!\left[
   \frac{\mathrm{MVA}^{\timestep}_{t_{n+1}}(W_{t_{n+1}}-W_{t_n})}{\timestep}\right],\\
 \mathrm{MVA}^{\timestep}_{t_n}
 &=\frac{\mathbb E_{t_n}[\mathrm{MVA}^{\timestep}_{t_{n+1}}]
   +\timestep\left[\tfrac{r-\mu}{\sigma}\zeta^{\timestep}_{t_n}
   +R\bigl(v^{bs}(t_n,S^{\timestep}_{t_n})+c_n^{\timestep}\bigr)\right]}{1-\timestep(R-r)}.
\end{aligned}
\end{equation}
}

\subsection[Assumptions Verification]{%
{Markovian ABSDE Assumptions Verification}}

{%
\bp[Assumptions for the MVA BSDE]\label{prop:mva-assumptions}
For the call and butterfly payoffs, the MVA BSDE~\eqref{eq:cvar-mkabsde-mva}
satisfies Assumptions~\ref{h:ass b sigma f}, \ref{h:anticip marko}
and~\ref{hyp: holder data}. In particular, Theorem~\ref{th:ex uni marko} gives
a unique square-integrable solution; for each initial state $(t,x)$, and there exists a Borel function ${\rm mva}$ representing the MVA flow, in the sense detailed by Theorem~\ref{th:ex flow}.

Fix $S=S^{0,S_0}$ and a uniform grid of step $\abspi=T/N$ with
$\Delta/\abspi$ a positive integer. Set $\bar n=\min\{n+\Delta/\abspi,N\}$.
Let $S^\pi$ be the Euler approximation
of $S$ and $\mathrm{MVA}^{\timestep}$ the time-discrete MVA, with
$\mathrm{MVA}^{\timestep}_T=0$. The discrete law
\begin{equation}\label{eq:mva-discrete-law}
 m^\pi_{t_n}=\mathcal L_{t_n}\!\left(
 -v^{bs}(t_{\bar n},S^\pi_{t_{\bar n}})-\mathrm{MVA}^{\timestep}_{t_{\bar n}}\right),
 \qquad t_{\bar n}=(t_n+\Delta)\wedge T ,
\end{equation}
satisfies Assumptions~\ref{h:stability} and~\ref{h:discrete anticip}.
Hence the time-discretization error satisfies the bound of
Theorem~\ref{th:approx_scheme_error}.
\ep

\begin{proof}
\emph{Existence and uniqueness (Assumption~\ref{h:ass b sigma f}).}
The terminal MVA and its prescribed terminal control are both zero, so
Assumption~\ref{h:ass b sigma f}(i) holds. The stock drift and diffusion
are linear in the spot, which gives Assumption~\ref{h:ass b sigma f}(iv).
Extend the option payoff $\Phi$ and $v^{bs}$ by zero to nonpositive spots.
Both are Lipschitz in the spot, uniformly in time for $v^{bs}$. Together
with $|\ES^\alpha(m)-\ES^\alpha(m')|\leq(1-\alpha)^{-1}\mathcal W_2(m,m')$,
this gives the Lipschitz bound on $f^{mva}$ in~\eqref{eq:mva-generator}.

For a candidate pair $(Y,Z)$, use $S_s^{t,x}=x$ before $t$ and set
\[
 m_s^{t,x}(Y,Z)=
 \begin{cases}
 \mathcal L_s(-v^{bs}(s+\Delta,S_{s+\Delta}^{t,x})-Y_{s+\Delta}),
      & s+\Delta<T,\\
 \mathcal L_s(-\Phi(S_T^{t,x})), & s+\Delta\ge T .
 \end{cases}
\]
When the margin period reaches maturity, the total future value is the
payoff.
In particular, $S^{0,0}=0$ and $\Phi(0)=v^{bs}(s,0)=0$ imply
$m_s^{0,0}(0,0)=\delta_0$ and $f^{mva}(s,0,0,0,\delta_0)=0$,
as required by Assumption~\ref{h:ass b sigma f}(ii).

If $Y$ is $\F^t$ progressive, both $S^{t,x}$ and $Y$ depend only on Brownian
increments after $t$. The history before $t$ is independent of these increments,
so conditioning the loss on $\mathcal F_s^t$ or on $\mathcal F_s$ gives the same law.
At fixed $(t,x)$, coupling two candidates with the
same stock gives, for $s+\Delta<T$,
\[
 \mathcal W_2^2\!\left(m_s^{t,x}(Y,Z),m_s^{t,x}(Y',Z')\right)
 \leq \mathbb E_s|Y_{s+\Delta}-Y'_{s+\Delta}|^2 .
\]
For $s+\Delta\ge T$ the laws coincide. The kernel
$\rho_s(dr)=\mathbf1_{\{s+\Delta<T\}}\delta_{s+\Delta}(dr)$ is
admissible by the substitution $r=s+\Delta$ in the time integral.
Now fix $(Y,Z)$ and vary the starting point of the stock. If
$s+\Delta<T$, the term $Y_{s+\Delta}$ cancels. Thus the
Lipschitz bounds on $v^{bs}$ and $\Phi$ give
\[
 \bigl\|\mathcal W_2(m^{t,x}(Y,Z),m^{t',x'}(Y,Z))\bigr\|_{\mathcal H^2(T)}^2
 \leq C\|S^{t,x}-S^{t',x'}\|_{\mathcal S^2}^2 .
\]
This proves Assumption~\ref{h:ass b sigma f}(iii).
Theorem~\ref{th:ex uni marko} gives existence and uniqueness, in agreement
with \citet[Corollary~3.1]{AgarwalDeMarcoGobetLopezNoubiagainZhou18}.

\emph{Markov representation of the anticipated law (Assumption~\ref{h:anticip marko}).}
Let $(u,u')$ be Borel functions satisfying the integrability condition of
Assumption~\ref{h:anticip marko}, and set $\bar s=(s+\Delta)\wedge T$.
The conditional law of $S_{\bar s}^{t,x}$ given $\mathcal F_s$ depends
only on the current spot $S_s^{t,x}$. Thus, for almost every $s\ge t$,
\[
 \begin{aligned}
 m_s^{t,x}(u(\cdot,S^{t,x}),u'(\cdot,S^{t,x}))
   &=m^{u,u'}(s,S_s^{t,x}),\\
 m^{u,u'}(s,\xi)
   &=\mathcal L\!\left(-v^{bs}(\bar s,S_{\bar s}^{s,\xi})
       -\mathbf1_{\{s+\Delta<T\}}u(\bar s,S_{\bar s}^{s,\xi})\right).
 \end{aligned}
\]
For any threshold $a$, the probability that the quantity in the second line
is at most $a$ is measurable in $(s,\xi)$, by integration over the Gaussian
increment. Square integrability along the stock process allows a
$\mathcal P_2$-valued version to be chosen on all states.
This proves Assumption~\ref{h:anticip marko}. Theorem~\ref{th:ex flow} then grants the existence of a Borel function ${\rm mva}$ representing the MVA flow.

\emph{Time regularity (Assumption~\ref{hyp: holder data}).}
Assumption~\ref{hyp: holder data}(i)--(ii) follows from the zero terminal
data and the time-independent stock coefficients. For a call, the Black--Scholes
formula gives $\sup_x|v^{bs}(t,x)-v^{bs}(s,x)|\le C|t-s|^{1/2}$.
The butterfly is a linear combination of three calls, so the same bound
holds. This proves Assumption~\ref{hyp: holder data}(iii) for $f^{mva}$.
By Proposition~\ref{markov a priori} and Theorem~\ref{th:ex flow}, the
total price function $v=v^{bs}+{\rm mva}$ satisfies
\[
 |v(t,x)-v(s,y)|\le C\bigl(|x-y|+(1+|x|+|y|)|t-s|^{1/2}\bigr).
\]
Along the solution, the anticipated law at time $t$ and spot $x$ is
$\widetilde m(t,x)=\mathcal L(-v(\bar t,S_{\bar t}^{t,x}))$.
Using the same Gaussian draw for both stock transitions, we obtain from
the preceding estimate
\[
 \begin{aligned}
 \mathcal W_2(\widetilde m(t,x),\widetilde m(s,y))
 &\le \|v(\bar t,S_{\bar t}^{t,x})-v(\bar s,S_{\bar s}^{s,y})\|_{L^2}\\
 &\le C\bigl(|x-y|+(1+|x|+|y|)|t-s|^{1/2}\bigr),
 \end{aligned}
\]
which proves Assumption~\ref{hyp: holder data}(iv).

\emph{Stability and consistency of the discrete law (Assumptions~\ref{h:stability} and~\ref{h:discrete anticip}).}
Since $t_{\bar n}>t_n$ for $n<N$, the discrete law in~\eqref{eq:mva-discrete-law} does not depend on
$\mathrm{MVA}^{\timestep}_{t_n}$ when the future grid values are fixed.
Thus Assumption~\ref{h:stability} holds with Lipschitz constant zero.
Coupling the discrete and exact future losses gives
\[
 \begin{aligned}
 \mathbb E\mathcal W_2^2(m^\pi_{t_n},\widetilde m(t_n,S_{t_n}))
 &\le C\mathbb E|S^\pi_{t_{\bar n}}-S_{t_{\bar n}}|^2
          +2\mathbb E|\mathrm{MVA}^{\timestep}_{t_{\bar n}}-\mathrm{MVA}_{t_{\bar n}}|^2\\
 &\le C\left(\abspi+\max_{n\le k\le N}\mathbb E|\mathrm{MVA}^{\timestep}_{t_k}-\mathrm{MVA}_{t_k}|^2\right)
 \end{aligned}
\]
by the Euler estimate~\eqref{e:euler}, proving
Assumption~\ref{h:discrete anticip}. Theorem~\ref{th:approx_scheme_error}
therefore applies.
\end{proof}
}

\section{\texorpdfstring{\citet{AgarwalDeMarcoGobetLopezNoubiagainZhou18}'s MVA ABSDE Example}{Agarwal et al.'s MVA ABSDE  Example}: Numerical Schemes}\label{s:mva-numerical-approximation}

{%
\mathchardef\ell="0160\relax

For numerical purposes, the time-discretized ABSDE \eqref{eq:mva-grid-step} needs to be discretized in space, which involves the following steps.

\subsection{Approximating the Conditional Expected Shortfall\label{ss:aces}}
{Starting from the spot $x$, suppose the loss can be written
as $L=\ell_x(U)$ with $U$ uniform on $(0,1)$. Gauss--Legendre nodes and weights
$(u_j,p_j)_{j=1}^Q$ approximate its distribution function $F_x(z)=\int_0^1\mathbf 1_{\{\ell_x(u)\le z\}}\,du$ by
\begin{equation}\label{eq:es-quadrature}
 F_x^Q(z):=\sum_{j=1}^Q p_j\,\mathbf 1_{\{\ell_x(u_j)\le z\}}.
\end{equation}
Hence
\[
 \ES^\alpha(L\mid S_t=x)=\frac{1}{1-\alpha}\int_\alpha^1 F_x^{-1}(p)\,dp
 \ \simeq\ \frac{1}{1-\alpha}\int_\alpha^1(F_x^Q)^{-1}(p)\,dp.
\]
To compute the last integral, we sort the losses $\ell_x(u_j)$ from largest to smallest
and average the worst $1-\alpha$ of their probability mass,
{taking only the required fraction of the last weight \citep[Proposition~8]{rockafellar2002general}.}
{More precisely, write $L_{(1)}\ge\cdots\ge L_{(Q)}$ for the sorted losses and
$p_{(j)}$ for the weight of $L_{(j)}$. With $k$ the first index such that
$\sum_{j=1}^k p_{(j)}\ge 1-\alpha$, the weighted tail average is
\begin{equation}\label{eq:es-weighted-tail}
 \frac{1}{1-\alpha}\int_\alpha^1 (F_x^Q)^{-1}(p)\,dp
 =\frac{\displaystyle\sum_{j=1}^{k-1}p_{(j)}L_{(j)}
        +\Bigl(1-\alpha-\sum_{j=1}^{k-1}p_{(j)}\Bigr)L_{(k)}}{1-\alpha}.
\end{equation}}

\subsection{Hermite Regression}
In the experiments, write $S_n=S_{t_n}$ for the exact grid spot and denote by $S_n^m$ its value on path $m$ and by $R_m$ the value on path $m$ of some regressand $R$.
At $t_n>0$, we estimate $x\mapsto\mathbb E[R\mid S_n=x]$ from the pairs $(S_n^m,R_m)$, as follows.
The standardized log-spot is
\[
 w_n(x)=\frac{\log(x/S_0)-(\mu-\sigma^2/2)t_n}{\sigma\sqrt{t_n}}.
\]
On path $m$, $w_m=w_n(S_n^m)=W_{t_n}^m/\sqrt{t_n}$. We fit a degree-two Hermite polynomial:
\begin{equation}\label{eq:hermite-fit}
 \begin{aligned}
 P_\beta(w)&=\beta_0+\beta_1 w+\beta_2\frac{w^2-1}{\sqrt{2}},\\
\widehat\beta&=\arg\min_{\beta\in\mathbb R^3}\left\{
 \sum_{m=1}^M\bigl(R_m-P_\beta(w_m)\bigr)^2+\lambda|\beta|^2\right\}.
 \end{aligned}
\end{equation}
The penalty $\lambda=10^{-10}$ stabilizes the fit. The fitted function of spot is
$\widehat{\mathbb E}_n[R](x)=P_{\widehat\beta}(w_n(x))$. At $t_0=0$ the fit is constant.

\begingroup
\subsection{Application to the Backward MVA Scheme}

We first simulate $M$ stock paths using the exact Black--Scholes transition. Assume that,
at some time step $n$, an MVA approximation $\widehat{\rm MVA}_{n'}$ to the MVA pricing function ${\rm mva}(t_{n'},\cdot)$ of Proposition \ref{prop:mva-assumptions} is already
available at each later date $t_{n'}$, $n<n'\le N$,
with $\widehat{\rm MVA}_N\equiv0$. The corresponding total price approximation is
$\widehat v_{n'}=v^{bs}(t_{n'},\cdot)+\widehat{\rm MVA}_{n'}$.

\begingroup
\mathchardef\Delta="7101
\begin{samepage}
Write $\Delta W_n=W_{t_{n+1}}-W_{t_n}$. Two Hermite regressions give
\begin{subequations}\label{eq:mva-hermite-scheme}
\begin{align}
 \widetilde{\rm MVA}_n
 &=\widehat{\mathbb E}_n\!\left[\widehat{\rm MVA}_{n+1}(S_{n+1})\right],
 \label{eq:mva-mean-regression}\\[1mm]
 \widehat\zeta_n
 &=\widehat{\mathbb E}_n\!\left[
 \frac{\bigl(\widehat{\rm MVA}_{n+1}(S_{n+1})-\widetilde{\rm MVA}_n(S_{n})\bigr)\Delta W_n}{\timestep}
 \right].\label{eq:mva-z-regression}
\end{align}
\end{subequations}
\end{samepage}
\endgroup
(Centering the target in~\eqref{eq:mva-z-regression} reduces sampling noise.)

For the MVA update~\eqref{eq:mva-grid-step}, we also need  an estimator for the ES of the loss at
$t_{\bar n}=(t_n+\Delta)\wedge T$, conditional on each sampled value $S_n^m$ of the current spot. Write $\Delta_{t_n}=t_{\bar n}-t_n$.
On path $m$, set $x=S_n^m$. At the Gauss--Legendre node $u_j$, the Black--Scholes transition from $x$ gives the future spot
\[
 y_x(u_j)=x\exp\!\left[\left(\mu-\frac{\sigma^2}{2}\right)\Delta_{t_n}
 +\sigma\sqrt{\Delta_{t_n}}\,F_{\mathcal N}^{-1}(u_j)\right],
\]
where $F_{\mathcal N}^{-1}$ is the standard normal quantile. The loss $ \ell_x(u_j)$ at this node is estimated by
\begin{equation}\label{eq:mva-node-loss}
 -\widehat v_{\bar n}\bigl(y_x(u_j)\bigr)
 =-v^{bs}\bigl(t_{\bar n},y_x(u_j)\bigr)
  -\widehat{\rm MVA}_{\bar n}\bigl(y_x(u_j)\bigr).
\end{equation}
Applying~\eqref{eq:es-weighted-tail} to these estimated losses with weights $p_j$ gives
$\widehat c_n(S_n^m)$. At time $t_n$, a first estimate of MVA on path $m$ is then provided by the following fully-discrete version of \eqref{eq:mva-grid-step}:
\begin{equation}\label{eq:mva-path-target}
 \mathrm{MVA}^{\dagger}_n (S_n^m)=
 \frac{\widetilde{\rm MVA}_n(S_n^m)
 +\timestep\left[\tfrac{r-\mu}{\sigma}\widehat\zeta_n(S_n^m)
 +R\bigl(v^{bs}(t_n,S_n^m)+\widehat c_n(S_n^m)\bigr)\right]}
 {1-\timestep(R-r)} .
\end{equation}
However, $\mathrm{MVA}^{\dagger}_n$ is only defined at the simulated spatial nodes $S_n^m$. In order to obtain an estimate $\widehat{\rm MVA}_n$ defined for all $S$ (as necessary for computing the conditional expected shortfalls of the losses at later stages in the algorithm), we then use 
$\mathrm{MVA}^{\dagger}_n$ as target in a Hermite regression against the $S_n^m$.  
\par\endgroup

\subsection{Classical BSDE Proxies}

For solving the MVA ABSDE \eqref{eq:cvar-mkabsde-mva} numerically, an alternative to our MVA ABSDE scheme
above is to resort to the classical BSDE approximations of \citet{AgarwalDeMarcoGobetLopezNoubiagainZhou18}.
They approximate the loss $V_s-V_{\bar s}$ by $-Z_s(W_{\bar s}-W_s)$,
where $\bar s=(s+\Delta)\wedge T$. Conditional on $\mathcal F_s$, this
approximation is centered Gaussian with standard deviation $|Z_s|\sqrt{\bar s-s}$.
Its expected shortfall is therefore $C_\alpha|Z_s|\sqrt{\bar s-s}$, where
$C_\alpha$ is the expected shortfall of a standard normal variable at level
$\alpha$. This gives the nonlinear proxy}
\begin{align*}
 V_t^{nl}
 &={\Phi(S_T)}+\int_t^T\left[
 -rV_s^{nl}+Z_s^{nl}\sigma^{-1}(r-\mu)\right.\\
 &\hspace{4.1cm}\left.
 +RC_\alpha\sqrt{\bar s-s}\,|Z_s^{nl}|
 \right]ds-\int_t^TZ_s^{nl}dW_s .
\end{align*}
Their linear approximation
replaces $Z^{nl}$ in the source term by the Black--Scholes hedge
$Z^{bs}$. Thus the nonlinear and linear equations are small-$\Delta$ proxies,
whereas our first computation targets {\color{black}\eqref{eq:cvar-mkabsde-mva}}
directly.

{The proxy BSDEs are local in time. Our time
discretization therefore reduces to the implicit scheme of
\citet{bouchard2004discrete}, with Hermite regression for the conditional
expectations. The nonlinear proxy uses the reconstructed hedge
$|Z_n^{bs}+\zeta_n|$; the linear proxy uses the analytic hedge $|Z_n^{bs}|$.}
}

\section{\texorpdfstring{\citet{AgarwalDeMarcoGobetLopezNoubiagainZhou18}'s MVA ABSDE Example}{Agarwal et al.'s MVA ABSDE  Example}: Numerical Results}\label{s:mvabis}

{Following \citet{AgarwalDeMarcoGobetLopezNoubiagainZhou18},
we use $S_0=K=20$, $T=1$, $r=\mu=R=0.02$, $\sigma=0.25$, $\alpha=0.99$,
and $\Delta=0.02$. We consider a call with strike $K$ and a butterfly
with strikes $18$, $20$, and $22$. Since $r=\mu=R$, \eqref{eq:mva-path-target} reduces to
\[
 \mathrm{MVA}^{\dagger}_n(S_n^m)=\widetilde{\rm MVA}_n(S_n^m)
       +\timestep R\bigl(v^{bs}(t_n,S_n^m)+\widehat c_n(S_n^m)\bigr).
\]
Hence $\zeta$ is not needed, so that we can skip \eqref{eq:mva-z-regression}
in the MVA ABSDE numerical scheme}.
Tables~\ref{tab:cvar-call} and~\ref{tab:cvar-butterfly}
report MVA percentages defined as
\[
 100\frac{{\rm MVA}_0}{V_0^{bs}}
 =100\frac{V_0-V_0^{bs}}{V_0^{bs}}\quad(\%).
\]
In these two tables, each Monte Carlo entry
is the mean over ten independent runs, followed by its sample
standard deviation. This dispersion measures the combined Monte Carlo and
regression variability. We use $200\,000$
common training paths per run.
{For both payoffs, the MVA ABSDE column
uses $Q=256$ Gauss--Legendre nodes per spot in~\eqref{eq:es-weighted-tail}}.
\par\noindent\begin{samepage}The ``Article'' row gives approximate MVA percentages
converted from the proxy prices published to four decimal places by
\citet[Remark~4.1 and Tables~1, 3, and~5]{AgarwalDeMarcoGobetLopezNoubiagainZhou18}.\par\end{samepage}

\begin{table}[!htbp]
\centering
\caption{ATM call: MVA percentage.}
\label{tab:cvar-call}
\small
\color{black}
\begin{tabular}{@{}lccc@{}}
\toprule
$N$ &  MVA ABSDE & nonlinear proxy & linear proxy\\
\midrule
50  & {$0.861560\pm1.31\times10^{-3}$} & $1.010607\pm1.32\times10^{-3}$ & $1.007173\pm1.32\times10^{-3}$\\
100 & {$0.859312\pm9.07\times10^{-4}$} & $1.007756\pm9.32\times10^{-4}$ & $1.004309\pm9.30\times10^{-4}$\\
200 & {$0.858423\pm1.10\times10^{-3}$} & $1.006538\pm1.14\times10^{-3}$ & $1.003083\pm1.14\times10^{-3}$\\
\addlinespace
Article & -- & $\approx 1.00$ & $\approx 1.06$\\
\bottomrule
\end{tabular}
\end{table}

\begin{table}[!htbp]
\centering
\caption{ATM butterfly: MVA percentage.}
\label{tab:cvar-butterfly}
\small
\begin{tabular}{@{}lccc@{}}
\toprule
$N$ & MVA ABSDE & nonlinear proxy & linear proxy\\
\midrule
50  & {$0.765830\pm7.52\times10^{-4}$} & $0.724722\pm6.56\times10^{-4}$ & $0.723675\pm6.56\times10^{-4}$\\
100 & {$0.773317\pm6.21\times10^{-4}$} & $0.732213\pm5.26\times10^{-4}$ & $0.731134\pm5.27\times10^{-4}$\\
200 & {$0.775954\pm4.33\times10^{-4}$} & $0.735188\pm2.07\times10^{-4}$ & $0.734097\pm2.07\times10^{-4}$\\
\addlinespace
Article & -- & $\approx 0.70$ & $\approx 0.70$\\
\bottomrule
\end{tabular}
\end{table}

{
At $N=200$ (Tables~\ref{tab:cvar-call} and~\ref{tab:cvar-butterfly}),
the MVA of the original MVA ABSDE is $14.7\%$ and $14.4\%$ below the nonlinear
and linear call proxies, respectively. For the butterfly, it is $5.5\%$ and
$5.7\%$ above the corresponding proxy MVAs.}

Theorem~\ref{th:approx_scheme_error} bounds the error in the MVA process. Our tables report only the initial MVA, for which we have no exact value. Refining the time grid therefore does not test the rate in the theorem.

\subsection{Larger Margin Periods}
To test the small-$\Delta$ approximation of
\citet[Theorem~3.1]{AgarwalDeMarcoGobetLopezNoubiagainZhou18}, we increase
$\Delta$ while keeping the other financial parameters fixed.
Table~\ref{tab:mva-margin-period} uses $N=200$, $200\,000$ paths per run,
degree-two Hermite regression and {the ES weighted average~\eqref{eq:es-weighted-tail}}.
These larger horizons are stress tests of the proxies, not standard margin
periods. All sample standard deviations are below $0.006$ percentage points.

For the call, the  MVA ABSDE is about $15\%$ below the nonlinear proxy at
$\Delta=0.02$, versus $56\%$ at $\Delta=0.50$. For the butterfly, the gap
changes sign: from about {$5.5\%$} above to
{$18.4\%$} below, so its magnitude need
not increase monotonically. {Refining the time grid
to $N=400$, with the same Hermite regressors and ES target construction,
confirms large-$\Delta$ gaps.} 

\begin{table}[!htbp]
\centering
\caption{MVA percentage:
means over three independent runs, with $\Delta$ in years.}
\label{tab:mva-margin-period}
\small
\begin{tabular}{@{}lcrrr@{}}
\toprule
Product & $\Delta$ & Direct MVA ABSDE & Nonlinear proxy & Linear proxy\\
\midrule
Call      & $0.02$ & $0.8586$ & $1.0066$ & $1.0032$\\
          & $0.10$ & {$1.5177$} & $2.2000$ & $2.1836$\\
          & $0.50$ & {$1.8903$} & $4.2725$ & $4.2114$\\
\addlinespace
Butterfly & $0.02$ & {$0.7756$} & $0.7352$ & $0.7341$\\
          & $0.10$ & {$1.4921$} & $1.5059$ & $1.5016$\\
          & $0.50$ & {$2.0144$} & $2.4681$ & $2.4592$\\
\bottomrule
\end{tabular}
\end{table}

\FloatBarrier

\subsection[Robustness Checks: Changing the ES Estimator]{{Robustness Checks: Changing the ES Estimator}}\label{s:mva-robustness}

Here we consider two possible alternatives to the Gauss-Legendre quadrature method of Subsection \ref{ss:aces} for approximating the conditional expected shortfall in the MVA ABSDE scheme: a neural net learning scheme and a nested Monte Carlo approach. The advantage of the learning method is its scalability to high dimensions, demonstrated in the more realistic XVA setup of \cite{AbbasturkiCrepeyLiSaadeddine23}. 
However, 
in the one-dimensional example of the present example, the Gauss-Legendre quadrature method is expected to be more efficient, and it is indeed closer to the nested Monte Carlo than the learning scheme.

\emph{Conditional VaR/ES learning.}  
We use \citet{BarreraCrepeyGobetSaadeddine}'s functional extension of \citet[Theorem~1]{rockafellar2000optimization}.
Let $X=S_n$ and
$L=v^{bs}(t_n,X)-\widehat v_{\bar n}(S_{\bar n})$. With
$p_\alpha(L,a)=a+(L-a)^+/(1-\alpha)$, the conditional $\alpha$-quantile $q$
and expected shortfall $s$ satisfy
\[
 q\in\operatorname*{arg\,min}_{f}\mathbb E[p_\alpha(L,f(X))],
 \qquad s(X)=\mathbb E[p_\alpha(L,q(X))\mid X],
\]
where $f$ ranges over measurable functions of the spot.
Each outer path supplies one pair $(X_m,L_m)$. We fit a quantile network
$\widehat q$ by minimizing the sample mean of the first objective.
We then freeze its hidden layers and fit a new linear output by least squares
to the targets $p_\alpha(L_m,\widehat q(X_m))$. By cash invariance, this output
estimates the risk term in~\eqref{eq:mva-grid-step},
jointly across all spots. This method has the advantage of scaling to higher dimensions. 
\begin{rem} The algorithm can then be implemented in terms of the $\mathrm{MVA}^{\dagger}_n$ at grid nodes $S_n^m$ only, it does  not require an
estimate $\widehat{\mathrm{MVA}}_n$ defined for all $S$.
\end{rem}
\emph{Nested Monte Carlo.} At each selected spot $x$, we simulate future spots
$S_{\bar n}^{(j)}$ and form the losses $L_j=v^{bs}(t_n,x)-\widehat v_{\bar n}(S_{\bar n}^{(j)})$.
Averaging the worst $1-\alpha$ of their empirical probability mass gives
$v^{bs}(t_n,x)+\widehat c_n(x)$, the estimate used in~\eqref{eq:mva-grid-step}. At positive dates, we compute these
labels at $2{,}048$ outer spots with $32{,}768$ antithetic inner samples per spot
and fit the updated MVA on those spots.

Table~\ref{tab:cvar-methods} compares quadrature
with these two alternatives at $N=200$. All three use the
same outer paths, degree-two Hermite basis and MVA update~\eqref{eq:mva-path-target}.
\begin{table}[!htbp]
\centering
\caption{MVA ABSDE at $N=200$: MVA percentage by ES estimator.
Entries are means $\pm$ sample standard deviations over three common-path runs.}
\label{tab:cvar-methods}
\small
\setlength{\tabcolsep}{3pt}
\begin{tabular}{@{}lcccc@{}}
\toprule
Product & $\Delta$ & Gauss--Legendre & VaR/ES learning & Nested MC\\
\midrule
Call & $0.02$ & $0.8586\pm0.0015$ & $0.8607\pm0.0026$ & $0.8594\pm0.0012$\\
 & $0.10$ & $1.5177\pm0.0030$ & $1.5235\pm0.0054$ & $1.5186\pm0.0041$\\
 & $0.50$ & $1.8903\pm0.0042$ & $1.9207\pm0.0148$ & $1.8910\pm0.0073$\\
\addlinespace
Butterfly & $0.02$ & $0.7756\pm0.0003$ & $0.7858\pm0.0041$ & $0.7778\pm0.0078$\\
 & $0.10$ & $1.4921\pm0.0008$ & $1.5090\pm0.0015$ & $1.4955\pm0.0145$\\
 & $0.50$ & $2.0144\pm0.0010$ & $2.0746\pm0.0117$ & $2.0173\pm0.0174$\\
\bottomrule
\end{tabular}
\end{table}
\FloatBarrier
At $\Delta=0.10$, the butterfly means from quadrature
and nested Monte Carlo lie below both proxies in Table~\ref{tab:mva-margin-period};
the learning mean ($1.5090\%$) lies just above them ($1.5059\%$ and $1.5016\%$).
At $\Delta=0.50$, all three mean MVAs are well below the nonlinear proxy:
by $55$--$56\%$ for the call and $16$--$18\%$ for the butterfly.

\FloatBarrier
\endgroup

\begin{samepage}
\section{Conclusion}
The solution of a Markovian anticipated backward stochastic differential equation in our setting can be represented using time and the current state of the underlying factor process. Under further regularity and consistency conditions, the implicit scheme achieves the square-root rate in the time mesh. The margin valuation adjustment example illustrates how the scheme can be used to assess classical proxies against a direct numerical solution of the anticipated equation.

\end{samepage}

\setlength{\bibsep}{3pt plus 1pt minus 1pt}
\bibliographystyle{chicago}\bibliography{ref}
\end{document}